\documentclass[]{interact}

\usepackage{epstopdf}
\usepackage[caption=false]{subfig}

\usepackage[numbers,sort&compress]{natbib}
\bibpunct[, ]{[}{]}{,}{n}{,}{,}
\renewcommand\bibfont{\fontsize{10}{12}\selectfont}

\usepackage{anyfontsize}
\usepackage{lmodern}

\usepackage{microtype}
\usepackage{array,longtable,float}
\usepackage{xcolor}
\colorlet{zooink}{black}
\usepackage{hyperref}
\usepackage{orcidlink}
\hypersetup{pdfauthor={Abbas Khademi and Ava Azarshab},pdftitle={The Duality Zoo: A Taxonomy of Dual Problems in Mathematical Optimization}}

\theoremstyle{plain}
\newtheorem{theorem}{Theorem}[section]
\theoremstyle{definition}
\newtheorem{definition}[theorem]{Definition}
\newtheorem{property}[theorem]{Property}
\newtheorem{example}[theorem]{Example}

\newcommand{\R}{\mathbb{R}}
\newcommand{\N}{\mathbb{N}}
\newcommand{\Sym}{\mathbb{S}}
\newcommand{\ip}[2]{\langle #1,#2\rangle}
\newcommand{\st}{\mathrm{s.t.}}
\DeclareMathOperator{\dom}{dom}
\DeclareMathOperator{\ri}{ri}
\DeclareMathOperator{\conv}{conv}
\DeclareMathOperator{\cl}{cl}
\DeclareMathOperator{\tr}{tr}
\newenvironment{optproblem}{%
  \renewcommand{\arraystretch}{1.05}%
  \setlength{\extrarowheight}{0pt}%
  \begin{array}[t]{@{}>{\displaystyle}c@{\enspace}>{\displaystyle}l@{}}%
}{\end{array}}
\newenvironment{optpair}{%
  \renewcommand{\arraystretch}{1.05}%
  \setlength{\extrarowheight}{0pt}%
  \begin{array}[t]{@{}>{\displaystyle}c@{\enspace}>{\displaystyle}l%
                    @{}>{\displaystyle}r@{}%
                    >{\displaystyle}c@{\enspace}>{\displaystyle}l@{}}%
}{\end{array}}
\newcolumntype{P}[1]{>{\raggedright\arraybackslash}p{#1}}
\begin{document}

\articletype{Survey Article}
\received{\today}
\title{The Duality Zoo: A Taxonomy of Dual Problems in Mathematical Optimization}
\author{
\name{Abbas Khademi%
\thanks{CONTACT A. Khademi \orcidlink{0000-0002-8276-6821} \href{mailto:abbas.khademi@hec.ca}{abbas.khademi@hec.ca}.}
and Ava Azarshab
}
\affil{
Department of Decision Sciences, HEC Montr\'{e}al, Montr\'{e}al, Qu\'{e}bec, Canada
}
}
\maketitle
\begin{abstract}
In mathematical optimization, duality is a powerful tool for both analysis and computation. The relationship between a primal problem and its dual yields bounds, optimality conditions, and alternative formulations. The dual, however, depends on the formulation of the primal, and equivalent formulations may lead to duals that differ in the strength of their bounds, in attainment, and in the information they provide about primal solutions. This survey presents a unified taxonomy of dual problems, based on the perturbation of the problem data, the constraints retained in the subproblem, and the class of minorants of the value function. Within this framework, we develop Lagrangian, Fenchel, linear, conic, and Dorn duality, together with Lagrangian relaxation and submodular, subadditive, surrogate, and augmented Lagrangian duality. We further treat semidefinite, copositive, and moment relaxations of nonconvex problems, as well as duals based on stationarity, gauges, fractional programming, and differences of convex functions. Separate conditions for equality of optimal values, dual attainment, primal recovery, and exactness of lifted relaxations identify the guarantees that remain valid when a constraint qualification fails. The survey provides a comprehensive reference for researchers seeking to understand, compare, and apply dual formulations across mathematical optimization.
\end{abstract}


\begin{amscode}
90C46; 49N15; 90C25; 90C22; 90C26; 90C11
\end{amscode}

\section{Introduction}\label{s:intro}\label{s:motivation}

Duality provides one of the principal means of certifying global optimality in mathematical optimization. For a minimization problem and its maximization dual, weak duality ensures that the gap of a feasible pair with finite objective values bounds both the primal and the dual error. This bound gives primal-dual algorithms a stopping criterion that requires no prior knowledge of the optimal value \cite{boyd2004convex,wright1997}. In linear programming, the duality theorem guarantees that whenever either problem has a finite optimal value, both problems attain that value, and complementary slackness then characterizes all optimal pairs \cite{dantzig1963linear}.

The expression ``the dual'' suggests a correspondence determined uniquely by the primal problem. A single optimization problem can nevertheless admit several inequivalent duals. Reformulations that preserve the feasible decisions and their objective values can change the best dual bound, the existence of optimal multipliers, and the information those multipliers convey about primal solutions. The dependence of the dual on the representation of the primal is a central theme of this survey.

A production and purchasing problem shows what is at stake. A manufacturer runs activities at nonnegative levels to meet prescribed demands at least cost. A supplier offers the same goods at nonnegative unit prices under which, for every activity, buying its output costs no more than running it. The supplier's revenue from the demanded quantities then never exceeds the cost of a feasible production plan. When activity levels are divisible and the least cost is finite, the best such offer earns exactly this cost. Suppose instead that activities run only in whole batches. Every such offer still bounds the cost from below, yet the best one can fall strictly short, because a unit price cannot register the expense of a batch started for a small residual demand. A price schedule that is subadditive in the quantities purchased, rather than proportional to them, can recover the missing cost. The decisions and their costs are unchanged, and only the admissible prices differ.

\phantomsection\label{s:literature}Perturbation theory explains precisely how the dual depends on the formulation \cite{ekelandtemam1999,geoffrion1971duality,rockafellar1974conjugate,zalinescu2002}. Equivalent formulations agree in value at the prescribed data, but they may respond quite differently to perturbations. In Lagrangian duality, each admissible multiplier with a finite dual value defines an affine minorant of the corresponding value function. For a fixed slope, the largest admissible intercept is determined by the behavior of the value function throughout its domain. In this way, a bound at a single point reflects the structure of an entire family of optimization problems.

In linear integer programming, the constraints retained in the subproblem determine which convex hull enters the Lagrangian bound \cite{geoffrion1974lagrangean,heldkarp1970}. Subadditive duality exploits the additive structure of the attainable right-hand sides by admitting nonlinear price functions \cite{tindwolsey1981,wolsey1981integer}. In polynomial optimization, the degree allowed in a sum-of-squares certificate determines which lower bounds can be established at a given order of relaxation \cite{blekherman2012,lasserre2001global}. Across these theories, the structure of the admissible bounds is as consequential as the structure of the primal feasible set.

Duality is also a principal source of tractable models for optimization under uncertainty. In robust optimization, dualizing the inner worst-case problem replaces infinitely many scenarios by finitely many constraints for structured uncertainty sets \cite{bental2015deriving,ben2009robust,bental1998} and affine decision rules \cite{adjustable2004}. The worst case of the primal then corresponds to the best case of the dual \cite{beckbental2009}, a principle that extends to nonlinear and distributionally robust models \cite{zhen2025unified}. Fenchel duality yields cutting planes for nonlinear adjustable problems \cite{khademimarandisd2024}, and Dorn duality links quadratic optimization with adjustable robust optimization \cite{khademimarandi2026}. When the probabilities themselves are uncertain, duality gives, under suitable structure, tractable counterparts for ambiguity sets based on divergences \cite{bentalphi2013} and on optimal transport \cite{blanchet2019quantifying,gao2023distributionally,mohajerin2018data,ZhangYangGao2025}, including causal transport, which respects the information available at each date \cite{Jiang2026}. Dual reasoning also underlies coherent risk measures and conditional value-at-risk \cite{artzner1999,ru2002}, the pricing of information in stochastic and dynamic programming \cite{PennanenPerkkio2026,brownsun2010}, linear programming models of Markov decision processes \cite{dermanklein1965,puterman}, and the costates and moment relaxations of optimal control \cite{pmp1962,lhpt2008}.

\phantomsection\label{s:contributions}These theories have developed in different branches of convex analysis, operations research, and computational optimization. Following the taxonomic perspective introduced for function classes in The Convexity Zoo \cite{khademi2026convexity}, we bring these duality frameworks together in The Duality Zoo, a taxonomy organized around the data perturbed, the constraints retained in the subproblems, and the functions admitted as minorants of the resulting value function. For a fixed value function, enlarging the class of minorants can only strengthen the best lower bound. Changing the perturbation can alter the value function itself, and equivalence of the original formulations alone gives no ordering of the bounds. The taxonomy thus distinguishes changes in the strength of a bound from changes in its mathematical representation.

We give particular attention to the distinction between equality of optimal values, dual attainment, and primal recovery. For a proper value function that admits an affine minorant, the best affine bounds trace out its closed convex envelope. Equality of finite values means that the envelope and the value function agree at the prescribed data. Dual attainment then requires an affine minorant that meets the value function at those data, and none need exist when the data lie on the boundary of its domain. Recovery raises a further issue. When a multiplier attains the primal value, the associated Lagrangian subproblem may still have many minimizers, and primal feasibility and complementarity identify precisely those that solve the original problem. In a lifted formulation, equality of the primal and dual values of the relaxation leaves the exactness of the relaxation itself to be established.

We present the principal duality theorems in common notation, make explicit the hypotheses supporting each conclusion, and relate the resulting optimality conditions to decomposition, primal-dual algorithms, and the recovery of solutions from dual variables \cite{beck2017,dw,sdca2013}. The conjugacy tables and the catalogue of thirty-seven primal-dual pairs allow the reader to pass from the structure of a model to an explicit dual formulation and to identify the precise guarantees available for that pair.

Sections~\ref{s:prelim} and~\ref{s:value} introduce the notation and perturbation framework. Sections~\ref{s:lag}--\ref{s:dorn} develop Lagrangian, Fenchel, linear, conic, and convex quadratic duality. Sections~\ref{s:milp}--\ref{s:poly} treat discrete optimization, nonlinear minorants, and lifted relaxations. Section~\ref{s:alternative} examines duality based on stationarity, gauges, ratios, and differences of convex functions. The appendices supply the derivations, reference tables, worked examples, applications, and catalogue.

\section{Preliminaries and notation}\label{s:prelim}
We follow standard references on convex analysis and duality \cite{beck2017,boyd2004convex,niculescupersson2025,rockafellar1970convex}.

\subsection{Spaces, vectors, and matrices}\label{s:notation}
Unless specified otherwise, $\mathcal E,\mathcal W,\mathcal U$ are finite-dimensional real inner-product spaces identified with their duals. We write $\ip{x}{y}$ for the inner product, with $\ip{x}{y}=x^\top y$ for real columns, and $\|x\|_2=\sqrt{\ip{x}{x}}$. On products, we sum the component inner products.

A linear map $A:\mathcal E\to\mathcal W$ has adjoint $A^*:\mathcal W\to\mathcal E$ defined by $\ip{Ax}{y}=\ip{x}{A^*y}$ for all $x,y$, represented by the transpose $A^\top$ in orthonormal bases. We use $\ker(A)$, $\operatorname{range}(A)$, $\operatorname{rank}(A)$, and $A^\dagger$ for its kernel, range, rank, and Moore-Penrose pseudoinverse. Write $\mathcal V^\perp=\{y:\ip{x}{y}=0,\,\forall x\in\mathcal V\}$ and $s^\perp=\{s\}^\perp$.

We use $\R,\mathbb C,\mathbb Z$ for the reals, complex numbers, and integers, $\N=\{1,2,\ldots\}$, $\mathbb Z_+=\N\cup\{0\}$, and $\lceil a\rceil$ for the ceiling. Let $e$ be the vector of ones, $e^{(j)}$ the $j$th coordinate vector, $I_n$ the identity, and $\operatorname{Diag}(\nu)=\operatorname{Diag}(\nu_1,\ldots,\nu_n)$ the diagonal matrix with diagonal $\nu$. Vector inequalities and $[a]_+=\max\{a,0\}$ act componentwise. The orthants $\R^n_+,\R^n_-$ have interiors $\R^n_{++},\R^n_{--}$, respectively. The simplex is $\Delta=\{x\in\R^n_+:e^\top x=1\}$, written $\Delta(\Omega)$ for a finite index set $\Omega$.

The dual norm $\|s\|_*=\sup_{\|x\|\le1}\ip{s}{x}$ has unit ball $B_*$. We set $\|x\|_p=(\sum_i|x_i|^p)^{1/p}$ for $1\le p<\infty$ and $\|x\|_\infty=\max_i|x_i|$. Exponents $p,q\in[1,\infty]$ are conjugate if $1/p+1/q=1$, where $1/\infty=0$, and the $\ell_p$ and $\ell_q$ norms are then dual.

On $\R^{m\times n}$, we use the trace inner product $\ip{U}{V}=\tr(U^\top V)$. A linear map has norm $\|A\|_{\mathrm{op}}=\sup_{\|x\|_2\le1}\|Ax\|_2$. For a matrix, this spectral norm is the largest singular value, and the nuclear norm $\|X\|_{\mathrm{nuc}}$ is the sum of the singular values. In the space $\Sym^n$ of real symmetric matrices, $\lambda_{\max}(U)$ is the largest eigenvalue, $\Sym^n_+$ is the positive semidefinite cone, and its interior $\Sym^n_{++}$ consists of the positive definite matrices. We write $U\succeq V$ for $U-V\in\Sym^n_+$ and $U\succ V$ for $U-V\in\Sym^n_{++}$. Thus $U\succeq0$ entails symmetry, whereas $U\ge0$ denotes entrywise nonnegativity.

Gradients are columns, and $J_g(x)$ has rows $\nabla g_i(x)^\top$. Logarithms are natural. We denote primal and dual optimal values by $p$ and $d$, multipliers of inequalities and equalities by $\lambda$ and $\nu$, and multipliers of linear or conic rows by $y$.

\subsection{Convex sets and cones}\label{s:cones}
A convex set $\mathcal C$ contains $\theta x+(1-\theta)\hat x$ for all $x,\hat x\in\mathcal C$ and $\theta\in[0,1]$. An affine set satisfies the same condition for $\theta\in\R$. We use $\conv$, $\operatorname{aff}$, $\cl$, $\operatorname{int}$, and $\ri$ for the convex hull, affine hull, closure, interior, and interior relative to the affine hull. A polyhedron is the solution set of finitely many linear inequalities, and a bounded polyhedron is a polytope. A \emph{face} of a convex set $\mathcal C$ is a convex subset that contains both endpoints of every segment in $\mathcal C$ whose relative interior it meets. For $\mathcal C\ne\varnothing$, $d_{\mathcal C}(y)=\inf_{x\in\mathcal C}\|y-x\|_2$.

We use Minkowski arithmetic $\mathcal C+\mathcal D=\{x+y:x\in\mathcal C,\ y\in\mathcal D\}$, $\tau\mathcal C=\{\tau x:x\in\mathcal C\}$, and $\mathcal C-\mathcal D=\mathcal C+(-\mathcal D)$, with $x+\mathcal C=\{x\}+\mathcal C$. The image of $\mathcal C$ under $A$ is $A\mathcal C=A(\mathcal C)$.

A cone $\mathcal K$ is nonempty and closed under nonnegative scaling. Its dual is $\mathcal K^*=\{s:\ip{s}{x}\ge0,\,\forall x\in\mathcal K\}$ and its polar is $\mathcal K^\circ=-\mathcal K^*$. Closed convex cones satisfy $\mathcal K^{**}=\mathcal K$. Pointedness means $\mathcal K\cap(-\mathcal K)=\{0\}$. We write $x\preceq_{\mathcal K}\hat x$ for $\hat x-x\in\mathcal K$. The orthant $\R^m_+$, the cone $\Sym^m_+$, and the second-order (Lorentz) cone $\mathcal L^m=\{(w,w_0)\in\R^{m-1}\times\R:\|w\|_2\le w_0\}$ are self-dual, that is, $\mathcal K^*=\mathcal K$.

For a nonempty convex set $\mathcal C$ and $x\in\mathcal C$, the normal cone at $x$ and the recession cone of $\mathcal C$ are
\[
 \begin{aligned}
 N_{\mathcal C}(x)&=\{s:\ip{s}{\hat x-x}\le0,\,\forall\hat x\in\mathcal C\},\\
 \operatorname{rec}(\mathcal C)&=\{w:z+tw\in\mathcal C,\,\forall z\in\mathcal C,\,\forall t\ge0\}.
 \end{aligned}
\]
The lineality space is $\operatorname{lin}(\mathcal C)=\operatorname{rec}(\mathcal C)\cap(-\operatorname{rec}(\mathcal C))$.

\subsection{Extended-real-valued functions and conjugacy}\label{s:extended}
Let $\overline{\R}=\R\cup\{\pm\infty\}$, with $\inf\varnothing=+\infty$ and $\sup\varnothing=-\infty$. For $h:\mathcal E\to\overline{\R}$, the effective domain and epigraph are
\[
 \dom(h)=\{x:h(x)<+\infty\},\qquad
 \operatorname{epi}(h)=\{(x,\alpha)\in\mathcal E\times\R:h(x)\le\alpha\}.
\]
A proper $h$ has nonempty domain and never takes $-\infty$. Convexity, closedness, and polyhedrality refer to the epigraph. Closedness is equivalent to lower semicontinuity, and $h$ is closed at $x$ if $h(x)\le\liminf_{z\to x}h(z)$. Quasiconvexity means that every sublevel set $\{x:h(x)\le\alpha\}$, $\alpha\in\R$, is convex. For concave $q$, that is, for convex $-q$, we set $\dom(q)=\{y:q(y)>-\infty\}$.

Strict convexity means $h(\theta x+(1-\theta)\hat x)<\theta h(x)+(1-\theta)h(\hat x)$ for distinct $x,\hat x\in\dom(h)$ and $0<\theta<1$. Strong convexity means convexity of $h-\tfrac{\mu}{2}\|\cdot\|_2^2$ for some $\mu>0$. Coercivity means $h(x)\to+\infty$ as $\|x\|_2\to\infty$. For a convex cone $\mathcal K\subseteq\mathcal E$, a map $G:\R^n\to\mathcal E$ is $\mathcal K$-convex if $G(\theta x+(1-\theta)\hat x)\preceq_{\mathcal K}\theta G(x)+(1-\theta)G(\hat x)$ for all $x,\hat x$ and $\theta\in[0,1]$.

The indicator $\delta_{\mathcal C}$ is zero on $\mathcal C$ and $+\infty$ elsewhere. The support function is $\sigma_{\mathcal C}(s)=\sup_{x\in\mathcal C}\ip{s}{x}$. A gauge is a convex function $\kappa:\mathcal E\to\R_+\cup\{+\infty\}$ such that $\kappa(0)=0$ and $\kappa(\tau x)=\tau\kappa(x)$ for every $x$ and $\tau>0$.

The conjugate $h^*(s)=\sup_{x\in\mathcal E}\{\ip{s}{x}-h(x)\}$ is closed and convex, and $\delta_{\mathcal C}^*=\sigma_{\mathcal C}$. When $h^*(s)$ is finite, $-h^*(s)$ is the largest intercept $a$ for which $a+\ip{s}{x}\le h(x)$ everywhere. The Fenchel-Moreau theorem identifies the biconjugate $h^{**}=(h^*)^*$ with $h$ for proper closed convex $h$.

For proper $h$ and $x\in\dom(h)$, the subdifferential is
\[
 \partial h(x)=\{s:h(\hat x)\ge h(x)+\ip{s}{\hat x-x},\,\forall\hat x\in\mathcal E\}.
\]
We set $\partial h(x)=\varnothing$ off $\dom(h)$ and use global affine minorants even for nonconvex $h$. For proper concave $q$ ($-q$ proper convex), $\partial^+q(x)=-\partial(-q)(x)$ is the superdifferential. For proper $h$, the Fenchel-Young inequality $h(x)+h^*(s)\ge\ip{s}{x}$ holds everywhere, with equality exactly when $s\in\partial h(x)$. For proper closed convex $h$, this is equivalent to $x\in\partial h^*(s)$.

The infimal convolution $(h_1\mathbin{\square}h_2)(s)=\inf_{s_1+s_2=s}\{h_1(s_1)+h_2(s_2)\}$ is exact at a point where the infimum is finite and attained. The conjugate of a sum of proper convex functions is at most the infimal convolution of their conjugates. The two agree, with exactness wherever the value is finite, under the relative-interior condition of rule~7 in Table~\ref{t:calculus}.

For proper closed convex $h$, the recession function
\[
 h^\infty(w)=\lim_{\tau\to+\infty}
 \frac{h(\hat x+\tau w)-h(\hat x)}{\tau},\qquad \hat x\in\dom(h),
\]
is independent of $\hat x$, with $h^\infty=\sigma_{\dom(h^*)}$ and $(h^*)^\infty=\sigma_{\dom(h)}$.

\subsection{Relaxations, dual bounds, and gaps}\label{s:bounds}
The primal generally minimizes a cost and the dual maximizes a lower bound. Negating an objective interchanges the two directions and changes the sign of the optimal value. We use $\min,\max$ for attained optima, $\inf,\sup$ without asserting attainment, and $\operatorname*{arg\,max}$ for the set of maximizers. Bounds rest on pointwise comparison of objectives over nested feasible sets \cite{wolsey2021integer}.

\begin{definition}[Relaxation]\label{def:relaxation}
For $\mathcal F\subseteq\mathcal T\subseteq\R^n$, $f:\mathcal F\to\R\cup\{+\infty\}$, and $f^{\mathrm R}:\mathcal T\to\overline{\R}$, the problem $p^{\mathrm R}=\inf_{x\in\mathcal T}f^{\mathrm R}(x)$ relaxes $p=\inf_{x\in\mathcal F}f(x)$ if $f^{\mathrm R}\le f$ on $\mathcal F$. Then $p^{\mathrm R}\le p$.
\end{definition}

For maximization, $f^{\mathrm R}\ge f$ on $\mathcal F$ gives an upper bound under the same inclusion.

\begin{property}[Relaxation tests]\label{pr:relaxopt}
Infeasibility of a relaxation implies infeasibility of the original problem. A relaxation minimizer $x^*\in\mathcal F$ with $f^{\mathrm R}(x^*)=f(x^*)<+\infty$ minimizes $f$ on $\mathcal F$ and $p=p^{\mathrm R}$.
\end{property}

\begin{definition}[Dual bound, gap, and attainment]\label{def:gaps}
Let $\mathcal X$ and $\mathcal Y$ be the primal and dual feasible sets, with objectives $f:\mathcal X\to\R\cup\{+\infty\}$ and $D:\mathcal Y\to\R\cup\{-\infty\}$. Consider the pair
\begin{equation}\label{e:generic-pair}
 p=\inf_{x\in\mathcal X}f(x),\qquad d=\sup_{y\in\mathcal Y}D(y),
\end{equation}
where $D(y)\le f(x)$ for every feasible pair. Thus $d\le p$ (\emph{weak duality}). For finite values, the \emph{duality gap} is $p-d$, and a feasible pair with finite objectives has \emph{gap} $f(x)-D(y)$. A zero duality gap means $p=d\in\R$. Dual attainment requires $D(y^*)=d\in\R$ for some $y^*\in\mathcal Y$, and similarly for primal attainment.
\end{definition}
For such a pair, strong duality means equality of finite optimal values. We state attainment separately. Primal recovery means obtaining a primal optimizer from a dual solution, possibly through an auxiliary problem. When further constraints are displayed, $\mathcal X$ denotes the retained set.

\section{The perturbation framework}\label{s:value}

\subsection{Affine minorants of the value function}\label{s:affine}
We index problems by displacements of the data, with zero representing the nominal problem \cite{rockafellar1974conjugate}.
\begin{definition}[Perturbation and value function]\label{def:perturbation}
For $f:\mathcal E\to\R\cup\{+\infty\}$, a perturbation of $\inf_x f(x)$ is a function $\Phi:\mathcal E\times\mathcal U\to\R\cup\{+\infty\}$ satisfying $\Phi(x,0)=f(x)$. At displacement $u$, $\Phi(x,u)$ is the cost of decision $x$, with $+\infty$ indicating infeasibility. The value function $v(u)=\inf_{x\in\mathcal E}\Phi(x,u)$ satisfies $v(0)=p$.
\end{definition}
Suppose $\Phi$ is finite somewhere. For a slope $s\in\mathcal U$, the supremum of the real intercepts $a$ satisfying $a+\ip{s}{u}\le v(u)$ for every $u$ is
\begin{equation}\label{e:intercept}
 a(s)=\inf_u\{v(u)-\ip{s}{u}\}=\inf_{x,u}\{\Phi(x,u)-\ip{s}{u}\}=-\Phi^*(0,s)=-v^*(s),
\end{equation}
with $a(s)=-\infty$ if no real intercept is admissible. Taking the supremum over slopes yields
\begin{equation}\label{e:master}
d=\sup_{s\in\mathcal U}a(s)=v^{**}(0)\le v(0)=p.
\end{equation}
Thus $\dom(a)$ contains exactly the slopes admitting real intercepts. If $d<p$, a better bound requires a different perturbation or a larger class of minorants. Appendix~\ref{s:recipe} specializes \eqref{e:intercept} to linear, Lagrangian, conic, and Fenchel-Rockafellar duality.

\subsection{Comparing certificate classes}\label{s:choose}
Vertical translates of nonlinear functions extend the construction \cite{rubinov2002zero}.

\begin{definition}[Certificate class and its bound]\label{def:certclass}
Let $v:\mathcal U\to\overline{\R}$ satisfy $v(0)\in\R$. A certificate class $\mathcal H$ is a nonempty family of functions $h:\mathcal U\to\R\cup\{-\infty\}$ with $h(0)=0$. We set $v(u)-h(u)=+\infty$ whenever $h(u)=-\infty$, including when $v(u)=-\infty$. The class bound and individual intercepts are
\begin{equation}\label{e:priceclass}
b_{\mathcal H}=\sup_{h\in\mathcal H}a_{\mathcal H}(h),\qquad a_{\mathcal H}(h)=\inf_{u\in\mathcal U}\{v(u)-h(u)\}.
\end{equation}
\end{definition}
For $\mathcal H_{\mathrm{lin}}=\{\ip{s}{\cdot}:s\in\mathcal U\}$ on an inner-product space, $b_{\mathcal H_{\mathrm{lin}}}=v^{**}(0)$. Section~\ref{s:discrete} compares subadditive, surrogate, quasiconvex, and augmented bounds, and Table~\ref{t:zoo} summarizes the certificates of all frameworks.

An intercept $a\in\R$ satisfies $a+h\le v$ precisely when $a\le a_{\mathcal H}(h)$.
\begin{property}[Ordering of nested classes]\label{pr:classes}
If $\mathcal H_1\subseteq\mathcal H_2$, then $b_{\mathcal H_1}\le b_{\mathcal H_2}\le v(0)$.
\end{property}

\begin{property}[Exactness of a specified certificate]\label{pr:classsupport}
For $h\in\mathcal H$, $a_{\mathcal H}(h)=v(0)$ if and only if $v(u)\ge v(0)+h(u)$ for every $u\in\mathcal U$.
\end{property}

\subsection{Equality of values and supporting multipliers}\label{s:exact}
Biconjugacy gives the best affine bound, and a supporting slope realizes the primal value \cite{rockafellar1970convex,rockafellar1998variational}.
\begin{property}[Height of the closed convex hull]\label{pr:exact}
For proper $v$ finite at zero and admitting an affine minorant, $\operatorname{epi}(v^{**})=\cl(\conv(\operatorname{epi}(v)))$. The lowest height at zero is $d$. For convex $v$, $d=v(0)$ exactly when $v$ is closed at zero.
\end{property}

\begin{property}[Exact multipliers are subgradients]\label{pr:support}
For finite $v(u^0)$, $a(s)+\ip{s}{u^0}=v(u^0)$ exactly when $v(u)\ge v(u^0)+\ip{s}{u-u^0}$ for all $u$. For proper $v$, these slopes form $\partial v(u^0)$, nonempty for convex $v$ at $u^0\in\ri(\dom(v))$.
\end{property}
For proper closed convex $\Phi$ with $v(0)$ finite and $0\in\ri(\dom(v))$, the value function $v$ is convex and proper, $p=d$, and the maximizers in \eqref{e:master} form $\partial v(0)\ne\varnothing$ \cite{rockafellar1974conjugate,rockafellar1998variational}. In general, for finite $p,d$, every maximizing slope supports $v^{**}$ at zero and supports $v$ there exactly when $p=d$.

For the perturbation $g(x)\le u\in\R^m$, the term $\lambda^\top(g(x)-u)$ gives slope $-\lambda$ for $\lambda\ge0$. At zero gap with dual attainment, $\partial v(0)$ consists of the negatives of the optimal multipliers, and differentiability at zero gives $-\lambda^*=\nabla v(0)$ \cite{boyd2004convex}. The position of zero in $\dom(v)$ also controls the boundedness of the multipliers \cite{auslender2003asymptotic,rockafellar1970convex}.
\begin{property}[Boundedness of supporting slopes]\label{pr:dualcompact}
For proper convex $v$ finite at zero, $0\in\operatorname{int}(\dom(v))$ exactly when the maximizers in \eqref{e:master} form a nonempty compact set equal to $\partial v(0)$. At $0\in\ri(\dom(v))$, they form the sum of a nonempty compact set and $\mathcal V^\perp$, with $\mathcal V=\operatorname{aff}(\dom(v))$.
\end{property}

\begin{property}[Primal attainment from the recession function]\label{pr:primalcompact}
Let $\Phi$ be proper closed convex, let $f=\Phi(\cdot,0)$, and let $p$ be finite. If the recession function satisfies $f^\infty(w)>0$ for every $w\ne0$, then the set of primal minimizers is nonempty and compact, $v$ is closed, and $p=v^{**}(0)$.
\end{property}
The condition makes nonempty sublevel sets of $f$ compact \cite{auslender2003asymptotic}. Since $\Phi^\infty(w,0)=f^\infty(w)$, it also ensures that partial minimization preserves closedness \cite{rockafellar1970convex}.

\subsection{The gap of a feasible pair}\label{s:pairgap}
The Fenchel-Young inequality turns global support into a test of the gap \cite{beck2017,rockafellar1970convex}. The inclusion $(0,s)\in\partial\Phi(x,0)$ holds exactly when $\Phi(z,u)\ge\Phi(x,0)+\ip{s}{u}$ for every $(z,u)$, even for nonconvex $\Phi$.

\begin{property}[Fenchel-Young residual]\label{pr:gapmaster}
Let $a(s)=-\Phi^*(0,s)$ be as in \eqref{e:intercept}. For every $x$ and $s$ with $\Phi(x,0)$ and $a(s)$ finite,
\[
 \Phi(x,0)-a(s)=\Phi(x,0)+\Phi^*(0,s)-\ip{(0,s)}{(x,0)}\ \ge\ 0,
\]
with equality if and only if $(0,s)\in\partial\Phi(x,0)$. For a sum of proper functions on independent variable blocks, conjugation separates over the dual blocks, and the gap is the sum of the corresponding Fenchel-Young residuals.
\end{property}
For feasible $(x,y)$ with finite objectives in \eqref{e:generic-pair}, $D(y)\le d\le p\le f(x)$ and
\[
 f(x)-D(y)=\underbrace{f(x)-p}_{\text{primal error}}+
 \underbrace{p-d}_{\text{duality gap}}+
 \underbrace{d-D(y)}_{\text{dual error}}.
\]


\section{Lagrangian duality}\label{s:lag}

\subsection{Dualizing selected constraints}\label{s:selected}
Let $\mathcal X\subseteq\R^n$ be nonempty, and minimize $f$ over $\mathcal F=\{x\in\mathcal X:g(x)\le0,\ h(x)=0\}$, where $f$ is finite on $\mathcal X$, $g:\R^n\to\R^m$, $h:\R^n\to\R^{\overline m}$, and either group of rows may be empty. The set $\mathcal X$ is retained, and the rows are priced by multipliers $\lambda\in\R^m$ and $\nu\in\R^{\overline m}$ in the Lagrangian
\[
 L(x,\lambda,\nu)=f(x)+\lambda^\top g(x)+\nu^\top h(x).
\]
Since $\mathcal F\subseteq\mathcal X$, Definition~\ref{def:relaxation} shows that minimizing $L$ over $\mathcal X$ is a relaxation precisely when $L(x,\lambda,\nu)-f(x)=\lambda^\top g(x)+\nu^\top h(x)\le0$ throughout $\mathcal F$.

\begin{property}[Signs of the multipliers]\label{pr:signs}
For minimization, the universal signs giving a relaxation are
\[
 \lambda_i\ge0\ \text{for }g_i(x)\le0,\qquad
 \lambda_i\le0\ \text{for }g_i(x)\ge0,\qquad
 \nu_j\in\R\ \text{for }h_j(x)=0.
\]
For maximization, the requirement $L\ge f$ on $\mathcal F$ reverses the inequality signs and leaves the equality multipliers free.
\end{property}
Equality residuals vanish on $\mathcal F$, so their multipliers are unrestricted. Since, across problems, a single inequality residual can take any allowed value while the others vanish, each product must have the required sign, independently of integrality \cite{geoffrion1971duality,wolsey2021integer}.

For a covering row $a^\top x\ge b$, the two orientations give $\lambda(a^\top x-b)=y(b-a^\top x)$ with $y=-\lambda\ge0$.

\begin{definition}[Lagrangian dual]\label{def:lagrangian}
For $g(x)\le0$ and $h(x)=0$, the dual maximizes the lower bound $q(\lambda,\nu)=\inf_{x\in\mathcal X}L(x,\lambda,\nu)$ over admissible multipliers. The pair is
\begin{equation}\label{e:lag-pair}
p=\begin{optproblem}
  \inf_{x\in\mathcal X} & f(x)\\[2pt]
  \st & g(x)\le0,\quad h(x)=0,
\end{optproblem}\qquad\quad
d=\sup_{\lambda\in\R^m_+,\,\nu\in\R^{\overline m}}q(\lambda,\nu).
\end{equation}
\end{definition}

With $g(x)\le u^1$ and $h(x)=u^2$, the slope in \eqref{e:intercept} is $s=(-\lambda,-\nu)$. For $Ax\ge b+u$ or $Ax=b+u$, by contrast, the multiplier of $b+u-Ax$ is the slope itself (Appendix~\ref{s:recipe}).

For one inequality without equalities, put $H=\{(g(x),f(x)):x\in\mathcal X\}$ \cite{boyd2004convex}. The primal minimizes height over $(u,t)\in H$ with $u\le0$. For $\lambda\ge0$ with $q(\lambda)$ finite, $t=q(\lambda)-\lambda u$ is the highest line of slope $-\lambda$ below $H$, and it touches $H$ exactly when the Lagrangian infimum is attained.

Optimality can be certified without convexity of the retained set \cite{wolsey2021integer}.
\begin{property}[Complementary minimizers]\label{pr:signsopt}
If a feasible $x$ minimizes $L(\cdot,\lambda,\nu)$ on $\mathcal X$, $\lambda\ge0$, and $\lambda_i g_i(x)=0$ for every $i$, then $x$ and $(\lambda,\nu)$ are optimal with $f(x)=q(\lambda,\nu)=p=d$.
\end{property}

Example~\ref{ex:linkprice} certifies the price of a shared capacity in this way. As an infimum of affine functions, $q$ is concave and upper semicontinuous even for discrete subproblems \cite{geoffrion1971duality}.

\begin{definition}[Conic Lagrangian and its dual]\label{def:coniclag}
For a closed convex cone $\mathcal K\subseteq\mathcal E$ and $G:\R^n\to\mathcal E$, replace $g(x)\le0$ by $G(x)\preceq_{\mathcal K}0$, equivalently $-G(x)\in\mathcal K$. For $(\lambda,\nu)\in\mathcal E\times\R^{\overline m}$, set
\begin{equation*}
 L(x,\lambda,\nu)=f(x)+\ip{\lambda}{G(x)}+\nu^\top h(x),\qquad q(\lambda,\nu)=\inf_{x\in\mathcal X}L(x,\lambda,\nu),
\end{equation*}
and the primal-dual pair is
\begin{equation}\label{e:coniclag-pair}
p=\begin{optproblem}
  \inf_{x\in\mathcal X} & f(x)\\[2pt]
  \st & G(x)\preceq_{\mathcal K}0,\quad h(x)=0,
\end{optproblem}\qquad\quad
d=\sup_{\lambda\in\mathcal K^*,\,\nu\in\R^{\overline m}}q(\lambda,\nu).
\end{equation}
\end{definition}
The relaxation inequality $\ip{\lambda}{u}\le0$ for every $u\in-\mathcal K$ is equivalent to $\lambda\in\mathcal K^*$ \cite{boyd2004convex}.
\begin{property}[Multipliers of the standard cones]\label{pr:conemult}
The self-dual orthant recovers \eqref{e:lag-pair}. The zero cone has the whole space as dual, giving free equality multipliers. A row $G(x)\preceq_{\mathcal L^m}0$ has multiplier $(w,w_0)\in\R^{m-1}\times\R$ with $\|w\|_2\le w_0$. A matrix inequality $G(x)\preceq0$ in $\Sym^m$ contributes $\tr(\lambda G(x))$ with $\lambda\in\Sym^m_+$.
\end{property}
Products of cones dualize componentwise, and Properties~\ref{pr:weak} and~\ref{pr:weakcons} below hold with $\mathcal K^*$ replacing $\R^m_+$.

Suppose $\mathcal X$ and $f$ on $\mathcal X$ are convex, $h$ is affine, $G$ is $\mathcal K$-convex, and $\mathcal K$ is pointed with nonempty interior. The conic Slater condition requires $\bar x\in\ri(\mathcal X)$ with $h(\bar x)=0$ and $-G(\bar x)\in\operatorname{int}(\mathcal K)$. At finite $p$, it ensures $p=d$ with dual attainment \cite{boyd2004convex}.

\subsection{Weak duality and saddle points}\label{s:weak}\label{s:saddle}

Write $\mathcal Z=\R^m_+\times\R^{\overline m}$, $z=(\lambda,\nu)$, $L(x,z)=L(x,\lambda,\nu)$, and $q(z)=q(\lambda,\nu)$. Weak duality needs no convexity \cite{boyd2004convex,geoffrion1971duality}.
\begin{property}[Lagrangian weak duality]\label{pr:weak}
For every feasible $x$ in \eqref{e:lag-pair} and every $z\in\mathcal Z$, $q(z)\le L(x,z)\le f(x)$, hence $d\le p$. If $q(z)$ is finite, $f(x)-q(z)$ bounds $f(x)-p$ from above.
\end{property}

\begin{property}[Consequences of weak duality]\label{pr:weakcons}
If $p=-\infty$, then $q(z)=-\infty$ throughout $\mathcal Z$. If $d=+\infty$, the primal is infeasible. A feasible pair with $f(x)=q(z)$ attains $p=d$.
\end{property}
The first two implications cannot in general be reversed. Minimizing $-x^2$ subject to $x=0$ gives zero despite $\inf_x(-x^2+\nu x)=-\infty$ for every $\nu$. Minimizing zero subject to $e^x\le0$ is infeasible despite $q(\lambda)=\inf_x\lambda e^x=0$ for every $\lambda\ge0$.

\begin{definition}[Lagrangian saddle point]\label{def:saddlepoint}
A point $(x^*,z^*)\in\mathcal X\times \mathcal Z$ is a saddle point of the Lagrangian if
\[
 L(x^*,z)\le L(x^*,z^*)\le L(x,z^*),\qquad \forall x\in\mathcal X,\ \forall z\in\mathcal Z.
\]
\end{definition}

\begin{property}[Saddle-point characterization]\label{pr:saddle}
For $(x^*,z^*)\in\mathcal X\times\mathcal Z$ with $z^*=(\lambda^*,\nu^*)$, a saddle point is equivalent to feasibility of $x^*$ and $f(x^*)=q(z^*)$, or to feasibility, minimization of $L(\cdot,z^*)$ on $\mathcal X$ and $\lambda_i^*g_i(x^*)=0$ for every $i$.
\end{property}
For infeasible $x\in\mathcal X$, $\sup_{z\in\mathcal Z}L(x,z)=+\infty$. For feasible $x$, the supremum is $f(x)$, attained exactly at complementary multipliers \cite{boyd2004convex}.

Thus $p=\inf_{x\in\mathcal X}\sup_{z\in\mathcal Z}L(x,z)$ and $d=\sup_{z\in\mathcal Z}\inf_{x\in\mathcal X}L(x,z)$. Sion's minimax theorem \cite{sion} gives $p=d$ for compact convex $\mathcal X$, lower semicontinuous convex $f,g_i$ on $\mathcal X$, and affine $h$. At finite value, compactness gives primal attainment, so a saddle point exists exactly when the dual attains its value.

\subsection{Strong duality and KKT conditions}\label{s:convkkt}

Let $\varnothing\ne\mathcal X\subseteq\R^n$ be convex, $f,g_i$ finite convex on $\R^n$, and $h(x)=Bx-b$ with $B\in\R^{\overline m\times n}$, $b\in\R^{\overline m}$. The primal in \eqref{e:lag-pair} becomes
\begin{equation}\label{e:convex-primal}
p=\begin{optproblem}
  \inf_{x\in\mathcal X} & f(x)\\[2pt]
  \st & g_i(x)\le0,\quad\forall i=1,\ldots,m,\\
  & Bx=b.
\end{optproblem}
\end{equation}

\begin{definition}[Slater's condition]\label{def:slater}
Problem~\eqref{e:convex-primal} satisfies Slater's condition if a feasible point $\overline x\in\ri(\mathcal X)$ satisfies $g_i(\overline x)<0$ for every $g_i$ nonaffine on $\mathcal X$. Affine inequalities may hold with equality. Strict feasibility requires strict slack in every inequality.
\end{definition}
This refined qualification \cite{boyd2004convex,rockafellar1970convex} depends on the representation. On $\R$, the equality $x=0$ qualifies but $x^2\le0$ does not \cite{zhen2025unified}.

\begin{property}[Strong Lagrangian duality]\label{pr:slater}
If \eqref{e:convex-primal} satisfies Slater's condition and $p\in\R$, then $p=d=q(\lambda^*,\nu^*)$ for some $(\lambda^*,\nu^*)\in\mathcal Z$. Here $f,g_i$ need only be finite convex on $\mathcal X$. Lower semicontinuity of $f$ and a nonempty compact feasible sublevel set also ensure primal attainment.
\end{property}
For polyhedral $\mathcal X$ and affine $g_i$ with $f$ finite convex on $\R^n$, displaying all inequalities makes every feasible point qualify \cite{rockafellar1970convex}. Retaining the defining rows again cannot decrease the bound. For the right-hand side perturbation, the test $0\in\ri(\dom(v))$ is stronger and requires a feasible point in $\ri(\mathcal X)$ with every inequality strict, including affine rows. If $Bx=b$ meets $\mathcal X$ only on its relative boundary, even a finite dual supremum can be unattained (Example~\ref{ex:boundary}).

A finite convex $\phi$ on $\R^n$ is faithfully convex if affinity on any nondegenerate segment extends along its line \cite{rockafellar1971ordinary}. Equivalently, $\phi(x)=\theta(Mx+a)+\ip{\ell}{x}+\beta$ with $\theta$ strictly convex on $\R^r$, $M\in\R^{r\times n}$, $a\in\R^r$, $\ell\in\R^n$, $\beta\in\R$. Examples include convex quadratics, log-sum-exp, and $\sum_j|x_j|^{p_j}$ for $p_j>1$.
Weak analyticity requires only that constancy on such a segment extend along the line \cite{auslender2003asymptotic}.
\begin{property}[Zero gap under weak analyticity or strict slack]\label{pr:faithful}
In \eqref{e:convex-primal}, let $\mathcal X=\R^n$ and let $p$ be finite. If a feasible $x^0$ satisfies $g_i(x^0)<0$ for each $g_i$ lacking weak analyticity, then the value function for $g(x)\le u^1$, $Bx=b+u^2$ is closed at zero and $p=d$.
\end{property}
For the proof, write equalities as opposite inequalities and retain only the rows tight at every feasible point. Averaging gives a feasible point with all other rows strict, and interpolation toward it excludes slack in the retained system. Weak analyticity therefore extends each retained zero along lines through solutions, so the retained solution set is affine, and we translate it to a subspace $M$. Property~\ref{pr:slater} gives multipliers for the other rows yielding a finite convex Lagrangian $H$ with $\inf_M H=p$. The function $F(z)=\inf_{x\in M}H(z+x)$ on $M^\perp$ never takes $+\infty$ and is convex with $F(0)=p$, hence finite and continuous. The retained functions are invariant along $M$, and their common unit sublevel set in $M^\perp$ is bounded, since any recession ray would give further retained solutions. Thus projections of perturbed feasible points onto $M^\perp$ approach zero as the perturbations vanish. Subtracting the vanishing multiplier terms from $F$ gives a lower bound tending to $p$, so Property~\ref{pr:exact} applies.

Property~\ref{pr:faithful} covers convex quadratically constrained quadratic programs of finite value, even with no strict slack \cite{rockafellar1971ordinary}.

The Karush-Kuhn-Tucker (KKT) system combines feasibility and complementarity with Lagrangian stationarity \cite{rockafellar1970convex}.
\begin{definition}[Convex KKT system]\label{def:kkt}
A triple $(x^*,\lambda,\nu)\in\R^n\times\R^m\times\R^{\overline m}$ satisfies the KKT conditions for \eqref{e:convex-primal} if it satisfies primal feasibility ($x^*\in\mathcal X$, $g(x^*)\le0$, $Bx^*=b$), dual feasibility ($\lambda\ge0$), complementarity ($\lambda_i g_i(x^*)=0$ for every $i$), and stationarity,
\begin{equation*}
 0\in\partial f(x^*)+\sum_i\lambda_i\partial g_i(x^*)+B^\top \nu+N_{\mathcal X}(x^*).
\end{equation*}
\end{definition}

\begin{property}[Convex KKT conditions]\label{pr:kkt}
Every KKT triple certifies primal and dual optimality at equal values. Conversely, under Property~\ref{pr:slater} with $f,g_i$ finite convex on $\R^n$, every primal minimizer admits KKT multipliers.
\end{property}
The sum rule in Property~\ref{pr:subdiffcalc} identifies stationarity with Lagrangian minimization in Property~\ref{pr:saddle}.

In infinite dimensions, qualifications that are both necessary and sufficient for strong duality \cite{giuffre2026strong} complement multiplier results for optimization problems and variational inequalities \cite{daniele2007}. In Hilbert spaces, quasi-relative-interior qualifications for nonsmooth convex programs lead, in particular, to a dual for support vector machines with geometric constraints \cite{nam2026svm}.

\subsection{Countably many constraints and limit multipliers}\label{s:infinite}
With countably many constraints, positive individual slacks may have zero infimum, and a multiplier at the limit may be needed for attainment. We consider a special case of the setting in \cite{hkl2026}. Let $X$ be a real Banach space, $f_0:X\to\R\cup\{+\infty\}$ proper convex, and $f_k:X\to\R$ convex for $k\ge1$, with $(f_k(x))_{k\ge1}$ bounded for each $x$. Consider
\begin{equation}\label{e:countable}
p=\begin{optproblem}
  \inf_{x\in\dom(f_0)} & f_0(x)\\[2pt]
  \st & f_k(x)\le0,\quad\forall k\in\N.
\end{optproblem}
\end{equation}
To price the tail, put $f_\infty(x)=\limsup_{k\to\infty}f_k(x)$ and $f_k^+(x)=[f_k(x)]_+$. Write $\ell^1_+,\ell^\infty_+$ for nonnegative summable and nonnegative bounded sequences, respectively. For an integer $m\ge0$, set
\[
 \begin{aligned}
 L(x,\lambda,\gamma)&=f_0(x)+\sum_{k=1}^{\infty}\lambda_k f_k(x)+\gamma f_\infty(x),\\[2pt]
 L_m(x,\lambda)&=f_0(x)+\sum_{k=1}^{m}\lambda_k f_k(x)
             +\sum_{k>m}\lambda_k f_k^+(x).
 \end{aligned}
\]
The corresponding dual problems are
\begin{equation}\label{e:countableduals}
 d=\sup_{\lambda\in\ell^1_+,\,\gamma\ge0}\ \inf_{x\in\dom(f_0)}L(x,\lambda,\gamma),
 \qquad
 d_m=\sup_{\lambda\in\ell^\infty_+}\ \inf_{x\in\dom(f_0)}L_m(x,\lambda).
\end{equation}
The first series converges absolutely by pointwise boundedness. In $L_m$, the nonnegative tail may be infinite, and the finite sum is empty for $m=0$.

For finite $p$, $d\le d_m\le p$ \cite[Theorem~3.1]{hkl2026}. Both duals attain $p$ if some $\bar x\in\dom(f_0)$ satisfies $\sup_{k\ge1} f_k(\bar x)<0$.

\section{Fenchel duality}\label{s:split}

Fenchel duality separates two summands on a common space by conjugation \cite{fenchel1949conjugate}. In Fenchel-Rockafellar duality, a linear map couples their arguments \cite{rock1966fen,rockafellar1974conjugate}.

\subsection{Fenchel-Rockafellar duality}\label{s:fr}

For $h:\mathcal E\to\R\cup\{+\infty\}$, the starting identity is \cite{roos2020universal}
\begin{equation}\label{e:keystone}
 \inf_x h(x)=-\sup_x\{-h(x)\}=-h^*(0).
\end{equation}
A restriction $x\in\mathcal S$ replaces $h$ by $h+\delta_{\mathcal S}$. Perturbing a composite objective by $\Phi(x,u)=f(x)+g(Ax+u)$ yields the next pair (Appendix~\ref{s:recipe}).

\begin{definition}[Fenchel-Rockafellar dual]\label{def:frsplit}
Let $A:\mathcal E\to\mathcal W$ be linear and $f,g$ proper closed convex on $\mathcal E,\mathcal W$, respectively. With $D(y)=-f^*(-A^*y)-g^*(y)$, the primal and its Fenchel-Rockafellar dual are
\begin{equation}\label{e:fr}
p=\begin{optpair}
  \inf_{x\in\dom(f)} & f(x)+g(Ax) & \qquad d={} & \sup_{y\in\dom(g^*)} & -f^*(-A^*y)-g^*(y)\\[2pt]
  \st & Ax\in\dom(g), & & \st & -A^*y\in\dom(f^*).
\end{optpair}
\end{equation}
\end{definition}

In regression with coefficient penalty $f$ and loss $g$, $y$ belongs to prediction space and $A^*y$ to coefficient space \cite{boyd2004convex}.

\begin{property}[Splitting a linear composite]\label{pr:fenlag}
The equivalent formulation
\[
\begin{optproblem}
  \inf_{x\in\dom(f),\,z\in\dom(g)} & f(x)+g(z)\\[2pt]
  \st & Ax-z=0
\end{optproblem}
\]
has Lagrangian dual \eqref{e:fr}. For the free multiplier $y\in\mathcal W$,
\begin{equation*}
\begin{aligned}
 \inf_{x,z}\bigl\{f(x)+g(z)+\ip{y}{Ax-z}\bigr\}
 &=\inf_x\bigl\{f(x)+\ip{A^*y}{x}\bigr\}+\inf_z\bigl\{g(z)-\ip{y}{z}\bigr\}\\
 &=-f^*(-A^*y)-g^*(y)=D(y).
\end{aligned}
\end{equation*}
For $\mathcal E=\mathcal W=\R^n$ and $A=I_n$, the Fenchel pair is
\[
\inf_{x\in\dom(f)\cap\dom(g)}f(x)+g(x),\qquad
\sup_{y\in(-\dom(f^*))\cap\dom(g^*)}-f^*(-y)-g^*(y).
\]
\end{property}
For continuous $G:\R^n\to\R^m$ and proper convex $g$, splitting $\inf_x g(G(x))$ by $z=G(x)$ gives the Lagrangian $g(z)+\ip{y}{G(x)-z}$, and weak duality persists. At a saddle point with $G$ differentiable at $x$, $J_G(x)^\top y=0$ and $y\in\partial g(z)$. Some nonconvex composites admit exact duals by this construction \cite{latorre2025composite}.

Separability over scalar coordinates gives a stronger result than the general relative-interior criterion \cite{rockmono85}.
\begin{property}[Monotropic duality]\label{pr:monotropic}
For proper closed convex $f_j:\R\to\R\cup\{+\infty\}$ and a subspace $\mathcal V\subseteq\R^n$, set $f(x)=\sum_{j=1}^nf_j(x_j)$ and $g=\delta_{\mathcal V}$. Using $g^*=\delta_{\mathcal V^\perp}$ and reversing the dual sign in the Fenchel pair gives
\[
\inf_{x\in\mathcal V}\sum_{j=1}^nf_j(x_j),\qquad
\sup_{y\in\mathcal V^\perp}-\sum_{j=1}^nf_j^*(y_j).
\]
Feasibility requires $x_j\in\dom(f_j)$ and $y_j\in\dom(f_j^*)$ for all $j$. If either value is finite or both problems are feasible, the values are finite and equal. The gap is the sum of the residuals $f_j(x_j)+f_j^*(y_j)-x_jy_j$, so optimality is equivalent to $y_j\in\partial f_j(x_j)$ for all $j$.
\end{property}
For circulations in a network, $\mathcal V^\perp$ consists of potential differences \cite{rock1984network}, and each subgradient condition links the flow and the potential difference on one arc. Translation by a feasible flow permits nonzero supplies.

\subsection{Strong duality and primal recovery}\label{s:fenrecovery}

By Property~\ref{pr:gapmaster}, the gap at a feasible pair in \eqref{e:fr} is
\[
 \bigl[f(x)+f^*(-A^*y)+\ip{Ax}{y}\bigr]
 +\bigl[g(Ax)+g^*(y)-\ip{Ax}{y}\bigr].
\]
Both residuals are nonnegative without any qualification. The relative-interior test for equality has a polyhedral refinement \cite{rockafellar1970convex}.

\begin{property}[Fenchel-Rockafellar strong duality]\label{pr:fenchel}
If $A(\ri(\dom(f)))\cap\ri(\dom(g))\ne\varnothing$ in \eqref{e:fr}, then $p=d$, with dual attainment at finite value. For each polyhedral function, its domain may replace the relative interior.
\end{property}
For $f(x)=x+\delta_{\R_+}(x)$, $A=-1$, and $g=\delta_{\R_+}$, the conditions $x\ge0$ and $-x\ge0$ meet only at zero, so only the refined test applies, and both optima equal zero. Continuity of $g$ at some $Ax_0$ with $x_0\in\dom(f)$ and $g(Ax_0)$ finite also suffices \cite{rock1966fen}.

\begin{property}[Fenchel-Rockafellar optimality conditions]\label{pr:fenchelopt}
For finite objectives in \eqref{e:fr}, $f(x)+g(Ax)=D(y)$ exactly when $-A^*y\in\partial f(x)$ and $y\in\partial g(Ax)$.
\end{property}
By Fenchel-Young equality \cite{rockafellar1970convex}, any optimal $y$ at finite common value identifies the entire primal solution set $\{x\in\partial f^*(-A^*y):Ax\in\partial g^*(y)\}$.

For $\Phi(x,u)=f(x)+g(Ax+u)$, relative-interior calculus \cite{rockafellar1970convex} gives
\[
 \dom(v)=\dom(g)-A\dom(f),\qquad \ri(\dom(v))=\ri(\dom(g))-A\ri(\dom(f)),
\]
so the unrefined qualification is $0\in\ri(\dom(v))$.

\begin{property}[Primal-dual inclusion]\label{pr:fenincl}
If the values in \eqref{e:fr} are finite and equal, then $(x,y)$ is optimal if and only if
\[
 \begin{pmatrix}0\\0\end{pmatrix}\in\begin{pmatrix}0&A^*\\-A&0\end{pmatrix}\begin{pmatrix}x\\y\end{pmatrix}+\partial f(x)\times\partial g^*(y).
\]
\end{property}
At finite values, either Property~\ref{pr:fenchel} or its dual condition $0\in\ri(\dom(f^*))+A^*\ri(\dom(g^*))$ suffices for equality. The equivalence $y\in\partial g(Ax)\iff Ax\in\partial g^*(y)$ yields the skew-adjoint coupling used in primal-dual splitting \cite{chambolle2011first}.

\subsection{Subdifferential calculus}\label{s:subdiff}

Subgradient decompositions obey the same domain qualification \cite{rockafellar1970convex}.
\begin{property}[Sum and chain rules]\label{pr:subdiffcalc}
Let $f:\mathcal E\to\R\cup\{+\infty\}$ and $g:\mathcal W\to\R\cup\{+\infty\}$ be proper convex and $A:\mathcal E\to\mathcal W$ linear. For every $x$ (with empty subdifferentials outside the respective domains),
\[
 \partial f(x)+A^*\partial g(Ax)\subseteq\partial(f+g\circ A)(x),
\]
with equality if $A(\ri(\dom(f)))\cap\ri(\dom(g))\ne\varnothing$. As in Property~\ref{pr:fenchel}, the relative interior may be omitted for a polyhedral function.
\end{property}
Under the qualification, $s\in\partial(f+g\circ A)(x)$ gives a multiplier $y$ for the objective $f(z)-\ip{s}{z}+g(Az)$, with $s-A^*y\in\partial f(x)$ and $y\in\partial g(Ax)$. Indicators give the intersection and preimage rules below, and the sublevel rule is \cite[Theorem~23.7]{rockafellar1970convex}.

\begin{property}[Normal cone calculus]\label{pr:normalcalc}
For convex $\mathcal C_1,\mathcal C_2\subseteq\mathcal E$ with intersecting relative interiors, $N_{\mathcal C_1\cap\mathcal C_2}(x)=N_{\mathcal C_1}(x)+N_{\mathcal C_2}(x)$ for $x\in\mathcal C_1\cap\mathcal C_2$.
For linear $A:\mathcal E\to\mathcal W$ and convex $\mathcal Q\subseteq\mathcal W$ with $\operatorname{range}(A)\cap\ri(\mathcal Q)\ne\varnothing$, $N_{A^{-1}\mathcal Q}(x)=A^*N_{\mathcal Q}(Ax)$ for $Ax\in\mathcal Q$.
In both formulas, a polyhedral set may replace its relative interior.

For a proper convex $h:\mathcal E\to\R\cup\{+\infty\}$ and $\overline x$ with $\partial h(\overline x)\ne\varnothing$ and $h(\overline x)>\inf h$, the sublevel set satisfies
\[
 N_{\{x:h(x)\le h(\overline x)\}}(\overline x)=\cl(\R_+\partial h(\overline x)).
\]
\end{property}
These hypotheses cannot be omitted. Closed unit disks centered at $(-1,0)$ and $(1,0)$ intersect only at zero, where $N_{\mathcal C_1\cap\mathcal C_2}(0)=\R^2$ but $N_{\mathcal C_1}(0)+N_{\mathcal C_2}(0)=\R\times\{0\}$. For $h(x)=x^2$, $\partial h(0)=\{0\}$, whereas the normal cone of the zero sublevel set at zero is $\R$.

\subsection{Indicators, support functions, and perspectives}\label{s:perspectives}

For a closed convex cone $\mathcal K$, $\delta_{\mathcal K}^*=\sigma_{\mathcal K}=\delta_{-\mathcal K^*}$ \cite{rockafellar1970convex}. For sublevel sets, the analogous support formula involves a perspective.

\begin{definition}[Perspective function]\label{def:perspective}
For proper closed convex $h:\mathcal E\to\R\cup\{+\infty\}$, the \emph{perspective function} $h^{\mathrm{per}}:\mathcal E\times\R\to\R\cup\{+\infty\}$ is defined by
\[
 h^{\mathrm{per}}(x,\tau)=
 \begin{cases}
   \tau h\!\left(\frac{x}{\tau}\right), & \tau>0,\\[2pt]
   h^\infty(x),    & \tau=0,\\[2pt]
   +\infty,        & \tau<0,
 \end{cases}
\]
where $h^\infty$ is the recession function. Equivalently, $h^{\mathrm{per}}(x,\tau)=\sigma_{\operatorname{epi}(h^*)}(x,-\tau)$. Thus the perspective is proper, closed, and convex.
\end{definition}

Applied to $h=g^*$ for proper closed convex $g$, the definition gives $(g^*)^{\mathrm{per}}(w,\lambda)=\sigma_{\operatorname{epi}(g)}(w,-\lambda)$ for $\lambda\ge0$, which equals $\lambda g^*(w/\lambda)$ for $\lambda>0$ and $\sigma_{\dom(g)}(w)$ at $\lambda=0$ \cite{rockafellar1970convex,rockafellar1998variational}. At zero, only the domain matters, and the support value can be nonzero or infinite.

For proper closed convex $k$ on $\R^r$, $B\in\R^{r\times n}$, and $\lambda>0$, suppose the representation on the left holds for every $w$. Scaling $\tilde z=\lambda z$ gives \cite{roos2020universal}
\[
 g^*(w)=\begin{optpair}
  \inf_z & k(z) & \quad\Longrightarrow\quad (g^*)^{\mathrm{per}}(w,\lambda)={} & \inf_{\tilde z} & k^{\mathrm{per}}(\tilde z,\lambda)\\[2pt]
  \st & B^\top z=w & & \st & B^\top\tilde z=w.
\end{optpair}
\]
At $\lambda=0$, the lift requires separate justification.

Let $\mathcal S=\{x:g(x)\le0\}$ for a proper closed convex function $g:\R^n\to\R\cup\{+\infty\}$. If $g$ is affine and $\mathcal S$ is nonempty, or if some $x\in\ri(\dom(g))$ satisfies $g(x)<0$, then
\begin{equation}\label{e:roosidentity}
\sigma_{\mathcal S}(w)=\inf_{\lambda\ge0}(g^*)^{\mathrm{per}}(w,\lambda),\quad\forall w\in\R^n.
\end{equation}
The infimum is attained whenever the support value is finite \cite{roos2020universal,zhen2025unified}.

\subsection{Fenchel duality for convex inequality programs}\label{s:fenineq}
Each inequality contributes an epigraph support function \cite{roos2020universal,zhen2025unified}.
\begin{definition}[Fenchel dual of an inequality program]\label{def:fenineq}
Let $f,g_1,\ldots,g_m:\R^n\to\R\cup\{+\infty\}$ be proper closed convex. Write $w=(w^0,\ldots,w^m)$, where each $w^i\in\R^n$. The primal problem
\begin{equation}\label{e:fenineqprimal}
\begin{optproblem}
  \inf_{x\in\R^n} & f(x)\\[2pt]
  \st & g_i(x)\le0,\quad\forall i=1,\ldots,m,
\end{optproblem}
\end{equation}
has the Fenchel dual
\begin{equation}\label{e:fenineqdual}
\begin{optproblem}
  \sup_{\lambda\in\R^m_+,\,w} & -f^*(w^0)-\sum_{i=1}^m(g_i^*)^{\mathrm{per}}(w^i,\lambda_i)\\[5pt]
  \st & \textstyle\sum_{i=0}^m w^i=0.
\end{optproblem}
\end{equation}
\end{definition}
Finiteness requires
\[
 w^0\in\dom(f^*),\qquad
 (w^i,\lambda_i)\in\dom\bigl((g_i^*)^{\mathrm{per}}\bigr),\quad\forall i=1,\ldots,m.
\]
Each inequality thus contributes one closed convex function, which accounts for every multiplier scale, including the domain contribution at zero. The formulation evaluates each conjugate separately and couples their arguments only through a linear balance. Effective domains often impose equations that determine components of $w^i$ from $\lambda_i$, and substitution in the balance then eliminates entire vector blocks \cite{khademimarandisd2024}. An affine row $(a^i)^\top x\le b_i$, for instance, forces $w^i=\lambda_ia^i$ and contributes $\lambda_ib_i$ to the sum. Tables~\ref{t:calculus}, \ref{t:conj}, and~\ref{t:support} give the relevant rules, conjugates, and support functions.

When a conjugate itself requires optimization, lifting or direct Lagrangian minimization may be preferable \cite{beck2017,roos2020universal}.

For $\mathcal S=\bigcap_i\{x:g_i(x)\le0\}$, \eqref{e:keystone} gives $p=-(f+\delta_{\mathcal S})^*(0)$. Under the primal qualification below, the conjugate sum rule with its polyhedral refinement separates $f^*$ and the sublevel supports. Formula~\eqref{e:roosidentity} then gives \eqref{e:fenineqdual} \cite{roos2020universal}. The lower bound itself needs no qualification \cite{zhen2025unified}.

\begin{property}[Weak duality and optimality for the perspective formulation]\label{pr:fenineqweak}
For every feasible pair in \eqref{e:fenineqprimal} and \eqref{e:fenineqdual}, $(g_i^*)^{\mathrm{per}}(w^i,\lambda_i)\ge\ip{w^i}{x}$ for all $i$, including $\lambda_i=0$. The dual objective is at most $f(x)$. At finite objectives, equality holds exactly when $w^0\in\partial f(x)$ and, for each $i\ge1$, either $\lambda_i>0$, $g_i(x)=0$, and $w^i\in\lambda_i\partial g_i(x)$, or $\lambda_i=0$ and $w^i\in N_{\dom(g_i)}(x)$.
\end{property}
By balance, the gap is the Fenchel-Young residual of $f$ at $(x,w^0)$ plus the nonnegative differences $(g_i^*)^{\mathrm{per}}(w^i,\lambda_i)-\ip{w^i}{x}$, so equality holds exactly when all of these terms vanish.

A primal Slater point lies in $\ri(\dom(f))\cap\bigcap_{i=1}^m\ri(\dom(g_i))$, satisfies all rows, and has strict slack for each nonaffine row. A dual Slater point satisfies balance in the relative interior of the negative objective's domain, equivalently $w^0\in\ri(\dom(f^*))$, $\lambda_i>0$, and $w^i/\lambda_i\in\ri(\dom(g_i^*))$ for every $i\ge1$ \cite{zhen2025unified}.

\begin{property}[Strong duality for the perspective dual]\label{pr:fenineqstrong}
A Slater point of \eqref{e:fenineqprimal} or \eqref{e:fenineqdual} ensures equality of values and, at finite value, attainment on the opposite side.

If the primal feasible set $\{x\in\dom(f):g_i(x)\le0,\,\forall i\}$ is nonempty and bounded, the values agree and the primal attains its infimum. If the finite-objective dual feasible set is nonempty and bounded, the values agree and the dual attains its supremum.
\end{property}

Eliminating a primal variable fixed by a constraint can close a positive gap \cite{zhen2025unified}. Even the convention at zero scale can affect attainment. Consider
\[
-1=\begin{optproblem}
  \min_x & x\\[2pt]
  \st & \delta_{[-1,1]}(x)-1\le0.
\end{optproblem}
\]
Here $f^*=\delta_{\{1\}}$ forces $w^0=1$, hence $w^1=-1$. Since $g^*(s)=1+|s|$, the perspective $\lambda+|w^1|$ gives dual objective $-1-\lambda$ on $\R_+$, maximized at zero. The convention $0\cdot g\equiv0$ would instead give $(0\cdot g)^*=\delta_{\{0\}}$, excluding $w^1=-1$ at $\lambda=0$. The supremum would remain $-1$ but be unattained. This illustrates the boundary issue discussed in \cite{roos2020universal}.

For fixed $\lambda\in\R^m_{++}$, $q(\lambda)=-(f+\sum_i\lambda_i g_i)^*(0)$ equals the supremum over $w$ in \eqref{e:fenineqdual} when the relative interiors of all domains intersect. Otherwise $q(\lambda)$ can be larger \cite{zhen2025unified}. At zero, the perspective retains the support function of the domain, which in the preceding problem amounts to keeping $x\in[-1,1]$ in the subproblem. Dualizing balance recovers \eqref{e:fenineqprimal} by biconjugacy \cite{zhen2025unified,rockafellar1970convex}.

An explicit set constraint adds a support function. Let $\mathcal S\subseteq\R^n$ be nonempty convex, $f$ proper convex on $\R^n$, and $g_1,\ldots,g_m$ finite convex on $\R^n$. Suppose
\[
\begin{optproblem}
  \inf_{x\in\mathcal S} & f(x)\\[2pt]
  \st & g_i(x)\le0,\quad\forall i=1,\ldots,m
\end{optproblem}
\]
has a feasible point in $\dom(f)$. Its Fenchel-Lagrange dual \cite{bot2010conjugate} is
\begin{equation}\label{e:mix}
\begin{optproblem}
  \sup_{\lambda\in\R^m_+,\,z\in\R^n,\,w} & -f^*(w^0)-\sigma_{\mathcal S}(z)-\sum_{i=1}^m(\lambda_i g_i)^*(w^i)\\[5pt]
  \st & \textstyle z+\sum_{i=0}^m w^i=0.
\end{optproblem}
\end{equation}
If $p$ is finite and some feasible point in $\ri(\mathcal S)\cap\ri(\dom(f))$ has strict slack for all nonaffine rows, the dual attains $p$ by the sum rule and Slater's condition \cite{bot2010conjugate,rockafellar1970convex}. For $\mathcal S=\R^n$, finite dual value forces $z=0$.

A closedness condition can replace Slater's condition. Assume further that $\mathcal S$ is closed and $f$ is finite and continuous on $\R^n$. With $g=(g_1,\ldots,g_m)^\top$ and $\mathcal F=\{x\in\mathcal S:g(x)\le0\}\ne\varnothing$, define
\[
 \mathcal K_{\mathrm{cc}}=\bigcup_{\lambda\ge0}
   \left[\operatorname{epi}\big((\lambda^\top g)^*\big)
             +\operatorname{epi}(\sigma_{\mathcal S})\right].
\]
This Minkowski sum construction gives a convex cone \cite{botwanka}. For each $\lambda\ge0$, the exact conjugate sum rule for the continuous summands of $\lambda^\top g$ yields the separate vectors $w^i$ in \eqref{e:mix} \cite{rockafellar1970convex}.

\begin{property}[Closed cone constraint qualification]\label{pr:cccq}
If $\mathcal K_{\mathrm{cc}}$ is closed, then for every finite continuous convex $f$, the value $\inf_{x\in\mathcal F}f(x)$ equals the optimal value of \eqref{e:mix}, and the dual maximum is attained whenever this value is finite. Slater's condition (Definition~\ref{def:slater} with $\mathcal X=\mathcal S$) suffices for closedness.
\end{property}
Feasibility gives $\mathcal K_{\mathrm{cc}}\subseteq\operatorname{epi}(\sigma_{\mathcal F})$. Under Slater's condition, apply Property~\ref{pr:slater} to $-\ip{a}{x}$ whenever $\sigma_{\mathcal F}(a)$ is finite. Some $\lambda\ge0$ then gives $(\lambda^\top g+\delta_{\mathcal S})^*(a)=\sigma_{\mathcal F}(a)$, so exact convolution gives the reverse inclusion.

For affine rows on a polyhedron, LP duality gives $\mathcal K_{\mathrm{cc}}=\operatorname{epi}(\sigma_{\mathcal F})$. Adding the row $(a^\top x-b)^2\le0$ for an implied equality preserves this identity through a zero multiplier, yet it precludes Slater's condition when $a^\top x$ varies on $\mathcal S$.


\section{Linear and conic duality}\label{s:structured}

The domain of a conjugate determines the admissible dual slacks. For a nonpolyhedral cone, even the face containing the primal feasible set can affect dual attainment.

\subsection{Linear programming duality}\label{s:lp}

Let $A\in\R^{m\times n}$, $b\in\R^m$, and $c\in\R^n$. Retaining $x\in\R^n_+$ and dualizing $b-Ax\le0$ with $y\ge0$ gives the Lagrangian $b^\top y+(c-A^\top y)^\top x$. Its infimum over the orthant is $b^\top y$ if $A^\top y\le c$ and $-\infty$ otherwise, in agreement with the right-hand side perturbation in \eqref{e:cover-price}. This yields the standard pair \cite{dantzig1963linear}.
\begin{definition}[Dual of a covering linear program]\label{def:lpdual}
Write $a^j\in\R^m$ for the $j$th column of $A$. The covering linear program (LP) and its dual are
\begin{equation}\label{e:lp}
p=\begin{optpair}
  \inf_{x\in\R^n_+} & c^\top x & \qquad\quad d={} & \sup_{y\in\R^m_+} & b^\top y\\[2pt]
  \st & Ax\ge b, & & \st & A^\top y\le c.
\end{optpair}
\end{equation}
Row $i$ has price $y_i$, and column $j$ gives $(a^j)^\top y\le c_j$.
\end{definition}
For feasible pairs, $b^\top y\le y^\top Ax\le c^\top x$, and equality of the outer terms certifies optimality. Since dual feasibility is independent of $b$, one feasible $y$ supplies bounds for every right-hand side.

Replacing $Ax\ge b$ by $Ax=b$ frees the multipliers and gives the equality-form pair \cite{dantzig1963linear}
\begin{equation}\label{e:lp-equality}
p=\begin{optpair}
  \inf_{x\in\R^n_+} & c^\top x & \qquad\quad d={} & \sup_{y\in\R^m,\,r\in\R^n_+} & b^\top y\\[2pt]
  \st & Ax=b, & & \st & A^\top y+r=c.
\end{optpair}
\end{equation}
Here $r=c-A^\top y\in\R^n_+$ is the vector of reduced costs.

The feasible gap is $x^\top r$. Under strict feasibility on both sides, central path points have $x,r>0$, $x_jr_j=\mu$ for each $j$, and gap $n\mu$ for $\mu>0$ \cite{boyd2004convex,wright1997}.

Product cones encode all LP sign conventions \cite{dantzig1963linear}.
\begin{definition}[Linear program with mixed signs]\label{a:lpatlas}\label{def:lpmixed}
Let $\mathcal X$ be a product of factors $\R_+,\R_-,\R$ prescribing variable signs and $\mathcal K$ a product of $\R_+,\R_-,\{0\}$ prescribing signs of $Ax-b$. Duality preserves the half-lines and interchanges $\R$ and $\{0\}$. The pair is
\begin{equation}\label{e:atlasLPmin}
p=\begin{optpair}
  \inf_{x\in\mathcal X} & c^\top x & \qquad\quad d={} & \sup_{y\in\mathcal K^*} & b^\top y\\[2pt]
  \st & Ax-b\in\mathcal K, & & \st & c-A^\top y\in\mathcal X^*.
\end{optpair}
\end{equation}
For maximization under the same constraints, negating the objective and reversing the multiplier sign gives the dual
\[
\begin{optproblem}
  \inf_{y\in-\mathcal K^*} & b^\top y\\[2pt]
  \st & A^\top y-c\in\mathcal X^*.
\end{optproblem}
\]
\end{definition}
In \eqref{e:atlasLPmin}, the gap $y^\top(Ax-b)+x^\top(c-A^\top y)$ splits into nonnegative row and column contributions. For minimization with finite bounds $\underline x\le x\le\overline x$ on otherwise free variables, lower and upper bound multipliers $\alpha,\beta\in\R^n_+$ give $A^\top y+\alpha-\beta=c$ and add $\underline x^\top\alpha-\overline x^\top\beta$ to the dual objective.

\subsection{Complementarity and alternatives}\label{s:lpcomp}
The row and column contributions to the gap vanish separately at optimality \cite{dantzig1963linear,mehdiloozad2015}.
\begin{property}[Complementary slackness]\label{pr:lpcomp}\label{def:complementarity}
For feasible $(x,y)$ in \eqref{e:lp}, write $r=c-A^\top y$, $s=Ax-b$. The gap $c^\top x-b^\top y=x^\top r+y^\top s$ is nonnegative. Optimality is equivalent to complementarity, $x_jr_j=y_is_i=0$ for all $i,j$. Thus $x_j>0$ forces $(a^j)^\top y=c_j$, and $y_i>0$ forces $(Ax)_i=b_i$.
\end{property}
Strict complementarity additionally requires $x_j+r_j>0$ and $y_i+s_i>0$ for all $i,j$ \cite{goldmantucker,schrijver1986}. Such pairs form the product of the relative interiors of the optimal faces \cite{mehdiloozad2015}.
\begin{property}[Strictly complementary pairs]\label{pr:strict}
If the primal in \eqref{e:lp} is feasible with finite optimal value, a strictly complementary optimal pair exists. At such a pair, $r_j>0$ identifies exactly the columns with $x_j=0$ throughout the primal optimal face, and $y_i>0$ identifies exactly the rows tight throughout that face.
\end{property}
Existence follows from the theorems of the alternative below, applied to the skew-symmetric homogeneous system of the pair \cite{goldmantucker}.

Multipliers with the signs of Section~\ref{s:lp} also certify infeasibility \cite{schrijver1986}.
\begin{property}[Theorems of the alternative]\label{pr:farkas}\label{pr:gordan}\label{pr:stiemke}\label{pr:motzkin}
Let $A\in\R^{m\times n}$, $b\in\R^m$, and $B\in\R^{m'\times n}$. The unknowns are $x\in\R^n$, $w,y,z\in\R^m$, and $v\in\R^{m'}$. In each row below, exactly one of the two systems has a solution.
\begin{equation*}
\begin{aligned}
&\text{(Farkas)} && Ax=b,~x\ge0 &&\text{or}&& A^\top w\ge0,~b^\top w<0,\\[2pt]
&\text{(Gordan)} && Ax<0 &&\text{or}&& A^\top y=0,~y\ge0,~y\ne0,\\[2pt]
&\text{(Stiemke)} && Ax=0,~x>0 &&\text{or}&& A^\top y\ge0,~A^\top y\ne0,\\[2pt]
&\text{(Motzkin)} && Ax<0,~Bx\le0 &&\text{or}&& A^\top z+B^\top v=0,~z,v\ge0,~z\ne0.
\end{aligned}
\end{equation*}
\end{property}
In implication form, Farkas' alternative states that $A^\top w\ge0\Rightarrow b^\top w\ge0$ for all $w$ exactly when $b$ is a nonnegative combination of the columns of $A$. Motzkin's alternative gives Gordan's at $m'=0$. For the first three alternatives, see \cite{farkas1902,gordan1873,stiemke1915}.

\begin{property}[Strong LP duality]\label{pr:lpstrong}
For any finite-dimensional LP pair, including \eqref{e:lp}, a finite optimal value on either side implies $p=d$ and attainment on both sides.
\end{property}
Consequently two feasible LPs in a dual pair attain the same finite value. If exactly one is feasible, it is unbounded. Both can be infeasible \cite{dantzig1963linear,schrijver1986}.

\begin{property}[The dual of the dual]\label{pr:involution}
Negating the objective rewrites the dual in \eqref{e:lp} as the covering program
\[
\begin{optproblem}
  \inf_{y\ge0} & -b^\top y\\[2pt]
  \st & -A^\top y\ge-c.
\end{optproblem}
\]
Dualizing again and restoring the objective sign recovers the primal. For closed convex cones, the analogous involution follows from $\mathcal K^{**}=\mathcal K$.
\end{property}

\subsection{Conic programming duality}\label{s:cone}

\begin{definition}[Conic dual]\label{def:conicdual}
Let $\mathcal K\subseteq\mathcal E$ be a closed convex cone, $A:\mathcal E\to\mathcal W$ linear, $b\in\mathcal W$, and $c\in\mathcal E$. Dualizing $b-Ax=0$ while retaining $x\in\mathcal K$ gives
\begin{equation}\label{e:cone}
p=\begin{optpair}
  \inf_{x\in\mathcal K} & \ip{c}{x} & \qquad\quad d={} & \sup_{y\in\mathcal W} & \ip{b}{y}\\[2pt]
  \st & Ax=b, & & \st & c-A^*y\in\mathcal K^*.
\end{optpair}
\end{equation}
The unrestricted $y$ has associated slack $s=c-A^*y$.
\end{definition}
For the alternative formulation with $x$ free and $Ax-b\in\mathcal K\subseteq\mathcal W$, the dual maximizes $\ip{b}{y}$ over $y\in\mathcal K^*$ satisfying $A^*y=c$ \cite{boyd2004convex}.

Feasible pairs in \eqref{e:cone} have gap $\ip{c}{x}-\ip{b}{y}=\ip{s}{x}\ge0$ \cite{boyd2004convex,vandenberghe1996semidefinite}.

\begin{property}[Conic complementarity and KKT]\label{pr:conekkt}
The objectives of a feasible triple $(x,y,s)$ in \eqref{e:cone} agree exactly when $\ip{x}{s}=0$, or equivalently $0\in c-A^*y+N_{\mathcal K}(x)$. For a positive semidefinite primal variable $X$ and dual slack $S$, this is equivalent to $SX=0$.
\end{property}

\subsection{Semidefinite, second-order, exponential, and power cones}\label{s:sdpsoc}\label{s:expower}

Self-duality puts the variable and slack in the same cone in semidefinite programs (SDPs) and second-order cone programs (SOCPs) \cite{lobo1998socp,vandenberghe1996semidefinite}.

\begin{definition}[Semidefinite pair]\label{def:sdp}
For $C,A_1,\ldots,A_m\in\Sym^n$ and $b\in\R^m$, the map $\mathcal A:\Sym^n\to\R^m$ with $\mathcal A(X)_i=\ip{A_i}{X}$ has adjoint $\mathcal A^*(y)=\sum_{i=1}^my_iA_i$. Taking $\mathcal K=\Sym^n_+$ in \eqref{e:cone} yields
\begin{equation}\label{e:sdp}
\begin{optpair}
  \inf_{X\in\Sym^n_+} & \ip{C}{X} & \qquad\quad & \sup_{y\in\R^m} & b^\top y\\[2pt]
  \st & \ip{A_i}{X}=b_i,\quad\forall i=1,\ldots,m, & & \st & C-\textstyle\sum_{i=1}^m y_iA_i\succeq0.
\end{optpair}
\end{equation}
The dual constraint is a linear matrix inequality with dual slack $S=C-\sum_iy_iA_i\in\Sym^n_+$.
\end{definition}
\begin{property}[LP and SOCP as semidefinite programs]\label{pr:sdpembed}
Diagonal $C,A_i$ reduce \eqref{e:sdp} to \eqref{e:lp-equality} with $c_j=C_{jj}$ and $A_{ij}=(A_i)_{jj}$, since the possible diagonals of $X$ are precisely $\R^n_+$. For $m\ge2$, $(w,w_0)\in\mathcal L^m$ is equivalent to $\begin{pmatrix}w_0I_{m-1}&w\\ w^\top&w_0\end{pmatrix}\succeq0$. Hence every SOCP admits an SDP formulation.
\end{property}
Spectral variational formulas give further SDP pairs \cite{boyd2004convex,vandenberghe1996semidefinite}.
\begin{property}[Largest eigenvalue as a semidefinite pair]\label{pr:lambdamax}
With $m=1$, $A_1=I_n$, $b_1=1$, and cost $-C$ for $C\in\Sym^n$, negating both objectives in \eqref{e:sdp} and setting $t=-y$ gives
\begin{equation}\label{e:lambdamax}
\lambda_{\max}(C)=\begin{optpair}
  \min_{t\in\R} & t & \quad=\quad{} & \max_{X\in\Sym^n_+} & \ip{C}{X}\\[2pt]
  \st & tI_n-C\succeq0 & & \st & \tr(X)=1.
\end{optpair}
\end{equation}
Both problems are strictly feasible and attain their optima. If $v$ is a unit eigenvector associated with $\lambda_{\max}(C)$, then $X=vv^\top$ is a maximizer.
\end{property}

For a product of second-order cones, each block has a vector and a scalar multiplier \cite{lobo1998socp}.
\begin{definition}[Second-order cone pair]\label{def:socp}
For $i=1,\ldots,m$, let $A_i\in\R^{n_i\times n}$, $b^i,z^i\in\R^{n_i}$, $a^i,c\in\R^n$, and $\beta_i,w_i\in\R$. For the cone rows $(A_ix+b^i,(a^i)^\top x+\beta_i)\in\mathcal L^{n_i+1}$, write $z=(z^1,\ldots,z^m)$ and $w=(w_i)_{i=1}^m$. The pair is
\begin{equation*}
\begin{optpair}
  \inf_{x\in\R^n} & c^\top x & \qquad\quad & \sup_{z,w} & -\textstyle\sum_{i=1}^m\bigl((b^i)^\top z^i+\beta_iw_i\bigr)\\[2pt]
  \st & \|A_ix+b^i\|_2\le(a^i)^\top x+\beta_i,\quad\forall i, & & \st & \textstyle\sum_{i=1}^m(A_i^\top z^i+w_i a^i)=c,\\
  & & & & \|z^i\|_2\le w_i,\quad\forall i.
\end{optpair}
\end{equation*}
\end{definition}
The gap $\sum_i[w_i((a^i)^\top x+\beta_i)+(z^i)^\top(A_ix+b^i)]$ has one nonnegative term per block. After negating the dual objective, the blocks $(z^i,w_i)$ and balance equation fit \eqref{e:cone} with $\mathcal K=\prod_i\mathcal L^{n_i+1}$.

\begin{definition}[Exponential and power cones]\label{def:nonsym}
For $\alpha\in(0,1)$, the exponential and power cones are, respectively,
\[
\begin{aligned}
 \mathcal K_{\exp}&=\cl\{x\in\R^3:x_2>0,\ x_1\ge x_2\exp(x_3/x_2)\},\\
 \mathcal K_\alpha&=\{x\in\R^3:x_1,x_2\ge0,\ x_1^\alpha x_2^{1-\alpha}\ge|x_3|\}.
\end{aligned}
\]
Neither is self-dual under the standard inner product.
\end{definition}
Exponential cones represent hypographs of logarithms and entropy and epigraphs of log-sum-exp and relative entropy (Appendix~\ref{s:maxent}). Relative entropy also yields signomial relaxations \cite{chandrashah2016}. Power cone products represent $\ell_p$ balls, epigraphs of $|t|^p$ for $1<p<\infty$, and geometric mean hypographs. The cone determines the dual slack and informs barrier selection \cite{boyd2004convex}.

\subsection{Geometric programming}\label{s:gp}

Logarithmic coordinates expose the convexity of geometric programs, and log-sum-exp conjugacy supplies the entropy terms of the dual \cite{boyd2004convex}.

\begin{property}[Dual of a geometric program]\label{pr:gp}
Let $p_0(t)=\sum_{k=1}^K c_k\prod_{j=1}^n t_j^{a_{kj}}$ for $t\in\R^n_{++}$, $K\in\N$, $c_k>0$, $a_{kj}\in\R$. Set $t_j=e^{x_j}$, $\beta_k=\log c_k$, $a^k=(a_{kj})_{j=1}^n$. Then $\log p_0(t)$ is convex in $x$ and gives the pair
\begin{equation}\label{e:gp}
\inf_{x\in\R^n}\log\sum_{k=1}^K\exp\bigl((a^k)^\top x+\beta_k\bigr),\qquad
\begin{optproblem}
  \sup_{\zeta\in\Delta} & \sum_{k=1}^K(\zeta_k\beta_k-\zeta_k\log\zeta_k)\\[5pt]
  \st & \textstyle\sum_{k=1}^K\zeta_ka^k=0,
\end{optproblem}
\end{equation}
where $0\log0=0$. A constraint $\log\sum_k\exp((a^k)^\top x+\beta_k)\le0$ holds precisely when some $u\in\R^K$ satisfies $\sum_ku_k\le1$ and $(u_k,1,(a^k)^\top x+\beta_k)\in\mathcal K_{\exp}$ for every $k$. For an epigraph bound $\eta$ on the logarithmic objective, replace $\beta_k$ by $\beta_k-\eta$ in these cone constraints. Monomial equalities become affine in $x$.

The values in \eqref{e:gp} agree. They are finite precisely when $0\in\conv(\{a^1,\ldots,a^K\})$, in which case the dual attains its value. The primal attains its infimum precisely when $0\in\ri(\conv(\{a^1,\ldots,a^K\}))$.
\end{property}
Since log-sum-exp is finite everywhere, Property~\ref{pr:fenchel} gives the value assertion. Stationarity at a primal minimizer writes zero as a convex combination of the $a^k$ with positive weights, hence as a point of the relative interior. Conversely, when zero lies in the relative interior, the objective is coercive on the span of the $a^k$ and constant orthogonally to it.

Additional posynomial inequalities introduce a separate normalization for each block \cite{boyd2004convex,duffin1967geometric}.
\begin{property}[Dual of a constrained geometric program]\label{pr:gpcons}
Partition $\{1,\ldots,K\}$ into nonempty blocks $\mathcal J_0,\mathcal J_1,\ldots,\mathcal J_m$, and write $\ell_i(x)=\log\sum_{k\in\mathcal J_i}\exp((a^k)^\top x+\beta_k)$. The logarithmic primal and its dual are
\begin{equation*}
\begin{optproblem}
  \inf_{x\in\R^n} & \ell_0(x)\\[2pt]
  \st & \ell_i(x)\le0,\quad\forall i=1,\ldots,m,
\end{optproblem}
\end{equation*}
and
\begin{equation*}
\begin{optproblem}
  \sup_{\zeta\in\R^K_+,\,\lambda\in\R^m_+} & \textstyle\sum_{k=1}^K\zeta_k\beta_k-\sum_{k\in\mathcal J_0}\zeta_k\log\zeta_k-\sum_{i=1}^m\sum_{k\in\mathcal J_i}\zeta_k\log\dfrac{\zeta_k}{\lambda_i}\\[2pt]
  \st & \textstyle\sum_{k\in\mathcal J_0}\zeta_k=1,\quad\sum_{k\in\mathcal J_i}\zeta_k=\lambda_i,\quad\forall i=1,\ldots,m,\\
  & \textstyle\sum_{k=1}^K\zeta_ka^k=0,
\end{optproblem}
\end{equation*}
with $0\log\!\left(\frac{0}{\lambda_i}\right)=0$ also when $\lambda_i=0$, since every $\zeta_k$ in that block then vanishes. The dual has linear constraints and a concave objective. A finite primal value implies equality of values. If the primal also has a strictly feasible point, the dual attains its supremum.
\end{property}
Split $z_k=(a^k)^\top x+\beta_k$ and put $\lambda_0=1$. Conjugating the scaled log-sum-exp functions gives the entropy terms, with conjugate $\delta_{\{0\}}$ at $\lambda_i=0$. The split is exact at fixed $\lambda$ because these functions are finite everywhere (Property~\ref{pr:fenchel}). Analyticity of $\ell_i$ gives equality by Property~\ref{pr:faithful}, and strict feasibility gives attainment by Property~\ref{pr:slater}.

Dual attainment can fail without a strictly feasible point. Minimizing $1/t$ subject to $(t+t^{-1})/2\le1$ and $t>0$ leaves only $t=1$. With $x=\log t$, the logarithmic optimum is zero and $q(\lambda)=\inf_x\{-x+\lambda\log\cosh x\}$. The minimized expression vanishes at zero with derivative $-1$, so $q(\lambda)<0$ for every $\lambda\ge0$. For $\lambda>1$, the minimizer satisfies $\tanh x_\lambda=1/\lambda$. Thus $-x_\lambda\le q(\lambda)<0$ with $x_\lambda\to0$ as $\lambda\to\infty$, so the dual value zero is not attained.

The weighted arithmetic-geometric mean inequality gives the same dual bound directly, since the balance equation cancels all primal exponents \cite{duffin1967geometric}.

\subsection{Strong conic duality and facial reduction}\label{s:faces}
The conic Slater condition applies symmetrically to primal variables and dual slacks \cite{boyd2004convex}.
\begin{definition}[Strict feasibility of a conic pair]\label{def:conicslater}
For a full-dimensional pointed closed convex cone $\mathcal K$ in \eqref{e:cone}, strict feasibility requires $Ax=b$ for some $x\in\operatorname{int}(\mathcal K)$ on the primal side or $c-A^*y\in\operatorname{int}(\mathcal K^*)$ for some $y\in\mathcal W$ on the dual side.
\end{definition}

\begin{property}[Strong conic duality]\label{pr:conestrong}
For the pair \eqref{e:cone} under Definition~\ref{def:conicslater}, strict feasibility and a finite value on one side imply equality of values and attainment on the other side. If both sides are strictly feasible, the common value is finite and both sides attain it.
\end{property}
SDP strict feasibility requires a positive definite matrix or slack \cite{vandenberghe1996semidefinite}. Example~\ref{ex:sdp} illustrates the following cases, including a positive gap \cite{ramana1997exact}.

\begin{property}[Conic duality without strict feasibility]\label{pr:sdpfail}
A positive gap at finite values in \eqref{e:sdp} rules out strict feasibility on either side, yet both optima may be attained. With equal finite values, dual strict feasibility may coexist with primal attainment and an unattained dual supremum.

The primal may also be \emph{weakly infeasible}, meaning $b\in\cl(\mathcal A(\Sym^n_+))\setminus\mathcal A(\Sym^n_+)$. In this case, the dual can attain a finite optimum, yet no strict certificate of primal infeasibility exists in the sense of Property~\ref{pr:conefail}.
\end{property}

Strict separation detects $b\notin\cl(A\mathcal K)$ \cite{rockafellar1970convex}. Facial reduction restores relative strict feasibility in feasible systems, and a modified procedure can certify weak infeasibility \cite{borwein1981facial,pataki2013strong}.

\begin{property}[Facial reduction]\label{pr:face}
Suppose the primal in \eqref{e:cone} is feasible. For $w\in\mathcal W$ with $A^*w\in\mathcal K^*$ and $\ip{b}{w}=0$, every feasible $x$ lies in the face $\mathcal F=\mathcal K\cap(A^*w)^\perp$. Replacing $\mathcal K$ by $\mathcal F$ preserves primal feasibility and value, yielding
\begin{equation}\label{e:cone-face}
p_{\mathcal F}=\begin{optpair}
  \inf_{x\in\mathcal F} & \ip{c}{x} & \qquad\quad d_{\mathcal F}={} & \sup_{y\in\mathcal W} & \ip{b}{y}\\[2pt]
  \st & Ax=b, & & \st & c-A^*y\in\mathcal F^*.
\end{optpair}
\end{equation}
The dual slack now belongs to $\mathcal F^*\supseteq\mathcal K^*$. If the primal value is finite and a feasible point lies in $\ri(\mathcal F)$, the reduced dual attains the primal value.

Conversely, let $\mathcal K$ have nonempty interior. If no primal feasible point lies in $\operatorname{int}(\mathcal K)$, then there is a $w$ with $0\ne A^*w\in\mathcal K^*$ and $\ip{b}{w}=0$, and the corresponding face $\mathcal F$ is a proper subset of $\mathcal K$.
\end{property}
For the converse, a separator of $\{x:Ax=b\}$ and $\operatorname{int}(\mathcal K)$ belongs to $\mathcal K^*\cap\operatorname{range}(A^*)$ and vanishes at feasible points. Repetition within successive spans reaches the smallest face containing the feasible set, with a feasible point in its relative interior. In $\Sym^n_+$, the maximum rank drops at every proper reduction, allowing at most $n$ steps.

\begin{property}[A strict conic infeasibility certificate]\label{pr:conefail}
For \eqref{e:cone}, a vector $w\in\mathcal W$ with $A^*w\in\mathcal K^*$ and $\ip{b}{w}<0$ exists precisely when $b\notin\cl(A\mathcal K)$. Such a vector certifies primal infeasibility.
\end{property}

\subsection{An exact extended dual for semidefinite programs}\label{s:ramana}

Ramana's extended dual \cite{ramana1997exact} incorporates facial reduction into the dual variables. The formulation below follows \cite{lourenco2022ram}, with signs adapted to minimization.

\begin{property}[Exact extended SDP dual]\label{pr:ramana}
Let $A_1,\ldots,A_m,B\in\Sym^n$ and $c\in\R^m$, and suppose that the linear matrix inequality (LMI) problem
\begin{equation}\label{e:lmi}
p=\begin{optproblem}
  \inf_{x\in\R^m} & c^\top x\\[2pt]
  \st & \textstyle\sum_{i=1}^m x_iA_i-B\succeq0
\end{optproblem}
\end{equation}
is feasible. Set $U_0=0$. For $k=1,\ldots,n+1$, take $U_k\in\Sym^n$, $W_k\in\R^{n\times n}$, and $\beta_k\in\R$, and set $V_k=W_k+W_k^\top$. The extended dual is
\begin{equation}\label{e:ramana}
\begin{optproblem}
  \sup_{U_k,\,W_k,\,\beta_k} & \ip{B}{U_{n+1}+V_{n+1}}\\[2pt]
  \st & \ip{A_i}{U_{n+1}+V_{n+1}}=c_i,\quad\forall i=1,\ldots,m,\\
  & \ip{A_i}{U_k+V_k}=0,\quad \ip{B}{U_k+V_k}=0,\quad\forall i=1,\ldots,m,\ \forall k=1,\ldots,n,\\
  & \begin{pmatrix}U_{k-1}&W_k\\W_k^\top&\beta_kI_n\end{pmatrix}\succeq0,\quad U_k\succeq0,\quad\forall k=1,\ldots,n+1.
\end{optproblem}
\end{equation}
Its value equals $p$, and it attains this value when $p$ is finite.
\end{property}
Setting the first $n$ levels to zero forces $W_{n+1}=0$ and gives the ordinary dual. For a feasible slack $S=\sum_ix_iA_i-B$, induction over the block constraints gives $SU_k=0$ for $k\le n$ and $\ip{S}{V_k}=0$ for $k\le n+1$, so the gap is $c^\top x-\ip{B}{U_{n+1}+V_{n+1}}=\ip{S}{U_{n+1}}\ge0$.

The extended formulation has polynomial encoding size for rational data \cite{ramana1997exact,pataki2013strong}. For consistent $\mathcal A(X)=b$, a particular solution and a basis of $\ker(\mathcal A)$ give \eqref{e:lmi} up to an objective constant.

\section{Convex quadratic programming and Dorn duality}\label{s:dorn}

Dorn duality preserves polyhedral feasible sets and uses the same positive semidefinite matrix on both sides, even when singular \cite{dorn1960duality,mang94}. Throughout this section, $Q\in\Sym^n_+$, $A\in\R^{m\times n}$, $b\in\R^m$, and $c\in\R^n$.

\subsection{Construction of the Dorn dual}\label{s:dornconstruct}

The quadratic cost admits the affine supports
\[
 \tfrac{1}{2}x^\top Qx\ge (Qz)^\top x-\tfrac{1}{2}z^\top Qz,
\]
for $x,z\in\R^n$. If $x\ge0$ and $Ax\ge b$, the conditions $y\ge0$ and $Qz+c\ge A^\top y$ imply $(Qz+c)^\top x\ge b^\top y$.

\begin{definition}[Dorn dual]\label{def:dorn}
The convex quadratic covering problem and its \emph{Dorn dual} are
\begin{equation}\label{e:dorn-free-pair}
p=\begin{optpair}
  \inf_{x\in\R^n_+} & \tfrac12 x^\top Qx+c^\top x & \qquad d={} & \sup_{y\in\R^m_+,\,z\in\R^n} & b^\top y-\tfrac12 z^\top Qz\\[2pt]
  \st & Ax\ge b, & & \st & A^\top y-Qz\le c.
\end{optpair}
\end{equation}
\end{definition}
Here $y$ prices the rows and $z$ selects a support. The free-variable inequality form of Dorn duality \cite{dorn1960duality,mang94} has $x\in\R^n$ and $A^\top y-Qz=c$. Appending $x\ge0$ as rows and eliminating their nonnegative multipliers yields \eqref{e:dorn-free-pair}. In either form, replacing $Ax\ge b$ by $Ax=b$ frees $y$ by pairing opposite rows. These are the four pairs in Table~\ref{t:strong}. Each reduces to its LP counterpart at $Q=0$.

\subsection{Strong duality and primal recovery}\label{s:dornrecovery}
The forward and converse theorems \cite{mang94} transfer through these row operations.
\begin{property}[Strong duality and recovery for the Dorn dual]\label{pr:dornstrong}
For \eqref{e:dorn-free-pair} and the three variants just described, a finite optimal value on either side implies $p=d$ and attainment on both sides. Each primal minimizer $x^*$ admits a multiplier $y^*$ such that $(y^*,x^*)$ is dual optimal. Conversely, each dual maximizer $(y^*,z^*)$ admits a primal minimizer $x^*$ with $Qx^*=Qz^*$.
\end{property}
A quadratic bounded below on a nonempty polyhedron attains its minimum \cite{frank1956}. This covers both the primal and the negative dual objective, and no interior point is needed. A primal minimizer $x^*$ in \eqref{e:dorn-free-pair} also minimizes the linearized cost $(Qx^*+c)^\top x$ over the same polyhedron. The LP dual
\[
\begin{optproblem}
  \max_{y\ge0} & b^\top y\\[2pt]
  \st & A^\top y\le Qx^*+c
\end{optproblem}
\]
therefore supplies $y^*$ with $b^\top y^*=(Qx^*+c)^\top x^*$, and $(y^*,x^*)$ has dual objective $p$. Conversely, at a dual maximizer $(y^*,z^*)$, the multipliers of $A^\top y-Qz\le c$ form a primal minimizer $x^*$, with $Qx^*=Qz^*$ by stationarity in $z$ \cite{mang94}.

\begin{property}[Gap and recovery]\label{pr:dornrecover}
For feasible $x$ and $(y,z)$ in \eqref{e:dorn-free-pair} or its three variants, write $r=Qz+c-A^\top y\ge0$. For free $x$, we have $r=0$, and for equality rows $Ax-b=0$. The gap is
\begin{equation*}
 \tfrac{1}{2}(x-z)^\top Q(x-z)+y^\top (Ax-b)+r^\top x\ \ge0,
\end{equation*}
where the quadratic term vanishes precisely when $Q(x-z)=0$. Hence the pair is optimal if and only if $Qx=Qz$, $y^\top(Ax-b)=0$, and $r^\top x=0$.
\end{property}

If $Q\succ0$, then $x^*=z^*$ uniquely. For singular $Q$, feasibility and complementarity select all primal minimizers in $z^*+\ker(Q)$ by linear constraints (Example~\ref{ex:dornlag}).

\subsection{Comparison with the Lagrangian and Fenchel duals}\label{s:dorncompare}

For $h(x)=\tfrac12 x^\top Qx$, dualizing $Ax\ge b$ and $x\ge0$ with $y\ge0,r\ge0$ gives $b^\top y-h^*(A^\top y+r-c)$. Finiteness requires $A^\top y+r-c=Qz$ for some $z$, with $h^*(Qz)=\tfrac12 z^\top Qz$. Eliminating $r$ gives \eqref{e:dorn-free-pair}.

For free $x$, eliminating $z$ instead gives $s=A^\top y-c\in\operatorname{range}(Q)$ and $\tfrac12 z^\top Qz=\tfrac12 s^\top Q^\dagger s=h^*(s)$ (Table~\ref{t:conj}) \cite{rockafellar1998variational}. Alternatively, factor $Q=LL^\top$ with $L\in\R^{n\times k}$, $k=\operatorname{rank}(Q)$. Surjectivity of $L^\top$ allows $v=L^\top z$ as the auxiliary variable, giving, for $Ax\ge b$,
\[
d=\begin{optproblem}
  \sup_{y\in\R^m_+,\,v\in\R^k} & b^\top y-\tfrac12\|v\|_2^2\\[2pt]
  \st & A^\top y-Lv=c.
\end{optproblem}
\]
The $k$ auxiliary variables enforce the range restriction, and $v=L^\top x$ at an optimal pair.


\section{Duality in discrete optimization}\label{s:milp}

The rows retained with integrality determine the convex hull underlying a Lagrangian bound \cite{everett1963,fisher1981,geoffrion1974lagrangean,wolsey2021integer}. For submodular minimization, the Lov\'asz extension preserves the discrete minimum.

\subsection{Lagrangian relaxation}\label{s:lr}
Dualizing shared capacities separates multicommodity flows when costs are additive and no other constraints link commodities \cite{wolsey2021integer}.

\begin{definition}[Lagrangian relaxation of an integer program]\label{def:milprelax}
Let $\mathcal X\subseteq\R^n$ retain integrality and selected rows, as in $\mathcal X=\{x\in\mathbb Z^n_+:\widetilde A x\ge\widetilde b\}$. For $A\in\R^{m\times n}$, $b\in\R^m$, and $c\in\R^n$, dualizing $Ax\ge b$ gives
\begin{equation}\label{e:milppair}
p(b)=\begin{optproblem}
  \inf_{x\in\mathcal X} & c^\top x\\[2pt]
  \st & Ax\ge b,
\end{optproblem}\qquad
d(b)=\sup_{y\in\R^m_+}q_b(y),
\end{equation}
where
\begin{equation}\label{e:milprelax}
q_b(y)=\inf_{x\in\mathcal X}\{c^\top x+y^\top(b-Ax)\}.
\end{equation}
For rows $Ax=b$, take $y$ free. Write $x(y)$ for a minimizer in \eqref{e:milprelax} when one exists.
\end{definition}

For $y\ge0$, $q_b(y)\le d(b)\le p(b)$. A feasible $x(y)$ certifies both optima if all positively priced rows bind. For equality rows, feasibility suffices (Properties~\ref{pr:signsopt} and~\ref{pr:weak}).

\subsection{Convexification and the integrality property}\label{s:lrstrength}

Replacing $\mathcal X$ by $\conv(\mathcal X)$ leaves the infimum of the affine function in \eqref{e:milprelax} unchanged \cite{geoffrion1974lagrangean,wolsey2021integer}.

\begin{property}[Convexification of the retained set]\label{pr:hull}
Let $\mathcal X$ be a nonempty finite set or the set of integer or mixed-integer points of a rational polyhedron. Suppose that $\{x\in\conv(\mathcal X):Ax\ge b\}$ is nonempty and that $c^\top x$ is bounded below on this set. Then
\begin{equation}\label{e:hull}
d(b)=\begin{optproblem}
  \min_{x\in\conv(\mathcal X)} & c^\top x\\[2pt]
  \st & Ax\ge b.
\end{optproblem}
\end{equation}
The dual attains $d(b)$. For equality rows, the same assertions hold with the corresponding equalities in the hypothesis and in \eqref{e:hull}, and free multipliers.
\end{property}
In either case, $\conv(\mathcal X)$ is polyhedral \cite{meyer1974existence,schrijver1986}. Partial dualization of this LP and strong LP duality give \eqref{e:hull} and attainment.

Evaluating $q_b$ can be NP-hard even for a knapsack \cite{karp1972}. For $\mathcal X=\{x^1,\ldots,x^T\}$, each pattern $x^t$ contributes one row to the LP for $d(b)$ \cite{wolsey2021integer},
\[
\begin{optproblem}
  \sup_{y\ge0,\,\eta\in\R} & \eta\\[2pt]
  \st & \eta\le c^\top x^t+y^\top(b-Ax^t),\quad\forall t=1,\ldots,T.
\end{optproblem}
\]
Its dual is the Dantzig-Wolfe master LP \cite{dw}. The weights $\mu_t\ge0$ sum to one and give $x=\sum_t\mu_t x^t$ in \eqref{e:hull}.

The inclusion $\conv(\{x\in\mathcal X:Ax\ge b\})\subseteq\conv(\mathcal X)\cap\{x:Ax\ge b\}$ explains possible gaps. Equality gives exactness for every cost in Property~\ref{pr:hull}. By excluding fractional points, $\conv(\mathcal X)$ can give a stronger bound than the ordinary LP relaxation.

\begin{definition}[Integrality property]\label{def:milpintegrality}
Let $\mathcal P$ be the bounded polyhedron of retained linear constraints and $\mathcal X\ne\varnothing$ its mixed-integer points. The \emph{integrality property} holds if for every admissible $y$, the minima of $(c-A^\top y)^\top x$ over $\mathcal X$ and $\mathcal P$ agree. Requiring agreement for all linear costs is equivalent to $\mathcal P=\conv(\mathcal X)$.
\end{definition}
Only multiplier-generated costs matter for the bound \cite{geoffrion1974lagrangean}.
\begin{property}[Integrality property and the LP bound]\label{pr:milpintegrality}
If the relaxation has the integrality property, dualizing the complicating rows of \eqref{e:milppair} yields the value of the ordinary LP relaxation whenever that LP is feasible.
\end{property}
The two dual functions agree pointwise, so Property~\ref{pr:lpstrong} applies. The $1$-tree relaxation for the symmetric traveling salesman problem computes the subtour LP bound this way \cite{heldkarp1970,wolsey2021integer}.

In a separable master LP \cite{dw}, a basis count yields a version of the Shapley-Folkman lemma \cite{starr1969}.
\begin{property}[Few fractional blocks in a separable master]\label{pr:shapleyfolkman}
For $\mathcal X=\prod_{\ell=1}^{n_{\mathrm b}}\mathcal X_\ell$ with finite nonempty $\mathcal X_\ell\subseteq\R^{n_\ell}$, let $x^\ell$ denote block $\ell$. Minimize $\sum_\ell(c^\ell)^\top x^\ell$ on $\conv(\mathcal X)$ subject to $\sum_\ell A_\ell x^\ell=b$, with $c^\ell\in\R^{n_\ell}$, $A_\ell\in\R^{m\times n_\ell}$, and $b\in\R^m$. If feasible, the blockwise master has an optimum with multiple positive weights in at most $\min(m,n_{\mathrm b})$ blocks.

For nonempty $\mathcal S_\ell\subseteq\R^k$, every point in $\conv(\sum_\ell\mathcal S_\ell)$ is a sum of $s^\ell\in\conv(\mathcal S_\ell)$ with $s^\ell\in\mathcal S_\ell$ for all but at most $k$ indices.
\end{property}
An optimal basic solution has at most $m+n_{\mathrm b}$ positive weights, including at least one per block. For the geometric assertion, a finite convex combination of sums uses finite subsets of the $\mathcal S_\ell$. Apply the same count to these subsets with $k$ linking equations and zero cost.

The count alone does not control the gap. For some smooth block problems, including sparsity-constrained models, the nonconvexity of the relevant sums tends to zero and the Lagrangian bound is asymptotically tight \cite{dey2026shapley}.

\subsection{Supergradients and inexact subproblems}\label{s:subgrad}

In column generation \cite{dw}, the minimizing patterns supply new columns, and their residuals are the active slopes of the dual function \cite{lemarechal2001lagrangian,wolsey2021integer}.

\begin{property}[Supergradients for finite patterns]\label{pr:oracle}
For finite nonempty $\mathcal X$ in \eqref{e:milprelax}, put $L(r,y)=c^\top r+y^\top(b-Ar)$ and $q(y)=q_b(y)=\min_{r\in\mathcal X}L(r,y)$ on $\R^m$. For the set $\mathcal M(y)$ of minimizing patterns,
\[
 \partial^+q(y)=\conv\{b-Ar:r\in\mathcal M(y)\}.
\]
Thus $y$ maximizes $q$ on $\R^m$ exactly when the hull contains zero, even if every residual is nonzero. On a closed convex $\mathcal Y$, optimality of $y\in\mathcal Y$ is equivalent to $\partial^+q(y)\cap N_{\mathcal Y}(y)\ne\varnothing$.
\end{property}
Danskin's theorem \cite{danskin1967} gives the right directional derivative $q'(y;w)=\min_{r\in\mathcal M(y)}(b-Ar)^\top w$. The constrained test uses the sum rule for $-q+\delta_{\mathcal Y}$.

A certified error adjusts both the lower bound and the supporting inequality \cite{lemarechal2001lagrangian}.

\begin{property}[Inexact subproblem]\label{pr:oracleinexact}
In Property~\ref{pr:oracle}, let $y$ be dual feasible and $L(r,y)\le q(y)+\eta$ for $r\in\mathcal X$ and a certified finite $\eta\ge0$. Then $L(r,y)-\eta\le p(b)$ and $b-Ar$ is an $\eta$-supergradient,
\[
 q(\hat y)\le q(y)+(b-Ar)^\top (\hat y-y)+\eta,\quad\forall\hat y\in\R^m.
\]
\end{property}
Both assertions use $L(r,y)-\eta\le q(y)\le p(b)$ and $q(\hat y)\le L(r,\hat y)=L(r,y)+(b-Ar)^\top(\hat y-y)$. The corrected bound $L(r,y)-\eta$ can justify pruning at an incumbent cost before any primal optimizer is recovered.

\subsection{Lagrangian decomposition}\label{s:lrchoose}

For $A^jx\ge b^j$, $j=1,2$, with $A^j\in\R^{m_j\times n}$ and $b^j\in\R^{m_j}$, dualizing only the first group gives, under the hypotheses of Property~\ref{pr:hull}, the bound
\[
\begin{optproblem}
  \min_x & c^\top x\\[2pt]
  \st & x\in\conv(\mathcal X\cap\{x:A^2x\ge b^2\}),\quad A^1x\ge b^1.
\end{optproblem}
\]
This feasible set lies in $\conv(\mathcal X)$ and satisfies both groups, so the bound is at least as strong as that of joint dualization. In generalized assignment, dualizing capacity rows gives the LP value. Dualizing assignment rows leaves binary knapsacks and can strengthen the bound \cite{wolsey2021integer}. Pricing equality of two copies of the variables preserves both structures \cite{guignard1987lagrangean,guignardkim1987theory}.

\begin{property}[Lagrangian decomposition]\label{pr:decomp}
For nonempty finite $\mathcal X_1,\mathcal X_2\subseteq\R^n$ with intersecting hulls, split $c=c^1+c^2$. Pricing $x^1=x^2$ by free $y$ gives
\begin{equation}\label{e:consensusdecomp}
\sup_{y\in\R^n}\left\{\min_{x^1\in\mathcal X_1}(c^1+y)^\top x^1+\min_{x^2\in\mathcal X_2}(c^2-y)^\top x^2\right\}
=\min_{x\in\conv(\mathcal X_1)\cap\conv(\mathcal X_2)}c^\top x.
\end{equation}
The supremum in \eqref{e:consensusdecomp} is attained. Changing the cost split merely translates the set of optimal multipliers.
\end{property}
Apply Property~\ref{pr:hull} to $\mathcal X_1\times\mathcal X_2$ with linking equation $x^1=x^2$. Replacing $(c^1,c^2)$ by $(c^1+a,c^2-a)$ shifts $y$ to $y-a$. For mixed-integer points of rational polyhedra, the argument applies with inner infima if the cost is bounded below on the nonempty hull intersection.

\subsection{Dual solutions and cutting planes}\label{s:cuts}

When the master decision enters only the right-hand side of the recourse problem, it does not affect dual feasibility, and dual solutions give Benders cuts \cite{benders}.
\begin{property}[Exact projected epigraph and Benders cuts]\label{pr:benders}
Let $W\in\R^{m\times n}$, $T\in\R^{m\times k}$, $h\in\R^m$, and $d\in\R^n$. At master decision $z\in\R^k$, the recourse value is
\begin{equation}\label{e:bendersrecourse}
Q(z)=\begin{optproblem}
  \inf_{x\ge0} & d^\top x\\[2pt]
  \st & Wx=h-Tz.
\end{optproblem}
\end{equation}
Assume $\mathcal Y=\{y:W^\top y\le d\}$ is nonempty. A pair $(z,\theta)$ belongs to the epigraph of $Q$ if and only if
\begin{align*}
 r^\top (h-Tz)&\le0, &&\forall r:W^\top r\le0,\\[2pt]
 y^\top (h-Tz)&\le\theta, &&\forall y\in\mathcal Y.
\end{align*}
The first family characterizes feasibility by Property~\ref{pr:farkas}. At each $z$ with feasible recourse, some $y\in\mathcal Y$ gives $y^\top(h-Tz)=Q(z)$ by LP duality.
\end{property}

In disjunctive programming \cite{balas1979disjunctive,balas2010intro}, a lifted description of the closed hull \cite{balas1998hull} gives a separation LP.
\begin{property}[Disjunctive hull and cuts]\label{pr:disj}
Let $\mathcal P_\ell=\{x:A^\ell x\ge b^\ell\}\ne\varnothing$ for $A^\ell\in\R^{m_\ell\times n}$, $b^\ell\in\R^{m_\ell}$, $\ell=1,\ldots,n_{\mathrm d}$. The closed hull $\cl(\conv(\bigcup_\ell\mathcal P_\ell))$ is the projection onto $x$ of
\[
 \sum_\ell x^\ell=x,\qquad \sum_\ell\tau_\ell=1,\qquad
 \tau\ge0,\qquad A^\ell x^\ell\ge b^\ell\tau_\ell,\quad\forall\ell.
\]
Outside this projection, a Farkas multiplier yields a separating disjunctive cut.

For nonempty closed convex $\mathcal P_\ell$, replace the last inequalities by $\delta_{\mathcal P_\ell}^{\mathrm{per}}(x^\ell,\tau_\ell)\le0$. This means $x^\ell\in\tau_\ell\mathcal P_\ell$ at positive weight and $x^\ell\in\operatorname{rec}(\mathcal P_\ell)$ at zero. The closure of the projection equals the closed hull. The projection is closed if $\sum_\ell w^\ell=0$ with $w^\ell\in\operatorname{rec}(\mathcal P_\ell)$ implies $w^\ell\in\operatorname{lin}(\mathcal P_\ell)$ for every $\ell$.
\end{property}
The projection contains the convex hull, and each zero-weight term in $\operatorname{rec}(\mathcal P_\ell)$ is a limit of vanishing multiples of points of $\mathcal P_\ell$, so the projection lies in the closed hull. Polyhedral projections are closed. The general sufficient condition is the recession criterion for convex hulls of unions \cite{rockafellar1970convex}.

Splitting a binary variable on $x_j\le0$ or $x_j\ge1$ gives lift-and-project cuts \cite{balasceriacornuejols1993}. For $\mathcal V$-polyhedral cuts, points and rays from leaves of a partial branch-and-bound tree define an LP in the cut coefficients \cite{BalasKazachkov2026}.

In multistage stochastic mixed-integer linear programming, normalization of a Lagrangian dual can target maximum-depth or facet-defining cuts for the convexified epigraph of a stage value function \cite{fullner2026lagrangian}.

\subsection{Submodular minimization}\label{s:submodular}

The Lov\'asz extension \cite{lovasz1983submodular} converts submodular minimization into convex minimization on the cube. The greedy rule \cite{edmonds1970submodular,bach2013sub} identifies its supporting vectors.

\begin{definition}[Submodularity and the Lov\'asz extension]\label{def:submodular}
For $\mathcal N=\{1,\ldots,n\}$, $n\ge1$, write $y(\mathcal S)=\sum_{j\in\mathcal S}y_j$. A normalized $\Psi:2^{\mathcal N}\to\R$ with $\Psi(\varnothing)=0$ is \emph{submodular} if $\Psi(\mathcal S)+\Psi(\mathcal T)\ge\Psi(\mathcal S\cup\mathcal T)+\Psi(\mathcal S\cap\mathcal T)$ for all $\mathcal S,\mathcal T\subseteq\mathcal N$. For submodular $\Psi$, its base polytope and Lov\'asz extension are
\[
\begin{aligned}
 \mathcal B(\Psi)&=\{y\in\R^n:\ y(\mathcal S)\le\Psi(\mathcal S),\,\forall\mathcal S\subseteq\mathcal N,\ y(\mathcal N)=\Psi(\mathcal N)\},\\
 \Psi_{\mathrm{L}}(w)&=\max_{y\in\mathcal B(\Psi)}w^\top y=\sigma_{\mathcal B(\Psi)}(w).
\end{aligned}
\]
\end{definition}
\begin{property}[Greedy vertices and convexity]\label{pr:lovasz}
For submodular $\Psi$ in Definition~\ref{def:submodular}, order $w\in\R^n$ by $w_{\pi(1)}\ge\cdots\ge w_{\pi(n)}$. Put $\mathcal S_0=\varnothing$ and $\mathcal S_k=\{\pi(1),\ldots,\pi(k)\}$. Then $y_{\pi(k)}=\Psi(\mathcal S_k)-\Psi(\mathcal S_{k-1})$ defines a maximizer on $\mathcal B(\Psi)$ and $\Psi_{\mathrm L}(w)=\sum_k w_{\pi(k)}(\Psi(\mathcal S_k)-\Psi(\mathcal S_{k-1}))$. The extension is convex and positively homogeneous, and it equals $\Psi(\mathcal S)$ at the indicator vector $e_{\mathcal S}$. For any normalized set function, this interpolation is convex exactly when the function is submodular.
\end{property}
The base polytope gives a dual certificate for the discrete minimum \cite{iwata2001,bach2013sub,fujishige2005submodular}.
\begin{property}[Submodular min-max formula]\label{pr:submoddual}
For normalized submodular $\Psi$, the problems
\begin{equation}\label{e:submoddual}
p=\min_{\mathcal S\subseteq\mathcal N}\Psi(\mathcal S),\qquad\quad
d=\max_{y\in\mathcal B(\Psi)}\sum_{j=1}^n y_j^-,\qquad y_j^-=\min\{y_j,0\}
\end{equation}
attain the same value. A feasible pair is optimal precisely when $y(\mathcal S)=\Psi(\mathcal S)$, $y_j\le0$ on $\mathcal S$, and $y_j\ge0$ off $\mathcal S$.
\end{property}

On the cube, $\Psi_{\mathrm L}(w)$ is a convex combination of the values of $\Psi$ on the chain $\mathcal S_0\subset\cdots\subset\mathcal S_n$, so its minimum over $[0,1]^n$ equals the discrete minimum \cite{lovasz1983submodular}. The pair then follows from \eqref{e:fr} with $A=I_n$, $f=\delta_{[0,1]^n}$, and $g=\sigma_{\mathcal B(\Psi)}$, since $g^*=\delta_{\mathcal B(\Psi)}$ and $-f^*(-y)=\sum_j y_j^-$. The minimum-norm point $y^*$ of the base is dual optimal and $\{j:y_j^*<0\}$ minimizes $\Psi$ \cite{fujishige2005submodular,bach2013sub}.

\section{Duality beyond affine certificates}\label{s:discrete}
For fixed perturbations, subadditive prices exploit addition of feasible plans, surrogate constraints select half-spaces of perturbations, and augmented Lagrangians penalize violations.

\subsection{Generalized conjugacy}\label{s:gcoupling}
Replacing the inner product by a coupling extends the envelope construction to sets without a linear structure \cite{martinezsinger,rubinov2002zero}.

\begin{definition}[Conjugacy under a coupling]\label{def:cconjugate}
For nonempty sets $\mathcal U,\mathcal Y$, a coupling $c:\mathcal U\times\mathcal Y\to\R$, and proper $v:\mathcal U\to\R\cup\{+\infty\}$, the conjugate and biconjugate are
\begin{equation}\label{e:coupling-envelope}
 v^c(y)=\sup_{u\in\mathcal U}\{c(u,y)-v(u)\},\qquad
 v^{cc}(u)=\sup_{y\in\mathcal Y}\{c(u,y)-v^c(y)\}.
\end{equation}
\end{definition}

\begin{property}[Envelope for a prescribed coupling]\label{pr:couplinghull}
The biconjugate $v^{cc}$ in \eqref{e:coupling-envelope} is the pointwise supremum of minorants $c(\cdot,y)-a$ of $v$ with $y\in\mathcal Y$, $a\in\R$.
\end{property}
An admissible shift must satisfy $a\ge v^c(y)$, so $v^c(y)=+\infty$ excludes all real shifts.

The inner product recovers \eqref{e:master}. For finite $v(0)$, the class $\mathcal H$ of $h_y=c(\cdot,y)-c(0,y)$ gives $b_{\mathcal H}=\sup_y\{c(0,y)-v^c(y)\}=v^{cc}(0)$.

On $\R^m$, the coupling $c_\rho(u,s)=\ip{s}{u}-\rho\psi(u)$ gives the augmented bounds in Section~\ref{s:aug} when $\rho\ge0$, $\psi$ is finite and nonnegative, and $\psi(0)=0$. Generalized conjugacy also yields converse and total duality in evenly convex optimization \cite{fajardo2021evenly} and duals for composite differences \cite{fang2026dc}.

An intersection condition gives another test for exactness \cite{bednarczuksyga2025}. Let $\Phi$ be real-valued on $\mathcal X\times\mathcal U$ with both sets nonempty, $v(u)=\inf_{x\in\mathcal X}\Phi(x,u)$, and $v(u^0)$ finite. For $\xi$ in a nonempty convex family $\Xi$ of real functions on $\mathcal U$, put
\[
 L(x,\xi)=\xi(u^0)+\inf_{u\in\mathcal U}\{\Phi(x,u)-\xi(u)\}.
\]
Then $\sup_{\xi\in\Xi}\inf_x L(x,\xi)$ is the bound in Definition~\ref{def:certclass} for $h_\xi=\xi-\xi(u^0)$ at nominal datum $u^0$.

Suppose $L$ is finite and a family $\mathcal G$ of real functions on $\mathcal X$ contains the constants. The bound equals $v(u^0)$ precisely when, for each $\alpha<v(u^0)$, some $\xi_i\in\Xi$ and $\phi_i\in\mathcal G$ satisfy $\phi_i\le L(\cdot,\xi_i)$ for $i=1,2$ and $t\phi_1+(1-t)\phi_2\ge\alpha$ on $\mathcal X$ for some $t\in[0,1]$.

By concavity in $\xi$, $t\xi_1+(1-t)\xi_2$ certifies $\alpha$. Conversely, exactness supplies $\xi_1=\xi_2$ with $\inf_x L(x,\xi_1)>\alpha$, so take $\phi_1=\phi_2=\alpha$. Dependence on $\alpha$ allows nonattainment. More general intersection criteria and applications to optimal transport appear in \cite{bednarczuksyga2025}.

\subsection{Subadditive duality}\label{s:subadd}

Combining production plans explains subadditivity of minimum cost. For integer maximization over $Ax\le b$, $x\ge0$, with integral $A,b$, one uses nondecreasing superadditive prices $H$ on $\R^m$ \cite{wolsey1981integer}. Sign reversal gives $F(u)=-H(-u)$. The minimization dual below uses only attainable data \cite{angulo2024}.

\begin{definition}[Subadditive dual]\label{def:subadditive}
Let $A\in\R^{m\times n}$, $G\in\R^{m\times k}$, $b\in\R^m$, $c\in\R^n$, and $d\in\R^k$. The equality-constrained mixed-integer primal is
\begin{equation}\label{e:subpair}
p(b)=\begin{optproblem}
  \inf_{x\in\mathbb{Z}^n_+,\,t\in\R^k_+} & c^\top x+d^\top t\\[2pt]
  \st & Ax+Gt=b.
\end{optproblem}
\end{equation}
Let $a^j,g^j$ denote the columns of $A,G$, respectively. On $\mathcal D=A\mathbb{Z}^n_++G\R^k_+$, take the class $\mathcal F_{\mathcal D}$ of $F:\mathcal D\to\R$ with $F(0)=0$, $F(u+v)\le F(u)+F(v)$ for all $u,v\in\mathcal D$, and
\begin{equation}\label{e:sub}
 F(a^j)\le c_j,\quad\forall j=1,\ldots,n,\qquad F(\alpha g^j)\le \alpha d_j,\quad\forall j=1,\ldots,k,\ \forall\alpha\ge0.
\end{equation}
For $b\in\mathcal D$, the subadditive dual of \eqref{e:subpair} is
\begin{equation}\label{e:functional-price}
\sup_{F\in\mathcal F_{\mathcal D}}F(b).
\end{equation}
\end{definition}
For covering rows $Ax+Gt\ge b$, subtract a nonnegative slack vector. On $\mathcal D-\R^m_+$, the slack tests $F(-\alpha e^{(i)})\le0$ for all $\alpha\ge0$ and $i$ are equivalent to monotonicity, since $u\le\hat u$ implies $F(u)\le F(\hat u)+F(u-\hat u)\le F(\hat u)$ and $F(0)=0$.

\begin{property}[Weak subadditive duality]\label{pr:subadd}
Every $F\in\mathcal F_{\mathcal D}$ satisfies $F(b)\le p(b)$ for all $b\in\mathcal D$.
\end{property}
For any feasible plan, apply subadditivity to $x_j$ copies of $a^j$ and to the scaled columns $t_jg^j$, then use \eqref{e:sub}.

The full-space formulation \cite{gr2010ip} replaces the continuous tests by $\limsup_{\tau\downarrow0}F(\tau g^j)/\tau\le d_j$. Equivalence follows from $F(\alpha g^j)\le N F((\alpha/N)g^j)$ for $\alpha>0$ and $N\in\N$.

\begin{property}[Simultaneous attainment]\label{pr:subaddstrong}
If the value function $p$ of \eqref{e:subpair} is finite throughout $\mathcal D$, then $F=p$ attains the supremum in \eqref{e:functional-price} for every $b\in\mathcal D$.
\end{property}
Finiteness excludes negative-cost plans of zero output by repetition, so $p(0)=0$. Adding approximate minimizers proves subadditivity, and single-column decisions give \eqref{e:sub} \cite{angulo2024}.

For rational $A,G$, finiteness at one attainable $b$ suffices. If the problem were unbounded elsewhere on $\mathcal D$, the cone $\{(r,s)\ge0:Ar+Gs=0\}$ would contain a rational direction of negative cost, and scaling it to make $r$ integral would give descent from every feasible plan.

Linear prices $F(u)=y^\top u$ give $A^\top y\le c$, $G^\top y\le d$, the dual of the continuous relaxation.

Under Property~\ref{pr:subaddstrong}, set $v(u)=p(b+u)$ on $\mathcal D-b$ and $h_F(u)=F(b+u)-F(b)$ for $F\in\mathcal F_{\mathcal D}$. Then $v-h_F\ge F(b)$ with equality at $-b$, so \eqref{e:priceclass} gives intercept $F(b)$.

Evaluating $F=p$ can be NP-hard \cite{karp1972}. Pointwise strong duality on $\R^m$ holds for rational $A,G$ and finite primal value \cite{gr2010ip}. Related certificates include Gomory-Johnson inequalities $\sum_a n_a\pi(a)\ge1$ for feasible multiplicities in a group problem \cite{gj1972} and inference duals for logic-based Benders cuts \cite{hooker2003}. In conic mixed-integer programming, a strictly feasible mixed-integer point and a finite primal value suffice in the setting of \cite{moran2012strong}. For closed, convex, pointed cones with nonempty interior, feasibility of both the primal and its subadditive dual suffices for strong duality \cite{conicmip}.

\subsection{Surrogate duality}\label{s:surrogate}

A surrogate multiplier aggregates rows into one constraint \cite{glover1975}.

\begin{definition}[Surrogate relaxation and dual]\label{def:surrogate}
Let $\mathcal X\ne\varnothing$, $f:\mathcal X\to\R$, and $g:\mathcal X\to\R^m$. In minimizing $f$ on $\mathcal X$ subject to $g\le0$, replace these rows by $\mu^\top g\le0$ for $\mu\in\R^m_+$. The surrogate dual is
\begin{equation}\label{e:surrogatepair}
\sup_{\mu\ge0}s(\mu),\qquad\quad
s(\mu)=\begin{optproblem}
  \inf_{x\in\mathcal X} & f(x)\\[2pt]
  \st & \mu^\top g(x)\le0.
\end{optproblem}
\end{equation}
\end{definition}

\begin{property}[Surrogate versus Lagrangian relaxation]\label{pr:surrogate}
Suppose the original problem of Definition~\ref{def:surrogate} is feasible with infimum $p$. Write $\mathcal S(\mu)=\{x\in\mathcal X:\mu^\top g(x)\le0\}$. For every $\mu\ge0$,
\[
 \sup_{t\ge0}\inf_{x\in\mathcal X}[f(x)+t \mu^\top g(x)]
 \le \inf_{x\in\mathcal S(\mu)} f(x)\le p.
\]
For finite $\mathcal X$, both infima over $x$ are minima.
\end{property}
Positive scaling preserves $\mathcal S(\mu)$ \cite{glover1975}, on which $t\mu^\top g\le0$. Since $\mathcal S(\mu)$ contains the feasible set and $t\mu$ ranges over the orthant as $t,\mu$ vary, the surrogate bound dominates the Lagrangian bound.

\subsection{Quasiconvex duality}\label{s:quasiconvex}

In Definition~\ref{def:surrogate}, let $v(u)=\inf\{f(x):x\in\mathcal X,\ g(x)\le u\}$ with $v(0)$ finite. For $\mu\ge0$, the half-space $\{u:\mu^\top u\le0\}$ gives
\[
 h_\mu(u)=
 \begin{cases}0,&\mu^\top u\le0,\\-\infty,&\mu^\top u>0,\end{cases}
 \qquad
 \inf_u\{v(u)-h_\mu(u)\}
 =\inf_{\mu^\top u\le0}v(u)=s(\mu).
\]
If $g(x)\le u$ and $\mu^\top u\le0$, then $\mu^\top g(x)\le0$, and conversely one can take $u=g(x)$. For $m\ge1$, neither the surrogate nor the linear class contains the other. Only the zero function belongs to both.

Each $h_\mu$ is quasi-affine, with convex sublevel and superlevel sets. A supremum of such minorants is quasiconvex by intersection of sublevel sets. Level-set conjugations include the Diewert-Crouzeix construction \cite{penotvolle1990,thach1995}.

\subsection{Augmented Lagrangian duality}\label{s:aug}

The norm-penalty dual in \cite{gasimov2002augmented} varies both multiplier and penalty. Fixing the penalty isolates its effect on the minorants.

\begin{definition}[Augmented Lagrangian dual at a fixed penalty]\label{def:augmented}
Let $f:\R^n\to\R\cup\{+\infty\}$, $r:\R^n\to\R^m$, $v(u)=\inf_{r(x)=u}f(x)$, and $\psi:\R^m\to[0,\infty)$ with $\psi(0)=0$. For $\rho\ge0$ and slope $s\in\R^m$, define
\[
 q_\rho(s)=\inf_x\{f(x)+\rho\psi(r(x))-\ip{s}{r(x)}\}
 =\inf_u\{v(u)+\rho\psi(u)-\ip{s}{u}\}.
\]
The primal and augmented dual values are
\begin{equation}\label{e:augmentedpair}
p=v(0)=\begin{optproblem}
  \inf_{x\in\R^n} & f(x)\\[2pt]
  \st & r(x)=0,
\end{optproblem}\qquad\quad
d_\rho=\sup_{s\in\R^m}q_\rho(s).
\end{equation}
\end{definition}
The penalty vanishes at feasible points, so $q_\rho(s)\le p$. For finite $p$, equality holds precisely when $v(u)\ge v(0)+\ip{s}{u}-\rho\psi(u)$ for every $u\in\R^m$.

Increasing $\rho$ preserves all supporting multipliers. At $\rho=0$, the minorants are affine. For proper convex $v$, $\rho>0$, and $\psi=\frac12\|\cdot\|_2^2$, strong convexity gives $q_\rho=-(v+\rho\psi)^*$ a $1/\rho$-Lipschitz gradient \cite{beck2017}. Closing $v$ leaves the penalized conjugate unchanged.

The equality multiplier in $L(x,\nu)=f(x)+\nu^\top r(x)$ is $\nu=-s$. For a norm penalty and an attained minimum, the support inequality gives the saddle criterion \cite{gasimov2002augmented}. If $v(u)=v(0)-|u|$ and $s=0$, then $\psi(u)=|u|$ suffices for $\rho\ge1$, whereas no finite quadratic penalty works near zero. For related zero-gap tests, see \cite{rubinov2002zero}.

For proper $v$ with $v(0)$ finite, $v^{c_\rho}(s)=-q_\rho(s)$ and $d_\rho=v^{c_\rho c_\rho}(0)$. If $v$ takes the value $-\infty$, then $q_\rho\equiv-\infty$. When $\rho$ is optimized as well, abstract convexity at zero gives equality for nonincreasing value functions that are lower semicontinuous there, under conditions on $\psi$ that do not require convexity \cite{nedic2007abstract}.

The threshold for a norm penalty is the dual norm of a multiplier \cite{han1979}, and a global support suffices even without attainment.
\begin{property}[Value exactness of a norm penalty]\label{pr:penalty}
Fix a norm on the residual space in Definition~\ref{def:augmented} and suppose $v(0)$ is finite and $v(u)\ge v(0)+s^\top u$ globally for a multiplier $s$. Then $\inf_x(f(x)+\rho\|r(x)\|)=v(0)$ for every $\rho\ge\|s\|_*$. If $\rho>\|s\|_*$, the penalized and constrained problems have the same minimizers, possibly none.
\end{property}
The support inequality gives $f(x)+\rho\|r(x)\|\ge v(0)+(\rho-\|s\|_*)\|r(x)\|$, while restriction to $r(x)=0$ gives the reverse bound on the infimum.

Eliminating nonnegative slacks gives the inequality formulation \cite{rockafellar1973dual,rockafellar1976augmented}. For fixed $x$, minimizing $\lambda^\top u+\tfrac{\rho}{2}\|u\|_2^2$ over $u\ge g(x)$ yields $u_i=\max\{g_i(x),-\lambda_i/\rho\}$.
\begin{definition}[Augmented Lagrangian for inequality rows]\label{def:augineq}
For $f$ as in Definition~\ref{def:augmented} and $g:\R^n\to\R^m$, set $v(u)=\inf_{g(x)\le u}f(x)$. With $\psi(u)=\frac12\|u\|_2^2$, $\rho>0$, and $\lambda=-s$, the augmented Lagrangian is
\begin{equation}\label{e:augineq}
L_\rho(x,\lambda)=f(x)+\frac{1}{2\rho}\sum_{i=1}^m\Bigl([\lambda_i+\rho g_i(x)]_+^2-\lambda_i^2\Bigr),\qquad\lambda\in\R^m,~\rho>0,
\end{equation}
and the augmented dual is $\sup_{\lambda\in\R^m}\inf_xL_\rho(x,\lambda)$.
\end{definition}

\begin{property}[Smoothness at the threshold]\label{pr:augineq}
In \eqref{e:augineq}, the $i$th term is constant on $\{x:\lambda_i+\rho g_i(x)\le0\}$. If $f$ and $g$ are continuously differentiable, so is $L_\rho(\cdot,\lambda)$.
\end{property}

\begin{property}[Multiplier update as a proximal step]\label{pr:augprox}
For finite convex $f,g_i$ on $\R^n$, set $q(\lambda)=\inf_x\{f(x)+\lambda^\top g(x)\}$. Take $\lambda^k\ge0$ and $\rho>0$. If $x^{k+1}$ minimizes $L_\rho(\cdot,\lambda^k)$ globally, then
\[
 \lambda^{k+1}=[\lambda^k+\rho g(x^{k+1})]_+
 \in\operatorname*{arg\,max}_{\lambda\ge0}\left\{q(\lambda)-\frac{\|\lambda-\lambda^k\|_2^2}{2\rho}\right\},
\]
where the maximizer is unique.
\end{property}
The regularized dual \cite{rockafellar1973dual} also controls inexact updates \cite{rockafellar1976augmented}. Under the same hypotheses, if $L_\rho(\hat x,\lambda^k)\le\inf_x L_\rho(x,\lambda^k)+\varepsilon$, then $\|[\lambda^k+\rho g(\hat x)]_+-\lambda^{k+1}\|_2^2\le2\rho\varepsilon$.

Both statements follow from the saddle function $f(x)+\lambda^\top g(x)-\|\lambda-\lambda^k\|_2^2/(2\rho)$. Its maximum over $\lambda\ge0$ is $L_\rho(x,\lambda^k)$, attained at $[\lambda^k+\rho g(x)]_+$, and strong concavity in $\lambda$ bounds the squared update error by $2\rho\varepsilon$.

Set $F=-q$ on $\R^m_+$ and $F=+\infty$ elsewhere. If $q$ is finite at some nonnegative multiplier, $F$ is proper closed convex. For $\rho>0$, its Moreau envelope is
\[
 F_\rho(z)=\min_{\lambda\in\R^m}\left\{F(\lambda)+\frac{1}{2\rho}\|\lambda-z\|_2^2\right\}.
\]
With $J_\rho(z)$ the unique minimizer, the envelope identities \cite[Corollary~6.56 and Theorem~6.60]{beck2017} give
\[
 (F_\rho)^*(s)=F^*(s)+\tfrac{\rho}{2}\|s\|_2^2,\qquad
 \nabla F_\rho(z)=\rho^{-1}(z-J_\rho(z))\in\partial F(J_\rho(z)).
\]
Thus the update $\lambda^{k+1}=J_\rho(\lambda^k)=\lambda^k-\rho\nabla F_\rho(\lambda^k)$ is a gradient step on the smooth envelope (Table~\ref{t:calculus}).

For nonconvex data, a second-order test gives a local conclusion \cite{rockaug74}.
\begin{property}[Local growth at a fixed KKT multiplier]\label{pr:auglocal}
For the inequality model in \eqref{e:augineq}, let $(\overline x,\overline\lambda)$ be a KKT pair and suppose $f,g_i$ are twice continuously differentiable near $\overline x$. Write $\mathcal I_+=\{i:\overline\lambda_i>0\}$ and $\mathcal I_0=\{i:g_i(\overline x)=0,\ \overline\lambda_i=0\}$. Suppose the Hessian of the Lagrangian in $x$ satisfies $w^\top\nabla^2_{xx}L(\overline x,\overline\lambda)w>0$ for every nonzero direction $w$ in the critical cone defined by
\[
 \nabla g_i(\overline x)^\top w=0,\quad\forall i\in\mathcal I_+,\qquad
 \nabla g_i(\overline x)^\top w\le0,\quad\forall i\in\mathcal I_0.
\]
Then $\overline x$ is a strict local unconstrained minimizer of $L_\rho(\cdot,\overline\lambda)$ for all sufficiently large $\rho$.
\end{property}
For unit $w$, the expansion of $L_\rho(\overline x+tw,\overline\lambda)$ as $t\downarrow0$ has no linear term. The coefficient of $t^2/2$ is the ordinary Lagrangian quadratic form plus
\[
 \rho\left(\sum_{i\in\mathcal I_+}(\nabla g_i(\overline x)^\top w)^2+
 \sum_{i\in\mathcal I_0}[\nabla g_i(\overline x)^\top w]_+^2\right).
\]
The factor of $\rho$ vanishes precisely on the critical cone, so by compactness the sum is uniformly positive on the unit sphere for large $\rho$. The remainder is uniformly $o(t^2)$, which gives local quadratic growth. A dual bound requires the global infimum, for which global saddle conditions appear in \cite{rockaug74,rockafellar1998variational}.

For semidefinite programs in factored form, a weighted quadratic penalty can precondition the augmented Lagrangian method \cite{tangtoh2026preconditioned}. In convex programming, the multiplier step can adapt to the accuracy of the subproblem solution \cite{eckstein2026two}.


\section{Lifted duality and polynomial certificates}\label{s:poly}

Lifting $x$ to $X=xx^\top$ makes $x^\top Qx=\ip{Q}{X}$ linear in $X$ for $Q\in\Sym^n$. Relaxing to $X\succeq xx^\top$, equivalently $\left(\begin{smallmatrix}X&x\\x^\top&1\end{smallmatrix}\right)\succeq0$, gives an SDP when the remaining data are affine in $(x,X)$ \cite{blekherman2012}. Equality of the two SDP values closes the conic gap. Exactness requires the lifted primal value to equal the original infimum.

\subsection{Hidden convexity and the S-lemma}\label{s:slemma}
For a single strictly feasible quadratic inequality, the S-lemma makes a sufficient certificate necessary \cite{yakubovich1971,polik2007slemma}.

\begin{definition}[S-procedure certificate]\label{def:sprocedure}
Let $f,q_1,\ldots,q_m$ be real quadratic functions on $\R^n$, allowing affine terms. An S-procedure certificate for a lower bound $\gamma\in\R$ on $f$ over $\{x:q_i(x)\le0,\,\forall i=1,\ldots,m\}$ is a vector $\lambda\in\R^m_+$ satisfying
\begin{equation}\label{e:sproc}
f(x)-\gamma+\sum_{i=1}^m\lambda_i q_i(x)\ge0,
 \qquad\forall x\in\R^n.
\end{equation}
The procedure is \emph{lossless} if every valid lower bound admits such a certificate.
\end{definition}

\begin{property}[S-lemma for one quadratic inequality]\label{pr:slossless}
Let $m=1$ in Definition~\ref{def:sprocedure} and suppose $q_1(\bar x)<0$ for some $\bar x\in\R^n$. Then $f(x)\ge\gamma$ for every $x$ satisfying $q_1(x)\le0$ if and only if \eqref{e:sproc} holds for some $\lambda\ge0$. In particular, the quadratics may be indefinite.
\end{property}

By Dines's theorem \cite{dines1941}, two matrices $Q_0,Q_1\in\Sym^k$ have a convex joint quadratic range $\{(z^\top Q_0z,z^\top Q_1z):z\in\R^k\}$. Homogenization turns the S-lemma into an attained matrix bound \cite{fradkov1979,polik2007slemma}.

\begin{property}[Dual attainment for one quadratic inequality]\label{pr:squadbound}
For $i=0,1$, let $q_i(x)=x^\top Q_ix+2(a^i)^\top x+c_i$ with $Q_i\in\Sym^n$, $a^i\in\R^n$, $c_i\in\R$. Set $f=q_0$. If $q_1(\bar x)<0$ for some $\bar x$ and $p=\inf\{f(x):x\in\R^n,\ q_1(x)\le0\}$ is finite, then
\begin{equation}\label{e:sdp-quadratic}
p=\begin{optproblem}
  \max_{\lambda\ge0,\,\gamma\in\R} & \gamma\\[2pt]
  \st & \begin{pmatrix}Q_0+\lambda Q_1 & a^0+\lambda a^1\\ (a^0+\lambda a^1)^\top & c_0+\lambda c_1-\gamma\end{pmatrix}\succeq0.
\end{optproblem}
\end{equation}
For every maximizing pair $(\lambda,\gamma)$, the scalar $\lambda$ is an optimal Lagrange multiplier for the quadratic inequality.
\end{property}
Apply Property~\ref{pr:slossless} at $\gamma=p$. At $(z,t)$ with $t\ne0$, the quadratic form is $t^2(f(z/t)+\lambda q_1(z/t)-p)$. Continuity covers $t=0$. Conversely, evaluation at $(x,1)$ gives $\gamma\le f(x)+\lambda q_1(x)\le f(x)$ at feasible $x$.

On a ball, the matrix certificate reduces to a shifted linear system and complementarity \cite{moresorensen1983}.
\begin{property}[Global optimality on a trust region]\label{pr:strust}
Let $Q\in\Sym^n$, $g\in\R^n$, and $r>0$. Consider the trust-region problem
\begin{equation}\label{e:trust-region}
\begin{optproblem}
  \min_{x\in\R^n} & x^\top Qx+2g^\top x\\[2pt]
  \st & \|x\|_2\le r.
\end{optproblem}
\end{equation}
Use the equivalent constraint $\|x\|_2^2-r^2\le0$ to define the multiplier $\lambda$. A point $x$ solves \eqref{e:trust-region} globally if and only if it is feasible and some $\lambda\ge0$ satisfies
\begin{equation*}
(Q+\lambda I_n)x=-g,\qquad Q+\lambda I_n\succeq0,\qquad
 \lambda(\|x\|_2^2-r^2)=0.
\end{equation*}
\end{property}
Strict feasibility at $0$, compactness, and Property~\ref{pr:squadbound} reduce optimality to complementarity and global minimization of the quadratic Lagrangian.

\subsection{The Shor relaxation}\label{s:shor}

For several inequalities, the S-procedure gives the dual of the Shor relaxation \cite{shor1987}, and an optimal lift of rank one recovers a solution \cite{bomzegabl2021}.

\begin{definition}[Shor relaxation]\label{def:shor}
Write $q_i(x)=x^\top Q_ix+2(a^i)^\top x+c_i$ as in Property~\ref{pr:squadbound}, now for $i=0,\ldots,m$. Define
\[
 M_i=\begin{pmatrix}Q_i&a^{i}\\(a^{i})^\top &c_i\end{pmatrix},
 \qquad E=e^{(n+1)}(e^{(n+1)})^\top.
\]
For $z=(x^\top,1)^\top$, we have $q_i(x)=\ip{M_i}{zz^\top}$ under the trace inner product. With $f=q_0$, consider
\begin{equation}\label{e:shor-primal}
p=\begin{optproblem}
  \inf_{x\in\R^n} & f(x)\\[2pt]
  \st & q_i(x)\le0,\quad\forall i=1,\ldots,m.
\end{optproblem}
\end{equation}
The Shor relaxation replaces $zz^\top$ by $Y\succeq0$ with $Y_{n+1,n+1}=1$. The relaxation and its SDP dual are
\begin{equation}\label{e:shor-pair}
\begin{aligned}
p_{\mathrm{S}}&=\begin{optproblem}
  \inf_{Y\in\Sym^{n+1}_+} & \ip{M_0}{Y}\\[2pt]
  \st & \ip{M_i}{Y}\le0,\quad\forall i=1,\ldots,m,\\
  & \ip{E}{Y}=1,
\end{optproblem}\\[7pt]
d_{\mathrm{S}}&=\begin{optproblem}
  \sup_{\lambda\in\R^m_+,\,\gamma\in\R} & \gamma\\[2pt]
  \st & M_0+\textstyle\sum_{i=1}^m\lambda_i M_i-\gamma E\succeq0.
\end{optproblem}
\end{aligned}
\end{equation}
Adding $\operatorname{rank}(Y)=1$ to the minimization in \eqref{e:shor-pair} recovers an exact formulation of \eqref{e:shor-primal}.
\end{definition}

\begin{property}[The SDP dual of the Shor relaxation]\label{pr:shor}
For $\lambda\ge0$ and $\gamma\in\R$, the dual matrix in \eqref{e:shor-pair} is positive semidefinite exactly when $f(x)+\sum_i\lambda_iq_i(x)\ge\gamma$ for all $x\in\R^n$. Thus $d_{\mathrm S}$ equals the Lagrangian dual value of \eqref{e:shor-primal} with all inequalities dualized over $\R^n$, and $d_{\mathrm S}\le p_{\mathrm S}\le p$.
\end{property}
Homogenization as in \eqref{e:sdp-quadratic} applies for each $\lambda$. An empty set of real lower bounds contributes $-\infty$.

\begin{property}[Shor duality and rank-one recovery]\label{pr:shorrec}
If $p_{\mathrm S}$ is finite and some $Y\succ0$ with $\ip{E}{Y}=1$ satisfies $\ip{M_i}{Y}<0$ for $1\le i\le m$, the SDP dual attains $p_{\mathrm S}$. With or without strict feasibility, the last column $(x^\top,1)^\top$ of any rank-one optimal $Y$ gives a feasible $x$ in \eqref{e:shor-primal} with $f(x)=p_{\mathrm S}=p$. For one inequality, Property~\ref{pr:squadbound} under its hypotheses gives $d_{\mathrm S}=p_{\mathrm S}=p$ and dual attainment.
\end{property}
Property~\ref{pr:conestrong} applies after adding nonnegative slacks. If $q_i(\hat x)<0$ for all $i\ge1$, take $\hat z=(\hat x^\top,1)^\top$ and $Y=\hat z\hat z^\top+\varepsilon\operatorname{Diag}(1,\ldots,1,0)$. For small $\varepsilon>0$, this gives strict feasibility since $\ip{M_i}{Y}=q_i(\hat x)+\varepsilon\tr(Q_i)$.

For finite values, $p-d_{\mathrm S}=(p-p_{\mathrm S})+(p_{\mathrm S}-d_{\mathrm S})$ separates the relaxation error from the conic gap. A rank-one optimum closes the first term, and strict feasibility of the lift closes the second.

For a complex vector $z\in\mathbb C^n$ and $i=0,1,2$, let $q_i(z)=z^*Q_i z+2\operatorname{Re}((a^i)^*z)+c_i$, where $Q_i$ is Hermitian, $a^i\in\mathbb C^n$, $c_i\in\R$, and $(\cdot)^*$ denotes conjugate transpose. In the Hermitian lift, $Y$ replaces $\hat z\hat z^*$ with $\hat z=(z^\top,1)^\top$, and $M_i$ has lower-left block $(a^i)^*$. If both inequalities are strict at a common point and $p$ is finite, then $p=d_{\mathrm S}=p_{\mathrm S}$ and the dual maximum is attained \cite[Theorem~2.2]{beckeldar2006}.

Over the reals, again with two inequalities, suppose that both the quadratic program and its SDP dual are strictly feasible and that some real linear combination of $Q_1,Q_2$ is positive definite. If an optimal dual pair $(\bar\lambda,\bar\gamma)$ satisfies $\dim\ker(Q_0+\bar\lambda_1Q_1+\bar\lambda_2 Q_2)\ne1$, then $p=d_{\mathrm S}=p_{\mathrm S}$ and the quadratic program attains its minimum \cite[Theorem~3.5]{beckeldar2006}. Example~\ref{ex:tworows} has nullity one and a positive relaxation gap.

Random hyperplane rounding gives a quantitative guarantee even at higher rank \cite{goemans1995improved}.
\begin{property}[Semidefinite bound for the maximum cut]\label{pr:maxcut}
Let $W=(w_{jk})\in\Sym^n$ have nonnegative entries and zero diagonal. For the undirected graph on $n$ vertices with edge weights $w_{jk}$, let $p_{\mathrm{MC}}$ be the maximum total weight of edges crossing a cut. Set $Q=\frac14(\operatorname{Diag}(We)-W)$. The two programs below attain a common value $B_{\mathrm{cut}}$.
\begin{equation}\label{e:maxcut}
B_{\mathrm{cut}}=\begin{optpair}
  \max_{Y\in\Sym^n_+} & \ip{Q}{Y} & \quad=\quad{} & \min_{\nu\in\R^n} & \textstyle\sum_j\nu_j\\[2pt]
  \st & Y_{jj}=1,\quad\forall j=1,\ldots,n & & \st & \operatorname{Diag}(\nu)-Q\succeq0.
\end{optpair}
\end{equation}
The bound satisfies
\[
 \alpha B_{\mathrm{cut}}\le p_{\mathrm{MC}}\le B_{\mathrm{cut}},\qquad
 \alpha=\min_{0<\theta\le\pi}\frac{2\theta}{\pi(1-\cos\theta)}>0.878.
\]
Write an optimal $Y$ as a Gram matrix of unit vectors. Separating them by a hyperplane through the origin with uniformly random unit normal gives a cut of expected weight at least $\alpha B_{\mathrm{cut}}$.
\end{property}
For $x\in\{-1,1\}^n$, the cut weight is $x^\top Qx$, and the free multipliers of the diagonal equations give the dual in \eqref{e:maxcut}. Both sides are strictly feasible, at $I_n$ and at a large constant vector (Property~\ref{pr:conestrong}). An edge at angle $\theta$ contributes $(1-\cos\theta)/2$ times its weight to the SDP and crosses the random cut with probability $\theta/\pi$, which gives the guarantee \cite{goemans1995improved}.

Maximum cut is NP-hard \cite{karp1972}. For rational weights, the SDP bound can be approximated in polynomial time to any fixed positive accuracy \cite{goemans1995improved}.

\subsection{Completely positive and copositive duality}\label{s:copos}

Consider minimizing $x^\top Qx$ on the simplex $\Delta$ for $Q\in\Sym^n$. The \emph{completely positive cone} $\mathrm{CP}_n$ consists of finite sums $\sum_k z^{k}(z^{k})^\top $ with $z^k\in\R^n_+$. Its positive dual under the trace inner product is the \emph{copositive cone} $\mathrm{COP}_n=\{Q\in\Sym^n:z^\top Qz\ge0,\,\forall z\in\R^n_+\}$ \cite{bomzecopos}.

\begin{property}[Copositive dual on the simplex]\label{pr:cplift}
Let $Q\in\Sym^n$. Then
\begin{equation}\label{e:copos-price}
\min_{x\in\Delta}x^\top Qx\quad=\quad
\begin{optpair}
  \min_{X\in\mathrm{CP}_n} & \ip{Q}{X} & \quad=\quad{} & \max_{t\in\R} & t\\[2pt]
  \st & \ip{ee^\top}{X}=1 & & \st & Q-t\,ee^\top\in\mathrm{COP}_n.
\end{optpair}
\end{equation}
The lifted minimization admits a rank-one optimum $X=x^*(x^*)^\top $ for a minimizing $x^*\in\Delta$, and a scalar $t$ bounds $x^\top Qx$ from below on $\Delta$ precisely when $Q-t\,ee^\top\in\mathrm{COP}_n$.
\end{property}
By homogeneity, it suffices to test copositivity on $\Delta$, and the lifted cost at a feasible $X$ averages values of $x^\top Qx$ over points of $\Delta$ \cite{bomzecopos}.
The exact cone constraints themselves present hard membership problems \cite{murtykabadi1987,dickinson2014complexity}.
\begin{property}[Complexity of the copositive dual]\label{pr:coposhard}
For rational $Q\in\Sym^n$ with $n$ part of the input, deciding copositivity is coNP-complete. Deciding membership in $\mathrm{CP}_n$ is NP-hard under polynomial-time Turing reductions. For a simple graph $\mathcal G$ with $n\ge1$ vertices and clique number $\omega(\mathcal G)$, set $Q_{\mathcal G}=I_n+\overline A_{\mathcal G}$, where $\overline A_{\mathcal G}$ is the adjacency matrix of the complement. The Motzkin-Straus identity gives
\[
\frac{1}{\omega(\mathcal G)}=\min_{x\in\Delta}x^\top Q_{\mathcal G}x.
\]
Thus computing the common value in \eqref{e:copos-price} exactly is NP-hard.
\end{property}
On $\Delta$, $x^\top Q_{\mathcal G}x=1-2\sum_{\{i,j\}\in E(\mathcal G)}x_i x_j$ for the edge set $E(\mathcal G)$, giving the identity \cite{motzkinstraus1965}. For integer $k\ge2$, $(k-1)Q_{\mathcal G}-ee^\top$ is noncopositive exactly when $\omega(\mathcal G)\ge k$, reducing CLIQUE to noncopositivity \cite{karp1972,murtykabadi1987}.

The inner approximation $Q-t\,ee^\top=S+N$ with $S\succeq0$ and $N$ entrywise nonnegative gives a tractable SDP bound \cite{bomzeapprox}. Exact completely positive representations extend beyond the simplex \cite{burer2009copositive}.

\begin{property}[Completely positive representation]\label{pr:burer}
Let $Q\in\Sym^n$, $c\in\R^n$, $a^i\in\R^n$, and $b_i\in\R$ for $i=1,\ldots,m$. Fix $\mathcal B\subseteq\{1,\ldots,n\}$ and define $\mathcal P=\{x\in\R^n_+:(a^i)^\top x=b_i,\,\forall i=1,\ldots,m\}$. Assume that the mixed-binary program below is feasible and that every $x\in\mathcal P$ satisfies $0\le x_j\le1$ for $j\in\mathcal B$. Then
\begin{equation*}
\begin{optpair}
  \inf_{x\in\mathcal P} & x^\top Qx+2c^\top x & \quad=\quad{} & \inf_{x\in\mathcal P,\,X\in\Sym^n} & \ip{Q}{X}+2c^\top x\\[2pt]
  \st & x_j\in\{0,1\},\quad\forall j\in\mathcal B & & \st & (a^i)^\top Xa^i=b_i^2,\quad\forall i=1,\ldots,m,\\
  & & & & X_{jj}=x_j,\quad\forall j\in\mathcal B,\\
  & & & & \begin{pmatrix}1&x^\top\\x&X\end{pmatrix}\in\mathrm{CP}_{n+1}.
\end{optpair}
\end{equation*}
For every optimal lifted pair $(x^*,X^*)$, the vector $x^*$ belongs to the convex hull of the original optimal solutions. This conclusion also holds for unbounded $\mathcal P$.
\end{property}

In a completely positive decomposition of the lifted block $Y$ into outer products of nonnegative $(t_k,z^k)$, the terms with $t_k>0$ normalize to feasible points $z^k/t_k$ with weights $t_k^2$ summing to one, and those with $t_k=0$ are recession directions of $\mathcal P$ that vanish on $\mathcal B$. At finite primal value, the lifted cost therefore dominates an average of feasible costs \cite{burer2009copositive}.

Equations $x_j+s_j=1$, $s_j\ge0$, can enforce the bounds. Counting slacks in $n$, the conic dual uses $\mathrm{COP}_{n+1}$. Any $a^i\ne0$ confines $Y$ to a proper face, since $w^\top Yw=0$ for $w=(-b_i,(a^i)^\top)^\top$. Lift exactness alone gives no Slater guarantee for this dual \cite{burer2012copositive,durrendl2021}.

\subsection{Polynomial optimization and moment duality}\label{s:measures}

Point masses embed the original problem in a linear program over measures \cite{lasserre2001global}.
\begin{property}[The measure pair behind the hierarchy]\label{pr:measurepair}
For nonempty compact $\mathcal X\subseteq\R^n$, let $C(\mathcal X)$ be the continuous real functions with the supremum norm. By the Riesz representation theorem its dual is the space $\mathcal M(\mathcal X)$ of finite signed Borel measures. Under $\ip{\mu}{h}=\int_{\mathcal X}h\,d\mu$, the nonnegative cones $\mathcal M_+(\mathcal X)$ and $C(\mathcal X)_+$ are dual. For $f\in C(\mathcal X)$, the pair
\begin{equation}\label{e:measurepair}
\begin{optpair}
  \min_{\mu\in\mathcal M_+(\mathcal X)} & \int_{\mathcal X}f\,d\mu & \qquad\quad & \max_{\gamma\in\R} & \gamma\\[2pt]
  \st & \mu(\mathcal X)=1, & & \st & f-\gamma\in C(\mathcal X)_+
\end{optpair}
\end{equation}
has common value $\min_{x\in\mathcal X}f(x)$. A point mass at any minimizer is primal optimal, and $\gamma=\min_{x\in\mathcal X}f(x)$ is dual optimal.
\end{property}
Optimal measures are exactly those supported on minimizers. Every $\gamma<\min_{\mathcal X}f$ is strictly feasible since $f-\gamma$ is uniformly positive. Kantorovich duality on compact spaces also pairs measures with pointwise inequalities \cite{villani2009optimal}.

On Fr\'echet spaces, consider the Fenchel-Rockafellar pair for proper closed convex $f,g$ and continuous linear $A$. With $\mathcal D=\dom(g)-A\dom(f)$, either $0\in\operatorname{int}(\mathcal D)$ or the Attouch-Br\'ezis condition that $\bigcup_{t>0}t\mathcal D$ be a closed linear subspace suffices for equality and dual attainment at finite primal value \cite{attouch1986duality,bot2010conjugate}.

\subsection{Sum-of-squares certificates}\label{s:sos}

For polynomial data, we truncate the moments and bound the degrees of the certificates. Writing the constraints as $g_i\ge0$ gives positive signs in the quadratic module \cite{putinar}.
\begin{definition}[Sum-of-squares lower certificate]\label{def:sos}
Let $f,g_1,\ldots,g_m$ be real polynomials on $\R^n$ and $\mathcal X=\{x:g_i(x)\ge0,\,\forall i=1,\ldots,m\}$. Omit identically zero generators. A sum of squares (SOS) is a polynomial of the form $\sum_j h_j^2$ for finitely many real polynomials $h_j$. An SOS certificate for a lower bound $\gamma$ on $f$ over $\mathcal X$ is an identity
\begin{equation}\label{e:sos}
f-\gamma=\sigma_0+\sum_i\sigma_i g_i
\end{equation}
with every $\sigma_i$ a sum of squares. The set of all polynomials of the form $\sigma_0+\sum_i\sigma_i g_i$ is the quadratic module generated by the $g_i$.
\end{definition}

Set $d_i=\lceil\deg(g_i)/2\rceil$ and choose an integer $r\ge0$ with $2r\ge\deg(f)$ and $r\ge d_i$ for all $i$, where a vanishing objective has degree zero. Require $\deg(\sigma_0),\deg(\sigma_i g_i)\le2r$, allowing zero terms. With $z_s$ listing monomials of degree at most $s$, a polynomial of degree at most $2s$ is SOS exactly when it equals $z_s^\top Qz_s$ for some Gram matrix $Q\succeq0$. Coefficient matching thus gives an SDP.

For a multi-index $\alpha\in\mathbb{Z}^n_+$, write $|\alpha|=\sum_j\alpha_j$ and $x^\alpha=\prod_jx_j^{\alpha_j}$. A truncated moment vector $y=(y_\alpha)_{|\alpha|\le2r}$ defines a linear functional on polynomials of degree at most $2r$ by $L_y(x^\alpha)=y_\alpha$. The moment matrix $M_r(y)$ and the localizing matrix $M_{r-d_i}(g_i y)$ have entries
\[
 [M_r(y)]_{\alpha,\beta}=y_{\alpha+\beta},\qquad
 [M_{r-d_i}(g_i y)]_{\alpha,\beta}=L_y(g_i x^{\alpha+\beta}),
\]
with $|\alpha|,|\beta|\le r$ and $|\alpha|,|\beta|\le r-d_i$, respectively. Positive semidefiniteness imposes $L_y(h^2)\ge0$ and $L_y(g_i h^2)\ge0$ for all $h$ of the corresponding degrees \cite{lasserre2001global}.

Write $g=(g_1,\ldots,g_m)$ and let $\mathcal Q_r(g)$ consist of the polynomials represented by the right-hand side of \eqref{e:sos} under these degree bounds. The SOS and moment relaxations are
\begin{equation}\label{e:sospair}
s_r=\begin{optpair}
  \sup_{\gamma\in\R} & \gamma & \qquad\quad m_r={} & \inf_{y} & L_y(f)\\[2pt]
  \st & f-\gamma\in\mathcal Q_r(g), & & \st & y_0=1,\quad M_r(y)\succeq0,\\
  & & & & M_{r-d_i}(g_i y)\succeq0,\quad\forall i=1,\ldots,m.
\end{optpair}
\end{equation}
At $r=d_i$, even degree forces $\sigma_i$ to be constant, as in ordinary Lagrangian duality. Higher orders allow polynomial multipliers. Perturbing to $M_r(y)\succeq U_0$ and $M_{r-d_i}(g_i y)\succeq U_i$ gives positive semidefinite multipliers, the Gram matrices of the $\sigma_i$. The free $\gamma$ prices $1-y_0=0$, and minimization over $y$ imposes \eqref{e:sos} coefficientwise \cite{lasserre2001global}.

\begin{property}[Fixed-order moment and SOS bounds]\label{pr:sosfixed}
For $\mathcal X\ne\varnothing$ and every admissible order $r$ in \eqref{e:sospair},
\[
 s_r\le m_r\le\inf_{x\in\mathcal X}f(x),\qquad s_r\le s_{r+1},\quad m_r\le m_{r+1}.
\]
At finite value, $s_r=m_r$ means zero SDP gap. Exactness of the moment relaxation means $m_r=\inf_{\mathcal X}f$, independently of SOS attainment.
\end{property}
Weak SDP duality and point masses give the bounds. Nested modules and moment truncation give monotonicity \cite{lasserre2001global}.

For example, minimize $f(x)=x-x^2$ under $x\ge0$, $1-x\ge0$, and $1-x^2\ge0$. The minimum on $[0,1]$ is zero. At order one, $y=(1,0,1)$ is feasible with cost $-1$, and $f+1=x+(1-x^2)$ certifies the same bound. Thus $s_1=m_1=-1$.

For fixed $r$, the SDP size is polynomial in $n,m$. Deciding unboundedness below for homogeneous quartics with integer coefficients is NP-hard \cite{murtykabadi1987}. Substituting $z_j=x_j^2$ in $z^\top Qz$ gives such a quartic, unbounded below precisely when $Q$ is noncopositive.

\subsection{Convergence and recovery of minimizers}\label{s:extraction}

Convergence concerns the sequence of bounds \cite{lasserre2001global}, whereas recovery may already be possible at a single order.

\begin{property}[Convergence of the moment-SOS hierarchy]\label{pr:soslimit}
Let $\mathcal X\ne\varnothing$ and suppose the quadratic module generated by $g$ contains $R^2-\|x\|_2^2$ for some finite $R>0$. Then $s_r$ and $m_r$ converge to $\min_{x\in\mathcal X}f(x)$.
\end{property}
The module condition implies compactness. For $\gamma<\min_{\mathcal X} f$, Putinar's theorem \cite{putinar,laurent2009mom} places $f-\gamma$ in some $\mathcal Q_r(g)$. Property~\ref{pr:sosfixed} gives convergence.

Strict moment feasibility \cite{boyd2004convex,lasserre2001global} and a ball generator \cite{joszhenrion2016} give independent fixed-order criteria.
\begin{property}[Fixed-order duality]\label{pr:sosnogap}
Let $\mathcal X\ne\varnothing$ and fix an admissible order $r$. If $\mathcal X$ has nonempty interior, then $s_r=m_r$, and the SOS problem attains $s_r$ whenever this value is finite.

If $R^2-\|x\|_2^2$ is among the generators $g_i$ for some finite $R\ge0$, the moment feasible set is compact, $s_r=m_r$ is finite, and the moment problem attains $m_r$.
\end{property}
In the interior case, normalized volume on an inscribed ball of positive radius gives strict moment feasibility. Nonzero polynomials $h^2,g_i h^2$ integrate strictly positively there. Use Property~\ref{pr:conestrong} at finite value and weak duality if $m_r=-\infty$.

The ball constraint bounds $L_y(x^{2\alpha})$ by $R^{2|\alpha|}$ for $1\le|\alpha|\le r$, which gives compactness, and equality follows from \cite{joszhenrion2016} for $R>0$. At $R=0$, adding $1-\|x\|_2^2$ changes neither SDP value, since this generator is the sum of $1$ and the original ball polynomial with the same degree bound.

On $\R$, $f(x)=-x^2$ gives $s_r=m_r=-\infty$ at every admissible order. On $\R^2$, $f(x)=(x_1x_2-1)^2+x_1^2$ is SOS and tends to zero along $(t,1/t)$ as $t\downarrow0$. Thus $s_2=m_2=0$. A moment minimizer would have $L_y(x_1^2)=L_y((x_1x_2-1)^2)=0$. Cauchy-Schwarz for $M_2(y)$ applied to $x_1,x_2$ gives $L_y(x_1x_2)=0$, and applied to $x_1x_2-1,1$ gives $L_y(x_1x_2)=1$. Only the SOS side attains.

For bounded nonempty $\mathcal X$, a redundant ball ensures equality and moment attainment at every admissible order of the resulting hierarchy.

A representing probability measure $\mu$ on $\mathcal X$ satisfies $y_\alpha=\int_{\mathcal X}x^\alpha\,d\mu$ for every retained index. Rank conditions can certify the existence of such a measure and identify its support \cite{henrion2005}.

\begin{property}[Rank-one recovery]\label{pr:rankone}
At an admissible order $r\ge1$, suppose an optimal moment vector $y$ satisfies $\operatorname{rank}(M_r(y))=1$. Then $z_j=y_{e^{(j)}}$ for $j=1,\ldots,n$ defines a point $z\in\mathcal X$ with $y_\alpha=z^\alpha$ for $|\alpha|\le2r$. Hence $f(z)=m_r=\min_{x\in\mathcal X}f(x)$.
\end{property}

Normalization and rank one give $y_{\alpha+\beta}=y_\alpha y_\beta$ for $|\alpha|,|\beta|\le r$. Factoring monomials gives the formula through degree $2r$. The constant entries of the localizing matrices give $g_i(z)\ge0$.

For $r\ge1$, a point mass at a minimizer gives rank one if $m_r=\min_{\mathcal X}f$. Mixing distinct minimizers increases rank. Flat truncation can certify exactness at an intermediate order \cite{nie2013flat,laurent2009mom}.

\begin{property}[Flat extension and extraction]\label{pr:flat}
Let $y$ solve the order-$r$ moment problem in \eqref{e:sospair}. Set $d_g=\max\{1,d_1,\ldots,d_m\}$ and $d_f=\lceil\deg(f)/2\rceil$. Suppose that for some integer $s$ with $\max\{d_g,d_f\}\le s\le r$,
\[
\operatorname{rank}(M_s(y))=\operatorname{rank}(M_{s-d_g}(y))=\ell.
\]
Then the truncation $(y_\alpha)_{|\alpha|\le2s}$ has a representing probability measure on exactly $\ell$ distinct points of $\mathcal X$. Hence $m_r=\min_{x\in\mathcal X}f(x)$, every support point is a global minimizer, and the points can be computed from $M_s(y)$ by linear algebra.
\end{property}
The ranks are constant from $s-d_g$ to $s$, so the flat extension theorem \cite{curtofialkow1996,curtofialkow2000,cfreal} gives $\ell$ atoms with positive weights. Interpolation polynomials of degree at most $s-d_g$ at the atoms turn localizing positivity into feasibility of each atom. Since $\deg(f)\le2s$, their average cost is the lower bound $m_r$, and all of them are optimal \cite{laurent2009mom,nie2013flat}.

Choose $\ell$ independent columns of $M_s(y)$ indexed by monomials of degree at most $s-d_g$. Multiplication by each coordinate stays within degree $s$, so linear systems give the multiplication matrices in this basis. Evaluation at the atoms simultaneously diagonalizes them, with the support points as joint eigenvalues \cite{henrion2005,laurent2009mom}.


\section{Stationarity, gauges, ratios, and differences of convex functions}\label{s:alternative}
Stationarity yields additive bounds under convexity or generalized convexity. The distinction between quasiconvexity and pseudoconvexity \cite{khademi2026convexity} is central to the Mond-Weir bound. Gauge duality bounds a product, fractional duality tests a ratio, and Toland duality equates two infima.

\subsection{Fritz John and KKT conditions beyond convexity}\label{s:smooth}

For continuously differentiable $f:\R^n\to\R$, $g:\R^n\to\R^m$, and $h:\R^n\to\R^{\overline m}$, consider
\begin{equation}\label{e:smoothprimal}
\begin{optproblem}
  \inf_{x\in\R^n} & f(x)\\[2pt]
  \st & g(x)\le0,\quad h(x)=0.
\end{optproblem}
\end{equation}
Fritz John stationarity allows a multiplier on the objective \cite{john1948fj,mangasarian1967}. The Mangasarian-Fromovitz constraint qualification (MFCQ) holds at feasible $x$ if $J_h(x)$ has independent rows and some $w\in\R^n$ satisfies $J_h(x)w=0$ and $\nabla g_i(x)^\top w<0$ whenever $g_i(x)=0$.

\begin{property}[Fritz John and KKT conditions]\label{pr:convfj}\label{pr:convmfcq}
At a local minimizer $x$ of \eqref{e:smoothprimal}, some nonzero triple $(\alpha,\lambda,\nu)\in\R_+\times\R^m_+\times\R^{\overline m}$ satisfies
\[
 \alpha\nabla f(x)+J_g(x)^\top \lambda+J_h(x)^\top \nu=0,\qquad
 \lambda_i g_i(x)=0,\quad\forall i=1,\ldots,m.
\]
A nonzero triple with $\alpha=0$ is \emph{abnormal}. Under MFCQ, every nonzero Fritz John triple has $\alpha>0$, and $(\lambda/\alpha,\nu/\alpha)$ are KKT multipliers.
\end{property}
Abnormal stationarity involves only constraints and admits no such normalization. Under MFCQ, taking its inner product with $w$ forces $\lambda=0$, and row independence then gives $\nu=0$. Without MFCQ, normal and abnormal triples may coexist, as at $x=0$ when $x^2$ is minimized subject to $x^2\le0$.

\subsection{Wolfe and Mond-Weir duality}\label{s:wolfedc}
Image space separation provides a common interpretation of Lagrangian, Wolfe, and Mond-Weir duality \cite{zhuli2014one,zhuli2014two}. The two stationary duals differ in where the weighted constraint values enter the model.

Omitting the equality constraints in \eqref{e:smoothprimal} gives the primal problem and Lagrangian
\begin{equation}\label{e:stationaryprimal}
p=\begin{optproblem}
  \inf_{x\in\R^n} & f(x)\\[2pt]
  \st & g(x)\le0,
\end{optproblem}
 \qquad L(z,\lambda)=f(z)+\lambda^\top g(z).
\end{equation}
Both duals impose stationarity at a point $z$ that need not be primal feasible. The Wolfe objective includes $\lambda^\top g(z)$ \cite{wolfe1961duality}, whereas the Mond-Weir dual constrains this aggregate \cite{mond1981generalized}.

\begin{definition}[Wolfe dual]\label{def:wolfe}\label{def:wolfemond}
The \emph{Wolfe dual} of \eqref{e:stationaryprimal} is
\begin{equation}\label{e:wolfedual}
d_{\mathrm{W}}=\begin{optproblem}
  \sup_{z\in\R^n,\,\lambda\in\R^m_+} & f(z)+\lambda^\top g(z)\\[2pt]
  \st & \nabla f(z)+J_g(z)^\top\lambda=0.
\end{optproblem}
\end{equation}
\end{definition}

\begin{property}[Wolfe weak duality]\label{pr:wolfe}
Let $(z,\lambda)$ be feasible for \eqref{e:wolfedual}. If $L(\cdot,\lambda)$ is convex, then $L(z,\lambda)\le f(x)$ for every feasible $x$ of \eqref{e:stationaryprimal}. In particular, $d_{\mathrm{W}}\le p$ when $f$ and every $g_i$ are convex.
\end{property}
By convexity, stationarity makes $z$ a global minimizer of $L(\cdot,\lambda)$, so $L(z,\lambda)\le L(x,\lambda)\le f(x)$.

\begin{definition}[Mond-Weir dual]\label{def:mondweir}
The \emph{Mond-Weir dual} of \eqref{e:stationaryprimal} is
\begin{equation}\label{e:mondweirdual}
d_{\mathrm{MW}}=\begin{optproblem}
  \sup_{z\in\R^n,\,\lambda\in\R^m_+} & f(z)\\[2pt]
  \st & \nabla f(z)+J_g(z)^\top\lambda=0,\quad\lambda^\top g(z)\ge0.
\end{optproblem}
\end{equation}
\end{definition}

A differentiable function $f$ is pseudoconvex if $f(x)<f(z)$ implies $\nabla f(z)^\top(x-z)<0$ for all $x$ and $z$.
\begin{property}[Mond-Weir weak duality]\label{pr:convmond}
Let $(z,\lambda)$ be feasible for \eqref{e:mondweirdual}. Suppose $f$ is pseudoconvex and $h_\lambda=\lambda^\top g$ is quasiconvex on $\R^n$. Then $f(z)\le f(x)$ for every primal feasible $x$. If these conditions hold for every dual feasible pair, then $d_{\mathrm{MW}}\le p$.
\end{property}
Quasiconvexity is required of the aggregate \cite{mond1981generalized,mond2009mw}. Since $h_\lambda(x)\le0\le h_\lambda(z)$, the segment from $z$ to $x$ lies in the sublevel set at $h_\lambda(z)$. Thus $\nabla h_\lambda(z)^\top(x-z)\le0$. Stationarity reverses this inequality for $f$, so pseudoconvexity gives the bound.

A primal KKT pair is feasible in both duals with matching objective by complementarity. Under the respective weak-duality assumptions, this certifies both optima.

A partition of the rows interpolates between the duals \cite{mond1981generalized,mond2009mw}.
\begin{property}[Mixed Wolfe-Mond-Weir dual]\label{pr:mixeddual}
Let $\mathcal I_0,\ldots,\mathcal I_r$ be disjoint sets with union $\{1,\ldots,m\}$, allowing $r=0$ or $\mathcal I_0=\varnothing$. For $u\in\R^m$, write $u_{\mathcal I}^\top g_{\mathcal I}(z)=\sum_{i\in\mathcal I}u_i g_i(z)$. The mixed dual of \eqref{e:stationaryprimal} is
\begin{equation*}
\begin{optproblem}
  \sup_{z\in\R^n,\,u\in\R^m_+} & f(z)+u_{\mathcal I_0}^\top g_{\mathcal I_0}(z)\\[2pt]
  \st & \nabla f(z)+J_g(z)^\top u=0,\\
  & u_{\mathcal I_k}^\top g_{\mathcal I_k}(z)\ge0,\quad\forall k=1,\ldots,r.
\end{optproblem}
\end{equation*}
Suppose that for every dual feasible $(z,u)$, $f+u_{\mathcal I_0}^\top g_{\mathcal I_0}$ is pseudoconvex and each $u_{\mathcal I_k}^\top g_{\mathcal I_k}$, $1\le k\le r$, is quasiconvex. Then the dual objective is at most $f(x)$ for every primal feasible $x$. Taking $r=0$ recovers \eqref{e:wolfedual}, and $\mathcal I_0=\varnothing$, $r=1$ gives \eqref{e:mondweirdual}.
\end{property}
For $r=0$, pseudoconvexity of $L(\cdot,u)$ suffices. Duality with the Mond-Weir dual also holds under Hanson-Mond generalized convexity \cite{egudo1986duality}. Extensions cover continuous programming under generalized concavity \cite{weirhanson1984} and nonsmooth equilibrium-constrained problems using contingent epiderivatives \cite{su2023optimality}.

In optimistic bilevel optimization, the leader may choose among optimal follower responses. Let $x\in\R^n$ range over a nonempty closed leader set and let the upper objective be smooth in $(x,y)$. The follower minimizes $f(x,y)$ over $y\in\R^k$ subject to $g(x,y)\le0$, with $f,g_1,\ldots,g_m$ twice continuously differentiable and convex in $y$. Imposing follower primal and dual feasibility together with $f(x,y)\le D$ for the dual objective $D$ gives a single-level reformulation, since weak duality forces equality.

Suppose that, for each admissible $x$ with an optimal response, Guignard's qualification holds at one such response. The resulting KKT multiplier certifies the Lagrangian dual optimum and, with the qualified response, both stationary dual optima, and each certificate applies to every optimal response at that $x$. Thus global minimizers of the three reformulations project exactly onto those of the bilevel problem. This argument needs only one qualified response per $x$, whereas the Lagrangian result in \cite{DempeMehlitz2025} assumes qualification at every optimum. Local optimality and stationarity depend on the extra variables. If continuously differentiable inequalities describe the leader set, MFCQ fails everywhere feasible in the Wolfe and Mond-Weir reformulations \cite[Theorems~4.14 and~4.20]{DempeMehlitz2025}, and its nonsmooth counterpart fails for the Lagrangian reformulation under a qualification on the horizon subdifferential of the follower's gap function \cite[Theorem~4.5]{DempeMehlitz2025}.

\subsection{Gauge duality}\label{s:gauge}

Normalizing the pairing gives a multiplicative bound \cite{freund1987gauge} with reciprocal optima under relative-interior conditions \cite{friedlander2014gauge}.

\begin{definition}[Gauge dual]\label{def:gauge}
Let $\kappa$ be a gauge on $\R^n$ and let $\mathcal C\subseteq\R^n$ be nonempty, closed, and convex with $0\notin\mathcal C$. The polar gauge is $\kappa^\circ(s)=\sup_{\kappa(x)\le1}\ip{s}{x}$, and the antipolar of $\mathcal C$ is $\mathcal C'=\{s\in\R^n:\ip{s}{x}\ge1,\,\forall x\in\mathcal C\}$. The gauge program and its dual are
\begin{equation}\label{e:gaugepair}
p=\inf_{x\in\mathcal C}\kappa(x),\qquad\quad
d=\inf_{s\in\mathcal C'}\kappa^\circ(s).
\end{equation}
\end{definition}

\begin{property}[Weak and strong gauge duality]\label{pr:gauge}
For $x\in\mathcal C\cap\dom(\kappa)$ and $s\in\mathcal C'\cap\dom(\kappa^\circ)$ in \eqref{e:gaugepair}, $\kappa(x)\kappa^\circ(s)\ge1$. If $\mathcal C'\cap\dom(\kappa^\circ)\ne\varnothing$ and $\ri(\mathcal C)\cap\ri(\dom(\kappa))\ne\varnothing$, then $pd=1$ and the gauge dual attains its value. If, in addition, $\kappa$ is closed and $\ri(\mathcal C')\cap\ri(\dom(\kappa^\circ))\ne\varnothing$, the gauge program also attains its value.

For a norm $\kappa=\|\cdot\|$ and $\mathcal C=\{x:Ax=b\}$ with $A\in\R^{m\times n}$ and $0\ne b\in\operatorname{range}(A)$, the two problems
\[
p=\begin{optpair}
  \min_{x\in\R^n} & \|x\| & \qquad d={} & \min_{y\in\R^m} & \|A^\top y\|_*\\[2pt]
  \st & Ax=b, & & \st & b^\top y\ge1
\end{optpair}
\]
attain their optima and satisfy $pd=1$.
\end{property}
Finiteness of $\kappa^\circ(s)$ forces $\kappa(x)>0$, and testing at $x/\kappa(x)$ gives the product inequality. For $\mathcal C=\{x:Ax=b\}$, antipolar vectors annihilate $\ker(A)$, giving $\mathcal C'=\{A^\top y:b^\top y\ge1\}$. Coercivity gives a primal minimizer with $p>0$. Property~\ref{pr:fenchel}, applied to the norm and $\delta_{\{b\}}$ with reversed multiplier sign, gives $\hat y$ with $b^\top\hat y=p$ and $\|A^\top\hat y\|_*\le1$. Scaling this additive certificate to $y=\hat y/p$ attains the reciprocal bound. A perturbation approach extends the connection to general gauges \cite{aravkin2018gauge}.

\subsection{Fractional programming duality}\label{s:fractional}

A positive denominator turns each candidate bound on a ratio into a parametric optimization problem \cite{jagannathan1966,dinkelbach}.

\begin{definition}[Fractional program]\label{def:fractional}
Let $\varnothing\ne\mathcal C\subseteq\R^n$, and let $f,g:\mathcal C\to\R$ with $g>0$ on $\mathcal C$. The fractional program and its parametric function are
\begin{equation}\label{e:fractional}
\theta^*=\inf_{x\in\mathcal C}\frac{f(x)}{g(x)},\qquad
F(\mu)=\inf_{x\in\mathcal C}\{f(x)-\mu g(x)\},\quad\forall\mu\in\R.
\end{equation}
We call this minimization problem \emph{convex-concave} if $\mathcal C$ is convex, $f$ is convex, $g$ is concave, and $f\ge0$ on $\mathcal C$ unless $g$ is affine. The ratio is then quasiconvex on $\mathcal C$.
\end{definition}
Since $F(\mu)\ge0$ means $f/g\ge\mu$ throughout $\mathcal C$, the scalar dual is $\theta^*=\sup\{\mu\in\R:F(\mu)\ge0\}$. The attained-root criterion extends to generalized ratios \cite{birbil2004}.

\begin{property}[Parametric characterization]\label{pr:dinkelbach}
For $x^*\in\mathcal C$, set $\mu^*=f(x^*)/g(x^*)$. Then $x^*$ minimizes the ratio in \eqref{e:fractional} if and only if $F(\mu^*)=0$. In that case, $x^*$ minimizes $f-\mu^*g$. More generally, every $\mu$ for which the inner problem attains the value zero equals $\theta^*$. If $\mathcal C$ is compact and $f,g$ are continuous, then $\theta^*$ is the unique zero of $F$.
\end{property}
By the choice of $\mu^*$, $f(x^*)-\mu^*g(x^*)=0$. Compactness and continuity ensure attainment of the ratio and every parametric minimum. Unattained zeros can lie below the optimal ratio (Example~\ref{ex:ratio}).

As an infimum of affine functions, $F$ is concave. If $g\ge\delta>0$ and $\mu_2>\mu_1$, then $F(\mu_2)\le F(\mu_1)-\delta(\mu_2-\mu_1)$, giving at most one zero. Each minimizer $x^k$ of $f-\mu^k g$ supplies an upper support $\mu\mapsto f(x^k)-\mu g(x^k)$. Its zero gives Dinkelbach's update $\mu^{k+1}=f(x^k)/g(x^k)$ \cite{dinkelbach}, a Newton step at differentiability points.

For a linear fractional objective, the Charnes-Cooper transformation sets $(y,t)=(x,1)/g(x)$ \cite{charnes1962,boyd2004convex}.
\begin{property}[Linear fractional programs]\label{pr:charnescooper}
Let $A\in\R^{m\times n}$, $b\in\R^m$, $c,d\in\R^n$, and $\alpha,\beta\in\R$, and suppose that $\mathcal C=\{x:Ax\le b\}$ is nonempty and bounded and that $d^\top x+\beta>0$ on $\mathcal C$. Then
\begin{equation}\label{e:charnescooper}
\theta^*=\begin{optpair}
  \min_{x\in\R^n} & \frac{c^\top x+\alpha}{d^\top x+\beta} & \quad=\quad{} & \min_{y\in\R^n,\,t\ge0} & c^\top y+\alpha t\\[2pt]
  \st & Ax\le b & & \st & Ay-bt\le0,\quad d^\top y+\beta t=1,
\end{optpair}
\end{equation}
and every feasible $(y,t)$ has $t>0$. Each optimal $(y,t)$ yields a minimizer $x=\frac{y}{t}$.
\end{property}
A feasible point with $t=0$ would be a nonzero recession direction of $\mathcal C$. For unbounded $\mathcal C$, the conclusion still holds with positive denominator if the ratio is bounded below and the system $Ay\le0$, $d^\top y=1$ is infeasible, since the LP then attains a finite minimum.

Dualizing the transformed LP gives a linear certificate for a bound on the ratio \cite{schaible1976fractional,mehdiloozad2016}.
\begin{property}[Dual of a linear fractional program]\label{pr:lfpdual}
Under the hypotheses of Property~\ref{pr:charnescooper}, the LP dual of the transformed problem in \eqref{e:charnescooper} is
\begin{equation}\label{e:lfpdual}
\theta^*=\begin{optproblem}
  \max_{\mu\in\R,\,w\in\R^m_+} & \mu\\[2pt]
  \st & \mu d-A^\top w=c,\quad\mu\beta+b^\top w\le\alpha,
\end{optproblem}
\end{equation}
and both programs attain $\theta^*$. Every feasible pair satisfies $c^\top x+\alpha\ge\mu(d^\top x+\beta)+w^\top(b-Ax)\ge\mu(d^\top x+\beta)$.
\end{property}
Property~\ref{pr:lpstrong} gives attainment, and $t>0$ forces $\mu\beta+b^\top w=\alpha$ at optimality. A related normalization in data envelopment analysis converts a ratio of weighted outputs to weighted inputs into a linear program whose dual constructs a benchmark from observed activities \cite{ccr1978,dea2007}.

For a concave denominator, we use the perspectives of $f$ and $-g$ \cite{schaible1976fractional}. Only positive scales occur, so $h^{\mathrm{per}}(y,t)=t h(y/t)$ applies even without closedness.
\begin{property}[Perspective reformulation]\label{pr:schaiblelift}
Let $\mathcal C$ be nonempty and convex, and let $f$ be convex and $g$ concave on $\mathcal C$, with $f>0$ and $g>0$ there. Then
\begin{equation*}
\theta^*=\inf_{x\in\mathcal C}\frac{f(x)}{g(x)}\quad=\quad
\begin{optproblem}
  \inf_{y,\,t>0} & f^{\mathrm{per}}(y,t)\\[2pt]
  \st & (-g)^{\mathrm{per}}(y,t)\le-1,\quad\frac{y}{t}\in\mathcal C,
\end{optproblem}
\end{equation*}
where the problem on the right is convex. The minimizers, when they exist, correspond bijectively under $y=x/g(x)$ and $t=1/g(x)$. If $g$ is affine, replacing the constraint $(-g)^{\mathrm{per}}(y,t)\le-1$ by equality gives the same conclusions for $f$ of any sign.
\end{property}
Along $y=tx$, feasibility requires $t\ge1/g(x)$, and $f(x)>0$ makes the least scale optimal. For $f\ge0$, the values still agree, but every admissible scale is optimal where $f(x)=0$.

Parametric duality covers linear denominators \cite{bector1973} and more general ratios \cite{jagannathan1973,schaible1976fractional}. Applying Wolfe duality \cite{wolfe1961duality} to $f-\mu g$ gives the following minimization form.
\begin{property}[Parametric dual for a ratio]\label{pr:schaible}
On an open convex set $\mathcal C_0\subseteq\R^n$, let $f,h_1,\ldots,h_m$ be differentiable and convex, and let $g$ be differentiable and concave. Write $h=(h_1,\ldots,h_m)^\top$ and $\mathcal C=\{x\in\mathcal C_0:h(x)\le0\}\ne\varnothing$. Assume $g>0$ on $\mathcal C$ and, if $g$ is nonaffine on $\mathcal C_0$, $f\ge0$ on $\mathcal C$. Consider the pair
\begin{equation}\label{e:schaible}
\theta^*=\inf_{x\in\mathcal C}\frac{f(x)}{g(x)},\qquad\quad
d=\begin{optproblem}
  \sup_{x\in\mathcal C_0,\,u\in\R^m_+,\,\mu\ge0} & \mu\\[2pt]
  \st & \nabla f(x)+J_h(x)^\top u-\mu\nabla g(x)=0,\\
  & f(x)+h(x)^\top u-\mu g(x)\ge0,
\end{optproblem}
\end{equation}
where $\mu$ is unrestricted when $g$ is affine on $\mathcal C_0$. For each primal feasible $\hat x$ and dual feasible $(x,u,\mu)$, we have $f(\hat x)/g(\hat x)\ge\mu$.

If $x^+$ minimizes the ratio and a constraint qualification ensuring KKT multipliers holds there, for instance the Mangasarian-Fromovitz condition of Property~\ref{pr:convfj}, then some $(x^+,u^+,\mu^+)$ is dual optimal with $\mu^+=f(x^+)/g(x^+)$ and $f(x^+)+h(x^+)^\top u^+-\mu^+g(x^+)=0$.

Conversely, let $(x^*,u^*,\mu^*)$ be dual optimal. If $x^*$ uniquely minimizes $f+(u^*)^\top h-\mu^*g$ on $\mathcal C_0$, then $x^*$ minimizes the ratio and $f(x^*)/g(x^*)=\mu^*$. Strict convexity of this Lagrangian suffices for uniqueness.
\end{property}
The function $\varphi_{u,\mu}=f+u^\top h-\mu g$ is convex by the sign restriction on $\mu$. Stationarity gives $f(\hat x)-\mu g(\hat x)\ge\varphi_{u,\mu}(\hat x)\ge\varphi_{u,\mu}(x)\ge0$, hence $F(\mu)\ge0$.

At $x^+$, the sign assumption on $f$ makes $\mu^+$ admissible. Property~\ref{pr:dinkelbach} gives a parametric minimum of zero, and its KKT conditions yield $u^+$ with the dual inequality binding.

For the converse, fix a closed ball of positive radius centered at $x^*$ inside $\mathcal C_0$. Uniqueness gives a strict boundary gap. By uniform continuity on compact sets, for nearby admissible parameters a minimum on this ball remains interior and stationary. If $\varphi_{u^*,\mu^*}(x^*)>0$, a small increase in $\mu^*$ preserves positivity throughout the ball, contradicting dual optimality.

Thus $\varphi_{u^*,\mu^*}(x^*)=0$. If $h_i(x^*)>0$, increase $u_i^*$ slightly. If $u_i^*>0$ and $h_i(x^*)<0$, decrease $u_i^*$ slightly. Either change raises the Lagrangian near $x^*$ and preserves positivity on the compact remainder, again allowing an increase in $\mu^*$. Hence $h(x^*)\le0$, $(u^*)^\top h(x^*)=0$, and the ratio equals $\mu^*$.

Replacing the dual inequality by equality can exclude the optimum for an unattained ratio infimum (Example~\ref{ex:ratio}). For $f(x)=c^\top x+\alpha$, $g(x)=d^\top x+\beta$, and $h(x)=Ax-b$ on $\mathcal C_0=\R^n$, the conditions reduce to $\mu d-A^\top u=c$ and $\mu\beta+b^\top u\le\alpha$, recovering \eqref{e:lfpdual}.

\subsection{Difference-of-convex programming and Toland duality}\label{s:dcsub}

Toland duality replaces a difference of convex functions by the reversed difference of their conjugates \cite{toland1978,toland1979duality}.
\begin{definition}[DC decomposition and Toland dual]\label{def:dc}
For proper closed convex functions $g,h$ on $\R^n$, a difference-of-convex (DC) decomposition expresses the objective as $g-h$, with $(+\infty)-(+\infty)=+\infty$. Its Toland dual minimizes $h^*(y)-g^*(y)$ over $y\in\dom(h^*)$.
\end{definition}
The primal and dual infima agree even when $g$ is nonconvex.
\begin{property}[Toland duality for DC minimization]\label{pr:dc}
Let $g$ be proper and $h$ proper, closed, and convex on $\R^n$. Then the following infima agree, including at $-\infty$.
\begin{equation}\label{e:dc}
\begin{aligned}
\inf_{x\in\dom(g)}g(x)-h(x)
  &=\inf_{\substack{x\in\dom(g)\\y\in\dom(h^*)}}g(x)+h^*(y)-\ip{x}{y}\\[3pt]
  &=\inf_{y\in\dom(h^*)}h^*(y)-g^*(y).
\end{aligned}
\end{equation}
\end{property}
Substitute $h=h^{**}$ in the primal and interchange the two infima. The inner infimum over $x$ uses only the definition of $g^*$.

At finite common value, a primal minimizer $x^*$ and any $y^*\in\partial h(x^*)$ minimize the joint objective by Fenchel-Young equality. Thus $y^*$ is dual optimal and $g(x^*)+g^*(y^*)=\ip{x^*}{y^*}$. Conversely, for closed convex $g$, any dual minimizer $y^*$ with $x^*\in\partial g^*(y^*)$ gives this equality, hence joint and primal optimality.

Alternating minimization gives DC iterations when both partial minima exist \cite{lethi2018dc}. For constrained DC problems, an additivity condition leads to a Lagrangian dual with criteria for weak and strong duality \cite{fajardo2025dc}.

Let $\mathcal X$ be a decision set, $\varphi:\mathcal X\to\mathcal E$, $h:\mathcal X\to\mathcal W$, $\mathcal K\subseteq\mathcal W$ a cone, and $f:\mathcal E\to\R\cup\{+\infty\}$. For a coupling $c:\mathcal X\times\mathcal V\to\R$ with $\mathcal V\ne\varnothing$, let $g$ be proper and $c$-convex on $\mathcal X$, meaning $g=g^{cc}$ in Definition~\ref{def:cconjugate}. Consider the composite problem \cite{fang2026dc}
\[
\begin{optproblem}
  \inf_{x\in\mathcal X} & f(\varphi(x))-g(x)\\[2pt]
  \st & h(x)\in-\mathcal K.
\end{optproblem}
\]
On the feasible set, use $(+\infty)-(+\infty)=+\infty$. The objective equals $\inf_{v\in\mathcal V}\{f(\varphi(x))+g^c(v)-c(x,v)\}$ by $g=g^{cc}$, also when one term is infinite. If $\sup_yD(v,y)$ bounds the infimum of the expression in braces over feasible $x$ from below for each $v$, then $\inf_v\sup_yD(v,y)$ bounds the original infimum from below. An outer minimizer and a corresponding inner maximizer realize this bound. Conditions involving $c$-subdifferentials and conjugate epigraphs yield Lagrangian and Fenchel duality results \cite{fang2026dc}.

\section{Conclusion}\label{s:concl}

The duals collected here are, with few exceptions, statements about a value function seen from below. The perturbation fixes that function, the retained constraints fix the subproblem to be solved when a bound is evaluated, and the admitted minorants fix how closely the bound can follow the function. Read in this way, constructions that entered optimization through economics, convex analysis, integer programming, and algebraic geometry become instances of one comparison, and their differences can be traced to a single ingredient. Linear, conic, and quadratic duals share the affine minorants of Lagrangian duality and differ in the constraints they retain. Subadditive, surrogate, and augmented formulations keep the perturbation and replace the minorants. Lifted relaxations first alter the primal problem and then inherit the dual of the resulting conic program. The duals based on stationarity, gauges, ratios, and differences of convex functions complete the picture with certificates of multiplicative, parametric, or symmetric form.

The same structure separates three questions that a single theorem often answers at once. Agreement of the optimal values rests on the closure of the value function at the prescribed data. Existence of a dual solution rests on a minorant that touches the value function there. The passage from a dual solution to an optimal decision rests on the subproblem, whether through feasibility and complementarity, the kernel of a quadratic form, the rank of a lifted matrix, or the support of a moment sequence. Hypotheses stated separately for each conclusion show which guarantee is lost when a qualification fails and which ones survive.

Gathered in one notation, these results provide an enduring point of reference. The calculus of conjugates, the tables of conjugates and support functions, the certificates with their recovery tests, and the catalogue of explicit pairs lead from the structure of a model to a dual formulation, from the formulation to the hypotheses that give it force, and from a computed multiplier to what it proves about the original problem. The Duality Zoo thus offers researchers, teachers, and practitioners a common map of dual problems and a dependable guide to the bounds, prices, and certificates that these problems supply.


\appendix

\section{Deriving duals by perturbation}\label{s:recipe}
The intercept $a(s)=\inf_{x,u}\{\Phi(x,u)-\ip{s}{u}\}$ in \eqref{e:intercept} minimizes jointly over the decision $x$ and the displacement $u$. The orientation of a perturbation can restrict the slope, and the retained set can further restrict the effective domain. In each case, $\sup_s a(s)=v^{**}(0)$.

For the covering program \eqref{e:lp}, perturb demand to $b+u$ and retain $x\ge0$. Maximizing $s^\top u$ over $u\le Ax-b$ selects $u=Ax-b$ for $s\ge0$ and is unbounded otherwise. Hence
\begin{equation}\label{e:cover-price}
 a(s)=\begin{optproblem}
  \inf_{x\in\R^n_+,\,u\in\R^m} & c^\top x-s^\top u\\[2pt]
  \st & u\le Ax-b
\end{optproblem}
 =\begin{cases}
 b^\top s,&s\ge0,\ A^\top s\le c,\\
 -\infty,&\text{otherwise}.
 \end{cases}
\end{equation}
For the conic equality $Ax=b+u$ in \eqref{e:cone}, the same calculation gives
\[
 a(s)=\ip{b}{s}+\inf_{x\in\mathcal K}\ip{c-A^*s}{x}
 =\ip{b}{s}-\delta_{\mathcal K^*}(c-A^*s).
\]

For \eqref{e:lag-pair}, replace the selected rows by $g(x)\le u^1$ and $h(x)=u^2$. At slope $s=(-\lambda,-\nu)$, the infimum over $u^1\ge g(x)$ is finite for a fixed $x$ of finite cost exactly when $\lambda\ge0$. The equality leaves $\nu$ free. For these multipliers,
\[
 a(-\lambda,-\nu)=\inf_{x\in\mathcal X}\{f(x)+\lambda^\top g(x)+\nu^\top h(x)\}=q(\lambda,\nu).
\]
For $\Phi(x,u)=f(x)+g(Ax+u)$ in \eqref{e:fr}, the substitution $z=Ax+u$ separates the two infima as in Property~\ref{pr:fenlag}, so that $a(s)=-f^*(-A^*s)-g^*(s)$. Thus $-A^*s\in\dom(f^*)$ and $s\in\dom(g^*)$ describe the effective domain.

\section{Conjugacy calculus, conjugates, and support functions}\label{s:tables}
In Tables~\ref{t:calculus}--\ref{t:support}, input functions take values in $\R\cup\{+\infty\}$ and equal $+\infty$ outside their stated domains. The exponents $p,q\in[1,\infty]$ satisfy $1/p+1/q=1$. We use the conventions $0\log 0=0$ and $1/\infty=0$.

\begin{table}[H]
\centering\fontsize{9.5}{11.5}\selectfont
\setlength{\tabcolsep}{3pt}
\renewcommand{\arraystretch}{1.68}
\caption{Calculus rules for conjugates.}\label{t:calculus}
\begin{tabular*}{\linewidth}{@{\extracolsep{\fill}}P{.055\linewidth}P{.277\linewidth}P{.352\linewidth}P{\dimexpr.316\linewidth-6\tabcolsep\relax}@{}}
\specialrule{.75pt}{0pt}{2pt}
\textbf{Rule} & \textbf{Function} $g$ & \textbf{Conjugate} $g^*$ & \textbf{Assumptions}\\\specialrule{.4pt}{2pt}{3pt}
1 & $f(x)+a$ & $f^*(y)-a$ & $a\in\R$\\
2 & $f(x+a)$ & $f^*(y)-\ip{a}{y}$ & $a\in\mathcal E$\\
3 & $f(x)+\ip{a}{x}$ & $f^*(y-a)$ & $a\in\mathcal E$\\
4 & $\alpha f(x)$ & $\alpha f^*\!\left(\frac{y}{\alpha}\right)$ & $\alpha>0$\\
5 & $\alpha f\!\left(\frac{x}{\alpha}\right)$ & $\alpha f^*(y)$ & $\alpha>0$\\
6 & $\sum_{i=1}^mf_i(x^i)$ & $\sum_{i=1}^mf_i^*(y^i)$
  & Each $f_i$ is proper. The blocks $x^i$ vary independently.\\[3pt]
7 & $\sum_{i=1}^mf_i(x)$ & $\begin{optproblem}
  \inf_{y^1,\ldots,y^m} & \textstyle \sum_i f_i^*(y^i)\\[2pt]
  \st & \textstyle\sum_i y^i=y
\end{optproblem}$
  & Each $f_i$ is proper and convex.\newline
    $\bigcap_i\ri(\dom(f_i))\ne\varnothing$.\newline
    For each polyhedral $f_i$, $\dom(f_i)$ may replace $\ri(\dom(f_i))$.\\[3pt]
8 & $f(Ax+b)$ & $f^*(A^{-\top}y)-b^\top A^{-\top}y$ & $A$ nonsingular\\
9 & $f(Ax+b)$ & $\begin{optproblem}
  \inf_z & f^*(z)-b^\top z\\[2pt]
  \st & A^\top z=y
\end{optproblem}$
  & $A$ arbitrary, $f$ proper and convex.\newline
    $(\operatorname{range}(A)+b)\cap\ri(\dom(f))\ne\varnothing$.\newline
    If $f$ is polyhedral, $\dom(f)$ may replace $\ri(\dom(f))$.\\[3pt]
10 & $(f_1\mathbin{\square}f_2)(x)$ & $f_1^*(y)+f_2^*(y)$ & $f_1,f_2$ proper\\
11 & $\inf_zF(x,z)$ & $F^*(y,0)$ & \textemdash\\
12 & $\min_z\{f(z)+\frac{1}{2\mu}\|x-z\|_2^2\}$ & $f^*(y)+\frac{\mu}{2}\|y\|_2^2$
   & $f$ proper, closed, and convex,\newline $\mu>0$\\[3pt]
13 & $f^{\mathrm{per}}(x,\tau)$ & $\delta_{\{(u,t):\, f^*(u)+t\le0\}}(y,\eta)$
   & $f$ proper, closed, and convex\\
14 & $\max_{1\le i\le m}f_i(x)$ & $\begin{optproblem}
  \inf_{y^1,\ldots,y^m,\,\lambda\in\Delta} & \textstyle \sum_i(f_i^*)^{\mathrm{per}}(y^i,\lambda_i)\\[2pt]
  \st & \textstyle\sum_i y^i=y
\end{optproblem}$
   & Each $f_i$ is finite and convex on $\mathcal E$.\\[3pt]
15 & $f^*(x)$ & $f(y)$ & $f$ proper, closed, and convex\\
\specialrule{.75pt}{2pt}{0pt}
\end{tabular*}
\par\vspace{3pt}
\begin{minipage}{\linewidth}\footnotesize
\textit{Notes.} The infima defining $g^*$ in rules~7, 9, and~14 are attained whenever finite. In rule~8, $A^{-\top}=(A^{-1})^\top$. In rules~10 and~11, the infimum defining $g$ may be $-\infty$. Rule~12 gives the Moreau envelope. Rules~13 and~14 use the perspective of Definition~\ref{def:perspective}.
\par\textit{Sources.} Changes of variables and separation in rules~1--6 and~8 use the definition of conjugacy \cite{beck2017}. Rules~7 and~9--15 apply conjugacy calculus \cite{rockafellar1970convex}, with rule~13 obtained by reflecting the last coordinate of $\operatorname{epi}(f^*)$ and rule~14 by minimax over $\lambda\in\Delta$ \cite{sion} followed by rules~4 and~7.
\end{minipage}
\end{table}

\begin{table}[H]
\centering\fontsize{9.5}{11.5}\selectfont
\setlength{\tabcolsep}{3pt}
\caption{Conjugates of common functions.}\label{t:conj}
\renewcommand{\arraystretch}{1.61}
\begin{tabular*}{\linewidth}{@{\extracolsep{\fill}}llP{.189\linewidth}@{}}
\specialrule{.75pt}{0pt}{2pt}
\textbf{Function} $f$ & \textbf{Conjugate} $f^*$ & \textbf{Assumptions}\\\specialrule{.4pt}{2pt}{3pt}
$e^x$ on $\R$ & $y\log y-y$ on $\R_+$ & \textemdash\\
$-\log x$ on $\R_{++}$ & $-1-\log(-y)$ on $\R_{--}$ & \textemdash\\
$\max\{1-x,0\}$ on $\R$ & $y+\delta_{[-1,0]}(y)$ & \textemdash\\
$\frac{1}{p}|x|^p$ on $\R$ & $\frac{1}{q}|y|^q$ on $\R$ & $1<p<\infty$\\
$-\frac{1}{\alpha}x^\alpha$ on $\R_+$ & $\frac{1-\alpha}{\alpha}(-y)^{-\alpha/(1-\alpha)}$ on $\R_{--}$ & $0<\alpha<1$\\
$b^\top x+c$ on $\R^n$ & $-c+\delta_{\{b\}}(y)$ & \textemdash\\
$\frac{1}{2}x^\top Qx+b^\top x+c$ on $\R^n$ & $\frac{1}{2}(y-b)^\top Q^{-1}(y-b)-c$ on $\R^n$ & $Q\succ0$\\
$\frac{1}{2}x^\top Qx+b^\top x+c$ on $\R^n$ & $\frac{1}{2}(y-b)^\top Q^\dagger(y-b)-c$ on $b+\operatorname{range}(Q)$ & $Q\succeq0$\\
$\sum_ix_i\log x_i$ on $\R^n_+$ & $\sum_ie^{y_i-1}$ on $\R^n$ & \textemdash\\
$\sum_ix_i\log x_i$ on $\Delta$ & $\log\sum_ie^{y_i}$ on $\R^n$ & \textemdash\\
$-\sum_i\log x_i$ on $\R^n_{++}$ & $-n-\sum_i\log(-y_i)$ on $\R^n_{--}$ & \textemdash\\
$\log\sum_ie^{x_i}$ on $\R^n$ & $\sum_iy_i\log y_i$ on $\Delta$ & \textemdash\\
$\max_ix_i$ on $\R^n$ & $\delta_\Delta(y)$ & \textemdash\\
$\delta_{\mathcal C}(x)$ & $\sigma_{\mathcal C}(y)$ & $\mathcal C\ne\varnothing$\\
$\sigma_{\mathcal C}(x)$ & $\delta_{\cl(\conv(\mathcal C))}(y)$ & $\mathcal C\ne\varnothing$\\
$\|x\|$ & $\delta_{B_*}(y)$ & \textemdash\\
$-\sqrt{\alpha^2-\|x\|^2}$ on $\{x:\|x\|\le\alpha\}$ & $\alpha\sqrt{\|y\|_*^2+1}$ & $\alpha>0$\\
$\sqrt{\alpha^2+\|x\|^2}$ & $-\alpha\sqrt{1-\|y\|_*^2}$ on $B_*$ & $\alpha>0$\\
$\frac{1}{2}\|x\|^2$ & $\frac{1}{2}\|y\|_*^2$ & \textemdash\\
$\frac{1}{2}\|x\|_2^2+\delta_{\mathcal C}(x)$ & $\frac{1}{2}\|y\|_2^2-\frac{1}{2}d_{\mathcal C}^2(y)$ & $\mathcal C\ne\varnothing$\\
$\frac{1}{2}\|x\|_2^2-\frac{1}{2}d_{\mathcal C}^2(x)$ & $\frac{1}{2}\|y\|_2^2+\delta_{\mathcal C}(y)$ & $\mathcal C$ nonempty, closed, and convex\\
$1/x$ on $\R_{++}$ & $-2\sqrt{-y}$ on $\R_-$ & \textemdash\\
$\log(1+e^x)$ on $\R$ & $y\log y+(1-y)\log(1-y)$ on $[0,1]$ & \textemdash\\
$h_\mu(x)=\frac{x^2}{2\mu}$ if $|x|\le\mu$, else $|x|-\frac{\mu}{2}$ & $\frac{\mu}{2}y^2$ on $[-1,1]$ & $\mu>0$\\
$\delta_{\mathcal K}(x)$ & $\delta_{-\mathcal K^*}(y)$ & $\mathcal K$ a cone\\
$\delta_{\{u:Bu=b\}}(x)$ & $b^\top z$ if $y=B^\top z$, else $+\infty$ & $b\in\operatorname{range}(B)$\\
$-\log\det(X)$ on $\Sym^n_{++}$ & $-n-\log\det(-Y)$ on $-\Sym^n_{++}$ & \textemdash\\
$\lambda_{\max}(X)$ on $\Sym^n$ & $\delta_{\{Z\succeq0:\tr(Z)=1\}}(Y)$ & \textemdash\\
$\|X\|_{\mathrm{nuc}}$ & $\delta_{\{Z:\|Z\|_{\mathrm{op}}\le1\}}(Y)$ & \textemdash\\
\specialrule{.75pt}{2pt}{0pt}
\end{tabular*}
\par\vspace{3pt}
\begin{minipage}{\linewidth}\footnotesize
\textit{Notation.} $\Delta$ is the probability simplex, $B_*$ the dual unit ball, $d_{\mathcal C}$ Euclidean distance, $Q^\dagger$ the Moore-Penrose pseudoinverse, and $h_\mu$ the Huber loss. Matrices use the trace inner product. For $b\in\operatorname{range}(B)$, $b^\top z$ is constant on fibers of $B^\top$.
\par\textit{Sources.} Standard conjugates \cite{beck2017,boyd2004convex,rockafellar1970convex}, radial reduction by norm duality, and spectral representations \cite{vandenberghe1996semidefinite,recht2010}.
\end{minipage}
\end{table}

\begin{table}[H]
\centering\fontsize{9.5}{11.5}\selectfont
\setlength{\tabcolsep}{3pt}
\renewcommand{\arraystretch}{1.68}
\caption{Support functions of common sets.}\label{t:support}
\begin{tabular*}{\linewidth}{@{}P{.31\linewidth}P{.31\linewidth}P{\dimexpr.38\linewidth-4\tabcolsep\relax}@{}}
\specialrule{.75pt}{0pt}{2pt}
\textbf{Set} $\mathcal S$ & \textbf{Support function} $\sigma_{\mathcal S}(y)$ & \textbf{Assumptions}\\\specialrule{.4pt}{2pt}{3pt}
$\{b^1,\ldots,b^k\}$ & $\max_{1\le i\le k}\ip{b^i}{y}$ & $k\ge1$, $b^i\in\mathcal E$ for all $i$\\[2pt]
$\mathcal K$ & $\delta_{\mathcal K^\circ}(y)$ & $\mathcal K$ a cone, such as $\R^n_+$ with $\mathcal K^\circ=\R^n_-$\\[2pt]
$\Delta=\{x\in\R^n_+:e^\top x=1\}$ & $\max_{1\le i\le n} y_i$ & $\mathcal E=\R^n$\\[2pt]
$\{x:\|x\|_p\le\rho\}$ & $\rho\|y\|_q$ & $\rho\ge0$, $p,q$ conjugate exponents\\[2pt]
$\{x:x^\top Q^{-1}x\le1\}$ & $\sqrt{y^\top Qy}$ & $Q\in\Sym^n_{++}$\\[2pt]
$\{X\in\Sym^n_+:\tr(X)=1\}$ & $\lambda_{\max}(Y)$ & $\mathcal E=\Sym^n$\\[2pt]
$\{X:\|X\|_{\mathrm{op}}\le1\}$ & $\|Y\|_{\mathrm{nuc}}$ & $\mathcal E=\R^{m\times n}$\\[2pt]
$\{x:Ax\le0\}$ & $\delta_{\{A^\top\lambda:\lambda\ge0\}}(y)$ & $A\in\R^{m\times n}$\\[2pt]
$\{x:Ax=b\}$ & $\begin{optproblem}
  \inf_{z\in\R^m} & b^\top z\\[2pt]
  \st & A^\top z=y
\end{optproblem}$
  & $A\in\R^{m\times n}$, $b\in\R^m$, $Ax^0=b$. The value is also $\ip{y}{x^0}+\delta_{\operatorname{range}(A^\top)}(y)$.\\[5pt]
$\{x:Ax\le b\}$ & $\begin{optproblem}
  \inf_{z\in\R^m_+} & b^\top z\\[2pt]
  \st & A^\top z=y
\end{optproblem}$
  & $A\in\R^{m\times n}$, $b\in\R^m$, $\mathcal S\ne\varnothing$\\[5pt]
$\{x:g(x)\le0\}$ & $\inf_{\lambda\ge0}(g^*)^{\mathrm{per}}(y,\lambda)$
  & $g$ proper, closed, and convex. Either $g(x)<0$ for some $x\in\ri(\dom(g))$, or $g$ is affine and $\mathcal S\ne\varnothing$.\\[2pt]
$A\mathcal S_1+b$ & $\sigma_{\mathcal S_1}(A^*y)+\ip{b}{y}$ & $A$ linear, $\mathcal S_1\ne\varnothing$\\[2pt]
$\mathcal S_1+\cdots+\mathcal S_m$ & $\sum_i\sigma_{\mathcal S_i}(y)$ & $\mathcal S_i\ne\varnothing$ for all $i$\\[2pt]
$\mathcal S_1\times\cdots\times\mathcal S_m$ & $\sum_i\sigma_{\mathcal S_i}(y^i)$ & $\mathcal S_i\ne\varnothing$ for all $i$, $y=(y^1,\ldots,y^m)$\\[2pt]
$\bigcup_{i=1}^m\mathcal S_i$ & $\max_{1\le i\le m}\sigma_{\mathcal S_i}(y)$ & $\mathcal S_i\ne\varnothing$ for all $i$\\[2pt]
$\bigcap_{i=1}^m\mathcal S_i$ & $\begin{optproblem}
  \inf_{y^1,\ldots,y^m} & \textstyle \sum_i\sigma_{\mathcal S_i}(y^i)\\[2pt]
  \st & \textstyle\sum_i y^i=y
\end{optproblem}$
  & Each $\mathcal S_i$ is convex and $\bigcap_i\ri(\mathcal S_i)\ne\varnothing$. If $\mathcal S_i$ is polyhedral, one may use $\mathcal S_i$ in place of $\ri(\mathcal S_i)$.\\[5pt]
\specialrule{.75pt}{2pt}{0pt}
\end{tabular*}
\par\vspace{3pt}
\begin{minipage}{\linewidth}\footnotesize
\textit{Notes.} For nonempty $\mathcal S$, $\sigma_{\mathcal S}(y)=\sup_{x\in\mathcal S}\ip{y}{x}=\delta_{\mathcal S}^*(y)$. The polar cone is $\mathcal K^\circ=-\mathcal K^*$. Each displayed infimum is attained whenever finite. The infimum over an empty set is $+\infty$. The sets $\mathcal S$ and $\cl(\conv(\mathcal S))$ have the same support function.
\par\textit{Sources.} The two linear programs follow from LP duality \cite{dantzig1963linear}, the intersection formula from conjugacy of sums \cite{rockafellar1970convex}, the sublevel formula from \eqref{e:roosidentity} \cite{roos2020universal,zhen2025unified}, the spectral formulas from Properties~\ref{pr:lambdamax} and~\ref{pr:nuclear}, and the remaining identities from polar cones, norm duality, and the definition of support \cite{beck2017}.
\end{minipage}
\end{table}

\section{Worked examples}\label{s:worked}

\begin{example}[Lasso and norm approximation]\label{ex:lasso}
Let $A\in\R^{m\times n}$ and $b\in\R^m$. For the lasso, take $f=\|\cdot\|_1$ and $g(z)=\tfrac12\|z-b\|_2^2$ in \eqref{e:fr}. The conjugates are the indicator of the unit $\ell_\infty$ ball and $g^*(y)=\tfrac12\|y\|_2^2+b^\top y$ (Table~\ref{t:conj}). Thus
\begin{equation*}
\min_{x\in\R^n}\tfrac12\|Ax-b\|_2^2+\|x\|_1,\qquad\quad
\begin{optproblem}
  \max_{y\in\R^m} & -\tfrac12\|y\|_2^2-b^\top y\\[2pt]
  \st & \|A^\top y\|_\infty\le1.
\end{optproblem}
\end{equation*}
Coercivity gives a primal minimizer, and strict dual concavity gives at most one maximizer. At optimality $y=Ax-b$ and $-A^\top y\in\partial f(x)$, so the unique residual identifies zero coefficients where $|(A^\top y)_j|<1$ (Property~\ref{pr:fenchelopt}).

For $i=1,2$, let $p_i,q_i\in[1,\infty]$ be conjugate exponents. For the indicator $f$ of the unit $\ell_{p_2}$ ball, $f^*=\|\cdot\|_{q_2}$. For $g(z)=\|z-b\|_{p_1}$, $g^*(y)=b^\top y+\delta_{\{s:\|s\|_{q_1}\le1\}}(y)$ by translation. Hence
\begin{equation*}
\begin{optpair}
  \min_{x\in\R^n} & \|Ax-b\|_{p_1} & \qquad\quad & \max_{y\in\R^m} & -\|A^\top y\|_{q_2}-b^\top y\\[2pt]
  \st & \|x\|_{p_2}\le1, & & \st & \|y\|_{q_1}\le1.
\end{optpair}
\end{equation*}
Here both feasible sets are compact. In both pairs, continuity of $g$ on $\R^m$ gives equal values and dual attainment (Property~\ref{pr:fenchel}).
\end{example}

\begin{example}[A singular quadratic program]\label{ex:dornlag}
In \eqref{e:dorn-free-pair}, set $Q=\operatorname{Diag}(1,0)$, $c=(0,1)^\top$, $A=(1\ \ 1)$, and $b=2$. The primal problem is
\begin{equation*}
p=\begin{optproblem}
  \min_{x\in\R^2_+} & \tfrac12 x_1^2+x_2\\[2pt]
  \st & x_1+x_2\ge2.
\end{optproblem}
\end{equation*}
Eliminating $x_2=[2-x_1]_+$ at optimality gives $\tfrac12(x_1-1)^2+\tfrac32$ on $[0,2]$ and $\tfrac12x_1^2$ beyond. Thus $x^*=(1,1)^\top$ uniquely attains $p=3/2$. Pricing the covering row at $y\ge0$ and the bounds at $r\ge0$ gives
\begin{equation*}
 q(y,r)=\inf_{x\in\R^2}\bigl\{\tfrac{1}{2}x_1^2+x_2+y(2-x_1-x_2)-r^\top x\bigr\}
 =\begin{cases}2y-\tfrac{1}{2}(y+r_1)^2,& y+r_2=1,\\-\infty,&\text{otherwise}.\end{cases}
\end{equation*}
The equality $y+r_2=1$ cancels the linear term in $x_2$. Equivalently, $s=A^\top y+r-c$ must belong to $\operatorname{range}(Q)$ for the conjugate cost $\tfrac12s^\top Q^\dagger s$ to be finite. The Dorn variable enforces $Qz=s$ through $r=(z_1-y,1-y)^\top$. The two duals are
\[
 d_{\mathrm L}=\begin{optpair}
  \max_{y\ge0,\,r\in\R^2_+} & 2y-\tfrac12(y+r_1)^2
  & \qquad d_{\mathrm D}={} & \max_{0\le y\le1,\,z\in\R^2} & 2y-\tfrac12 z_1^2\\[2pt]
  \st & y+r_2=1, & & \st & y-z_1\le0.
 \end{optpair}
\]
For fixed $y$, optimality requires $r_1=0$ and $z_1=y$. Both values equal $\max_{0\le y\le1}\{2y-\tfrac12y^2\}=3/2$, attained only at $y^*=1$, $r^*=0$, with $z_2$ arbitrary. In particular, $z^*=(1,0)^\top$ violates the covering row. In the gap
$\tfrac12(x-z)^\top Q(x-z)+y(x_1+x_2-2)+r^\top x$,
the quadratic term fixes $x_1^*=1$ at equality. Complementarity with $y^*>0$ fixes $x_2^*=1$ (Property~\ref{pr:dornrecover}).
\end{example}

\begin{example}[Sparse recovery with a residual budget]\label{ex:residual}
Let $A\in\R^{m\times n}$, $b\in\R^m$, and $\tau\ge0$. Replacing the lasso penalty on the residual by a budget gives
\[
 p_\tau=\begin{optpair}
  \inf_{x\in\R^n} & \|x\|_1 & \qquad d_\tau={} & \sup_{z\in\R^m} & b^\top z-\tau\|z\|_2\\[2pt]
  \st & \|b-Ax\|_2\le\tau, & & \st & \|A^\top z\|_\infty\le1.
\end{optpair}
\]
In \eqref{e:fr}, take $f=\|\cdot\|_1$ and $g$ the indicator of the closed ball of radius $\tau$ centered at $b$. Then $g^*(y)=b^\top y+\tau\|y\|_2$. With $z=-y$, the dual norm inequalities give
\[
 \|x\|_1-b^\top z+\tau\|z\|_2
 =\bigl(\|x\|_1-x^\top A^\top z\bigr)
  +\bigl(\tau\|z\|_2-(b-Ax)^\top z\bigr)\ge0.
\]
Primal feasibility ensures primal attainment by coercivity. Strict residual slack for $\tau>0$, or feasibility alone for the singleton at $\tau=0$, gives equality and dual attainment by Property~\ref{pr:fenchel}.

For $Ax=(x,0)^\top$, $b=(1,1)^\top$, and $\tau=1$, only $x=1$ is feasible. Equality in $z_1+z_2-\|z\|_2\le z_1\le1$ would require both $z_1=1$ and $\|z\|_2=z_2$. Yet $z=(1,t)^\top$ gives values tending to $1$ as $t\to\infty$. Thus $p_\tau=d_\tau=1$ without dual attainment.
\end{example}

\begin{example}[A positive gap, weak infeasibility, and nonattainment]\label{ex:sdp}
The three cases in Property~\ref{pr:sdpfail} use the vanishing of a row of a positive semidefinite matrix whenever its diagonal entry vanishes. Consider first the positive gap in \cite{vandenberghe1996semidefinite} with coordinates permuted and the roles of the two programs reversed,
\[
 \begin{optpair}
  \min_{X\in\Sym^3_+} & X_{22} & \qquad\quad & \max_{y\in\R^2} & y_2\\[2pt]
  \st & X_{11}=0,\quad X_{22}+2X_{13}=1, & & \st & \begin{pmatrix}-y_1&0&-y_2\\0&1-y_2&0\\-y_2&0&0\end{pmatrix}\succeq0.
\end{optpair}
\]
Every primal feasible matrix has $X_{13}=0$, hence $X_{22}=1$. The dual slack forces $y_2=0$. Thus $\operatorname{Diag}(0,1,0)$ and $y=0$ attain optima one unit apart.

For the extended dual \cite{ramana1997exact,lourenco2022ram}, minimize $-y_2$ in \eqref{e:lmi}. With $E_{ij}=e^{(i)}(e^{(j)})^\top$, take $c=(0,-1)^\top$, $A_1=-E_{11}$, $A_2=-E_{22}-E_{13}-E_{31}$, and $B=-E_{22}$. The ordinary dual value is $-1$. In \eqref{e:ramana}, set $(U_k,W_k,\beta_k)=(E_{33},0,0)$ for $k=1,2,3$, and $(U_4,W_4,\beta_4)=(0,\tfrac12 E_{31},\tfrac14)$. The last block has zero Schur complement with respect to $\beta_4 I_3$, and $V_4=\tfrac12(E_{13}+E_{31})$ gives the required inner products and objective zero.

Weak infeasibility occurs in the system of \cite{patakitouzov20},
\[
 \begin{optpair}
  \inf_{X\in\Sym^2_+} & 0 & \qquad\quad & \max_{y\in\R^2} & y_2\\[2pt]
  \st & X_{11}=0,\quad X_{12}=1, & & \st & \begin{pmatrix}-y_1&-\tfrac{y_2}{2}\\[2pt]-\tfrac{y_2}{2}&0\end{pmatrix}\succeq0.
\end{optpair}
\]
The equalities contradict positive semidefiniteness. Yet the positive semidefinite matrix $\left(\begin{smallmatrix}t&1\\1&1/t\end{smallmatrix}\right)$ lies within $t$ of the affine space for every $t>0$. The dual slack forces $y_2=0$, attained at $y=0$.

Reversing the roles in the nonattainment example of \cite{vandenberghe1996semidefinite} gives
\[
 \begin{optpair}
  \min_{X\in\Sym^2_+} & 2X_{12} & \qquad\quad & \sup_{y\in\R^2} & y_2\\[2pt]
  \st & X_{11}=0,\quad X_{22}=1, & & \st & \begin{pmatrix}-y_1&1\\1&-y_2\end{pmatrix}\succeq0.
\end{optpair}
\]
The unique feasible matrix $\operatorname{Diag}(0,1)$ has cost zero. The dual requires $y_2<0$ and admits $y=(-t,-1/t)^\top$ for $t>0$, so its supremum is zero and unattained.
\end{example}

\begin{example}[Attainment with countably many rows]\label{ex:limitprice}
Take $f_0(x)=-x$ and $f_k(x)=x-1/k$ for $k\in\N$. With $\gamma=0$ and finitely supported multipliers $\lambda\in\R_+^{(\N)}$ in \eqref{e:countableduals}, the pair is
\[
 p=\begin{optpair}
  \min_{x\in\R} & -x & \qquad d_{\mathrm{fin}}={} & \sup_{\lambda\in\R_+^{(\N)}} & -\sum_{k\ge1}\frac{\lambda_k}{k}\\[5pt]
  \st & x\le\frac1k,\quad\forall k\in\N, & & \st & \textstyle\sum_{k\ge1}\lambda_k=1.
\end{optpair}
\]
The feasible set is $(-\infty,0]$. Slack is uniformly positive at $-1$ and positive in each row at the optimum $0$. Even a summable nonnegative multiplier of unit mass gives a strictly negative value, yet unit mass at $k$ gives $-1/k\to0$.

The active limit row is $f_\infty(x)=x\le0$. In the first dual of \eqref{e:countableduals}, $(\lambda,\gamma)=(0,1)$ gives $L\equiv0$. In the second, $m=0$ and $\lambda_k=1$ for all $k$ give a tail of zero for $x\le0$ and $+\infty$ for $x>0$. Both extensions attain $p=d_{\mathrm{fin}}=0$.
\end{example}

\begin{example}[Two flows sharing a link]\label{ex:linkprice}
Two sources maximize $\log(1+r_1)+\log(1+r_2)$ over $0\le r_j\le2$ with $r_1+r_2\le2$. Pricing capacity at $\lambda\ge0$ in the minimization of negative utility yields
\[
 q(\lambda)=-2\lambda+2\min_{0\le t\le2}\{\lambda t-\log(1+t)\}.
\]
At $\lambda=1/2$, both minimizers equal one. These rates saturate the link at cost $-2\log2=q(1/2)$, certifying optimal rates and price. With several links, each capacity has its own price, and every source responds only to the total price of its route.
\end{example}

\begin{example}[A boundary point without a supporting slope]\label{ex:boundary}
Retain $\mathcal X=[0,\infty)$ and dualize the equality in
\[
 p=\begin{optproblem}
  \min_{x\in\mathcal X} & -\sqrt{x}\\[2pt]
  \st & x=0,
\end{optproblem}
 \qquad
 d=\sup_{\nu>0}-\frac{1}{4\nu}.
\]
The Lagrangian $-\sqrt{x}+\nu x$ is unbounded below for $\nu\le0$. For $\nu>0$, it attains $-1/(4\nu)$ at $x=1/(4\nu^2)$. Thus $p=d=0$ without dual attainment. No feasible point lies in $\ri(\mathcal X)$.

Replacing $x=0$ by $x=u$ gives $v(u)=-\sqrt u$ on $\mathcal X$ and $+\infty$ elsewhere. The minorants $-\nu u-1/(4\nu)$ have intercepts approaching zero, but the secant slopes $-1/\sqrt u\to-\infty$ as $u\downarrow0$ preclude support there.
\end{example}

\begin{example}[Parametric roots, normalization, and stationarity]\label{ex:ratio}
In Property~\ref{pr:dinkelbach}, set $f(x)=g(x)=x$ on $\mathcal C=(0,1]$. The ratio is identically one, but $F(\mu)=\inf_{0<x\le1}(1-\mu)x=0$ for every $\mu\le1$. For $\mu<1$, the parametric infimum is unattained.

In \eqref{e:schaible}, take $f(x)=1$ and $g(x)=x$ on $\mathcal C_0=(0,\infty)$ with no inequalities. The ratio approaches its infimum of zero as $x\to\infty$. Stationarity forces $\mu=0$, so $1-\mu x=1$ at every stationary point. Replacing $1-\mu x\ge0$ by equality would make the dual infeasible.

The parametric approach to fractional duality \cite{schaible1976fractional} avoids a difficulty with direct Wolfe dualization. Consider minimizing $-1/x$ over $1\le x\le2$, with optimal value $-1$, and retain the domain $x>0$. At a dual point $z>0$, use multipliers $1/z^2$ and $0$ for $1-x\le0$ and $x-2\le0$, respectively. Stationarity holds for every such $z$, but the Wolfe objective $-1/z+(1-z)/z^2=1/z^2-2/z$ tends to $+\infty$ as $z\downarrow0$. The ratio $-1/x$ is strictly concave on this domain, so the convexity hypothesis of Property~\ref{pr:wolfe} fails.
\end{example}

\begin{example}[Pricing a unit of demand]\label{ex:integerprice}
Each item costs one unit and covers two units of demand. For $b\in\R$, the minimum expenditure is
\begin{equation}\label{e:opening}
p(b)=\begin{optproblem}
  \min_{x\in\mathbb{Z}_+} & x\\[2pt]
  \st & 2x\ge b.
\end{optproblem}
\end{equation}
Writing $2x-t=b$ with continuous slack $t\ge0$ gives the column tests $F(2)\le1$ and $F(-\alpha)\le0$ for all $\alpha\ge0$ in \eqref{e:sub}. For $F(u)=yu$, these are equivalent to $0\le y\le1/2$. The best linear bound is $\max\{0,b/2\}$, the value of the continuous relaxation.

Retaining integrality and dualizing the covering row gives, for $y\ge0$,
\[
 q_b(y)=by+\inf_{x\in\mathbb Z_+}(1-2y)x
 =\begin{cases}by,&0\le y\le1/2,\\-\infty,&y>1/2.\end{cases}
\]
The best linear and Lagrangian bounds therefore agree. At $b=1$, intersecting $\conv(\mathbb Z_+)=\R_+$ with $2x\ge1$ gives $[1/2,\infty)$, whereas convexifying after intersection gives $[1,\infty)$.

Rounding the continuous optimum up gives the least feasible integer. Hence
\[
 F(u)=p(u)=\max\{0,\lceil u/2\rceil\},\qquad\forall u\in\R.
\]
Combining two feasible purchases proves subadditivity. The nondecreasing price satisfies $F(0)=F(-\alpha)=0$ for $\alpha\ge0$ and $F(2)=1$. Thus $F(1)=1$ certifies $x=1$, improving the bound $1/2$.
\end{example}

\begin{example}[An inexact Shor relaxation with zero SDP gap]\label{ex:tworows}
With $Q_0=\operatorname{Diag}(-2,2)$ and $Q_1=Q_2=I_2$, the instance in \cite[(23)]{beckeldar2006} is
\[
 p=\begin{optproblem}
  \min_{x\in\R^2} & -2x_1^2+2x_2^2+4x_1\\[2pt]
  \st & x_1^2+x_2^2\le4,\quad (x_1-2)^2+x_2^2\le1.
\end{optproblem}
\]
Both inequalities hold strictly at $(3/2,0)^\top$. Feasibility implies $1\le x_1\le2$, so $2x_1(2-x_1)+2x_2^2\ge0$, with equality at $(2,0)^\top$.

For $\lambda=(1,1)^\top$, the Lagrangian is $4x_2^2-1$. In \eqref{e:shor-pair},
\[
 Y=\begin{pmatrix}4&0&\frac{7}{4}\\[2pt]0&0&0\\[2pt]\frac{7}{4}&0&1\end{pmatrix}
\]
is positive semidefinite since $4>(7/4)^2$. Both lifted inequalities bind, and the cost is $-1$. Thus $p_{\mathrm S}=d_{\mathrm S}=-1$ while $p=0$. The dual is strictly feasible at $\lambda=(2,2)^\top$, $\gamma=-5$. At the optimum $\lambda=(1,1)^\top$, $\gamma=-1$, the quadratic coefficient $\operatorname{Diag}(0,4)$ has precisely the nullity excluded by \cite[Theorem~3.5]{beckeldar2006}.
\end{example}

\section{Applications of duality}\label{s:apps}

\subsection{Regularized empirical risk minimization}\label{s:ml}

Each observation supplies one dual coordinate in regularized empirical risk minimization \cite{sdca2013}. We take $y_i=-\alpha_i/N$ in the notation of that formulation.

\begin{property}[Regularized empirical risk]\label{pr:erm}
Let $A\in\R^{N\times n}$ have rows $(a^i)^\top$, $N\ge1$, $\mu>0$, and let $l_i:\R\to\R$ be convex losses. For $D(y)=-\|A^\top y\|_2^2/(2\mu)-N^{-1}\sum_i l_i^*(Ny_i)$, the following problems attain a common value.
\begin{equation}\label{e:ermD}
\min_{x\in\R^n}\frac{\mu}{2}\|x\|_2^2+\frac{1}{N}\sum_{i=1}^N l_i((a^i)^\top x),\qquad
\begin{optproblem}
  \max_{y\in\R^N} & D(y)\\[2pt]
  \st & Ny_i\in\dom(l_i^*),\quad\forall i=1,\ldots,N.
\end{optproblem}
\end{equation}
Every dual maximizer $y^*$ determines the unique primal minimizer $x^*=-A^\top y^*/\mu$.
\end{property}
The primal objective is continuous and strongly convex. With $g(z)=N^{-1}\sum_i l_i(z_i)$ finite everywhere, Properties~\ref{pr:fenchel} and~\ref{pr:fenchelopt} give the assertion. The factor $N$ in each conjugate argument comes from averaging.

For labels $b_i\in\{-1,1\}$, the hinge loss $l_i(t)=\max\{0,1-b_i t\}$ has conjugate $l_i^*(s)=b_i s$ on $-1\le b_i s\le0$ and $+\infty$ elsewhere. Starting at $y=0$, stochastic dual coordinate ascent \cite{sdca2013} maintains $x=-A^\top y/\mu$ and samples $i$ uniformly.

For $-1\le Nb_i(y_i+\delta)\le0$, the gain is
\[
 D(y+\delta e^{(i)})-D(y)
 =\delta\bigl((a^i)^\top x-b_i\bigr)
 -\frac{\|a^i\|_2^2}{2\mu}\delta^2.
\]
For $a^i\ne0$, project $\mu((a^i)^\top x-b_i)/\|a^i\|_2^2$ onto the interval of feasible increments. For $a^i=0$, take $y_i+\delta=-b_i/N$. Only the sampled feature enters $y_i\gets y_i+\delta$, $x\gets x-\delta a^i/\mu$.

The maintained identity enforces one optimality condition. The other is $y\in\partial g(Ax)$. At any iterate, the full primal objective minus $D(y)$ bounds primal suboptimality.

\subsection{Maximum entropy and maximum likelihood}\label{s:maxent}

Moment multipliers parametrize an exponential family \cite{jaynes1957,dellapietra1997}.

\begin{definition}[Maximum entropy and exponential families]\label{def:maxent}
Let $\Omega$ be a finite nonempty sample space, $\phi:\Omega\to\R^k$ a feature map, and $\hat m\in\R^k$ a prescribed mean. For $q\in\Delta(\Omega)$, write $H(q)=-\sum_\omega q_\omega\log q_\omega$ with $0\log0=0$. Maximizing entropy subject to the mean constraint is equivalent to solving
\begin{equation}\label{e:entropyP}
\begin{optproblem}
  \inf_{q\in\Delta(\Omega)} & \sum_{\omega\in\Omega}q_\omega\log q_\omega\\[5pt]
  \st & \textstyle\sum_{\omega\in\Omega}q_\omega\phi(\omega)=\hat m.
\end{optproblem}
\end{equation}
For $\theta\in\R^k$, set $Z(\theta)=\sum_{\omega\in\Omega}e^{\theta^\top\phi(\omega)}$. With respect to counting measure, the associated family has mass functions $p(\omega;\theta)=e^{\theta^\top\phi(\omega)}/Z(\theta)$.
\end{definition}

\begin{property}[Likelihood and moment matching]\label{pr:maxent}
Let $\mathcal M=\conv\bigl(\{\phi(\omega):\omega\in\Omega\}\bigr)$ be the moment polytope. For every $\hat m\in\mathcal M$, problem~\eqref{e:entropyP} has a unique minimizer $q^*$, and its optimal value satisfies
\begin{equation}\label{e:entropyD}
-H(q^*)=\sup_{\theta\in\R^k}\theta^\top\hat m-\log Z(\theta).
\end{equation}
For an empirical feature mean, the dual objective is the average log-likelihood. A finite maximizer $\theta^*$ in \eqref{e:entropyD} exists precisely when $\hat m\in\ri(\mathcal M)$. Every maximizer matches the prescribed moments and satisfies $p(\cdot;\theta^*)=q^*$.
\end{property}

Compactness and strict convexity give a unique optimum. Let $V(m)$ be the minimum at mean $m$, with value $+\infty$ outside $\mathcal M$. Continuity on the compact simplex gives closedness of $V$, and mixing gives convexity. By Table~\ref{t:conj}, $V^*(\theta)=\log Z(\theta)$, with maximizing distribution $p(\cdot;\theta)$. Biconjugation gives \eqref{e:entropyD} even at boundary means.

The dual gradient is $\hat m-\sum_\omega p(\omega;\theta)\phi(\omega)$. The moment map sends positive probability vectors onto $\ri(\mathcal M)$ \cite{rockafellar1970convex}. This proves necessity and gives the relative-interior qualification of Property~\ref{pr:fenchel} for sufficiency.

\subsection{Total-variation denoising}\label{s:cvml}

The constrained image model \cite{rof1992} fixes the mean and squared residual norm. In the discrete saddle formulation of \cite{chambolle2011first}, use unit grid spacing and data weight $1/\alpha$, multiply by $\alpha$, and scale the dual field by $\alpha$.

\begin{property}[Denoising by projection]\label{pr:rof}
Let $b\in\R^n$, $\alpha>0$, and let $\Gamma:\R^n\to\R^{2n}$ be a linear discrete gradient. With two-dimensional blocks indexed by pixel, set $\mathcal B=\{w\in\R^{2n}:\|w_j\|_2\le\alpha,\,\forall j\}$. Consider
\begin{equation}\label{e:rof}
\min_{x\in\R^n}\tfrac12\|x-b\|_2^2+\alpha\sum_{j=1}^n\|(\Gamma x)_j\|_2,\qquad\quad
\begin{optproblem}
  \max_{w\in\R^{2n}} & \tfrac12\|b\|_2^2-\tfrac12\|b-\Gamma^*w\|_2^2\\[2pt]
  \st & \|w_j\|_2\le\alpha,\quad\forall j=1,\ldots,n.
\end{optproblem}
\end{equation}
Both optima are attained and equal. For each dual maximizer $w^*$, $\Gamma^* w^*$ is the Euclidean projection of $b$ onto $\Gamma^*\mathcal B$. The unique denoised image is $x^*=b-\Gamma^*w^*$.
\end{property}
The conjugates of the data and variation terms are $s\mapsto\tfrac12\|s\|_2^2+b^\top s$ and $\delta_{\mathcal B}$, respectively. Properties~\ref{pr:fenchel} and~\ref{pr:fenchelopt} apply by continuity. The operator $-\Gamma^*$ is the discrete divergence.

Let $\tau,\sigma>0$ satisfy $\tau\sigma\|\Gamma\|_{\mathrm{op}}^2<1$ and set $\bar x^0=x^0=b$, $w^0=0$. With $\Pi_{\mathcal B}$ the Euclidean projection, the primal-dual hybrid gradient method \cite{chambolle2011first} gives
\begin{equation}\label{e:tvupdate}
\begin{aligned}
 w^{k+1}&=\Pi_{\mathcal B}(w^k+\sigma\Gamma\bar x^k),\\[2pt]
 x^{k+1}&=\frac{x^k-\tau\Gamma^*w^{k+1}+\tau b}{1+\tau},\\[2pt]
 \bar x^{k+1}&=2x^{k+1}-x^k.
\end{aligned}
\end{equation}
The projection acts pixelwise by $v_j\mapsto\alpha v_j/\max\{\alpha,\|v_j\|_2\}$. Each projected field is feasible, so the gap in \eqref{e:rof} bounds the error.

\subsection{Nuclear-norm minimization}\label{s:nuclear}

On the spectral unit ball, the nuclear norm is the convex envelope of rank. Its dual ball has a semidefinite representation \cite{recht2010}.

\begin{property}[Nuclear norm and matrix recovery]\label{pr:nuclear}
For $X\in\R^{m\times n}$, the nuclear norm is the support function of the spectral unit ball, $\|X\|_{\mathrm{nuc}}=\max_{\|Y\|_{\mathrm{op}}\le1}\ip{Y}{X}$.
The inequality $\|Y\|_{\mathrm{op}}\le1$ is equivalent to $\bigl(\begin{smallmatrix}I_m&Y\\Y^\top&I_n\end{smallmatrix}\bigr)\succeq0$. For $t\in\R$, $\|X\|_{\mathrm{nuc}}\le t$ if and only if there exist $W_1\in\Sym^m$ and $W_2\in\Sym^n$ satisfying $\bigl(\begin{smallmatrix}W_1&X\\X^\top&W_2\end{smallmatrix}\bigr)\succeq0$ and $\tr(W_1)+\tr(W_2)\le2t$.

For a linear map $\mathcal A:\R^{m\times n}\to\R^N$ and a measurement vector $\hat b\in\R^N$, consider the pair
\begin{equation}\label{e:nuclear}
\begin{optpair}
  \inf_{X\in\R^{m\times n}} & \|X\|_{\mathrm{nuc}} & \qquad\quad & \sup_{y\in\R^N} & \hat b^\top y\\[2pt]
  \st & \mathcal A(X)=\hat b, & & \st & \|\mathcal A^*(y)\|_{\mathrm{op}}\le1.
\end{optpair}
\end{equation}
The dual is strictly feasible at $y=0$. If the primal is feasible, both problems attain the same value.
\end{property}
Coercivity gives primal attainment. For $g=\delta_{\{\hat b\}}$, the qualification in Property~\ref{pr:fenchel} reduces to $\hat b\in\operatorname{range}(\mathcal A)$. Reversing the multiplier sign gives \eqref{e:nuclear}. In particular, a feasible matrix completion is optimal if $\ip{\mathcal A^*(y)}{X}=\|X\|_{\mathrm{nuc}}$ for a feasible $y$.

\subsection{Optimal transport and entropic regularization}\label{s:transport}

Source and destination potentials price the two marginals \cite{peyrecuturi2019}.

\begin{definition}[Discrete Kantorovich pair]\label{def:kantorovich}
For probability vectors $a\in\R^m_+$ and $b\in\R^n_+$ and a cost matrix $C\in\R^{m\times n}$, the transport problem and its dual are
\begin{equation}\label{e:kantorovich}
\begin{optpair}
  \min_{P\in\R^{m\times n}_+} & \ip{C}{P} & \qquad\quad & \max_{\varphi\in\R^m,\,\psi\in\R^n} & a^\top\varphi+b^\top\psi\\[2pt]
  \st & Pe=a,\quad P^\top e=b, & & \st & \varphi_i+\psi_j\le C_{ij},\quad\forall i,j.
\end{optpair}
\end{equation}
\end{definition}

\begin{property}[Attainment in discrete transport]\label{pr:transport}
For every real cost matrix, both programs in \eqref{e:kantorovich} attain a common finite value, even if some marginal entries vanish.
\end{property}

The feasible set contains $ab^\top$ and is compact, so Property~\ref{pr:lpstrong} applies. Optimizing one potential at a time gives the $c$-transform \cite{peyrecuturi2019} and, for a metric, the Kantorovich-Rubinstein formula \cite{kr1957,kantorubin1958}.
\begin{property}[$c$-transform and metric transport]\label{pr:ctransform}
For fixed $\varphi$, the largest feasible potential is $\psi_j=\min_i\{C_{ij}-\varphi_i\}$. This $c$-transform maximizes the objective over $\psi$. Equality with the transform is necessary where $b_j>0$. Where $b_j=0$, decreasing $\psi_j$ preserves optimality.

If $C=(d_{ij})$ is a metric on a common finite set, the Kantorovich-Rubinstein formula gives the dual value as the maximum of $\sum_i\varphi_i(a_i-b_i)$ over potentials satisfying $|\varphi_i-\varphi_j|\le d_{ij}$ for all $i,j$. A feasible plan $P$ and such a potential $\varphi$ are optimal precisely when $P_{ij}>0$ implies $\varphi_i-\varphi_j=d_{ij}$.
\end{property}
For such a potential, the gap is $\sum_{i,j}P_{ij}(d_{ij}-\varphi_i+\varphi_j)$, which gives the stated test.

For $c(i,j)=-C_{ij}$, the transform is the negative of the generalized conjugate of $-\varphi$ (Definition~\ref{def:cconjugate}).

Entropic regularization \cite{cuturi2013sinkhorn} replaces the pointwise inequalities on the potentials with an exponential penalty in the dual objective \cite{peyrecuturi2019}.
\begin{property}[Entropic dual of transport]\label{pr:entropic}
Suppose $a>0$, $b>0$, and $\varepsilon>0$. Adding $\varepsilon\sum_{i,j}P_{ij}(\log P_{ij}-1)$ to the primal objective in \eqref{e:kantorovich}, with $0\log0=0$, gives the unconstrained concave dual
\begin{equation}\label{e:sinkhorn}
\max_{\varphi\in\R^m,\,\psi\in\R^n}a^\top\varphi+b^\top\psi-\varepsilon\sum_{i=1}^m\sum_{j=1}^n\exp\!\left(\frac{\varphi_i+\psi_j-C_{ij}}{\varepsilon}\right).
\end{equation}
Both problems attain the same value. Each dual maximizer determines the unique optimal plan by $P_{ij}=\exp\!\left((\varphi_i+\psi_j-C_{ij})/\varepsilon\right)$. For any $t\in\R$, replacing $(\varphi,\psi)$ by $(\varphi+te,\psi-te)$ preserves the plan.
\end{property}
Compactness and strict convexity give uniqueness, and $ab^\top>0$ qualifies the equality constraints. Minimizing $(C_{ij}-\varphi_i-\psi_j)t+\varepsilon t(\log t-1)$ over $t\ge0$ gives the stated entry and value $-\varepsilon P_{ij}$.

Set $K_{ij}=e^{-C_{ij}/\varepsilon}$, $u_i=e^{\varphi_i/\varepsilon}$, $v_j=e^{\psi_j/\varepsilon}$. The stationarity equations are $u_i(Kv)_i=a_i$ and $v_j(K^\top u)_j=b_j$. With componentwise division $\oslash$ and $v^0>0$, alternating maximization gives Sinkhorn scaling \cite{cuturi2013sinkhorn},
\begin{equation}\label{e:sinkupdates}
 u^{k+1}=a\oslash(Kv^k),\qquad
 v^{k+1}=b\oslash(K^\top u^{k+1})\qquad(k\ge0).
\end{equation}
The plan $P=\operatorname{Diag}(u)K\operatorname{Diag}(v)$ meets each marginal in turn. Until both residuals $\|Pe-a\|_1$ and $\|P^\top e-b\|_1$ vanish, its regularized cost need not be an upper bound.

\clearpage
\section{Certificates and primal recovery}\label{s:summary}
Table~\ref{t:zoo} lists, for each dual, the certificate, the guarantees on values and attainment, and the test for primal recovery. Numbers in parentheses refer to the Properties that state the hypotheses, and Table~\ref{t:strong} gives the explicit formulations.

\begin{table}[H]
\centering\fontsize{8.5}{10.2}\selectfont
\setlength{\tabcolsep}{4pt}
\renewcommand{\arraystretch}{1.09}
\caption{Certificates and recovery tests for feasible pairs.}\label{t:zoo}
\begin{tabular}{@{}P{.135\linewidth}P{.18\linewidth}P{.375\linewidth}P{\dimexpr.31\linewidth-6\tabcolsep\relax}@{}}
\specialrule{.75pt}{0pt}{2pt}
\textbf{Dual} & \textbf{Certificate} & \textbf{Values and attainment} & \textbf{Primal recovery}\\\specialrule{.4pt}{2pt}{3pt}
\multicolumn{4}{@{}l}{\emph{Affine minorants}}\\
Linear & row prices & finite value on either side gives equal, attained optima~(\ref{pr:lpstrong}) & complementary slackness~(\ref{pr:lpcomp})\\
Lagrangian & selected row prices & Slater's condition in the convex case and finite $p$ give dual attainment at $p$~(\ref{pr:slater}). For finite sets or mixed-integer points of rational polyhedra, the finite hull bound is attained~(\ref{pr:hull}) & feasible Lagrangian minimizer satisfying complementarity~(\ref{pr:signsopt})\\
Fenchel-Rockafellar & slope $y$ for the argument of $g$ & for proper closed convex $f,g$, finite $p$ and $A(\ri(\dom(f)))\cap\ri(\dom(g))\ne\varnothing$ give dual attainment at $p$~(\ref{pr:fenchel}) & $-A^*y\in\partial f(x)$ and $y\in\partial g(Ax)$~(\ref{pr:fenchelopt})\\
Fenchel for inequalities & multipliers $\lambda$ and slopes $w^i$ & a Slater point on one side gives equal values and, at finite value, attainment on the other side~(\ref{pr:fenineqstrong}) & $w^0\in\partial f(x)$ and, for each $i\ge1$, either $\lambda_i>0$, $g_i(x)=0$, and $w^i\in\lambda_i\partial g_i(x)$, or $\lambda_i=0$ and $w^i\in N_{\dom(g_i)}(x)$~(\ref{pr:fenineqweak})\\
Conic & slack $s=c-A^*y$ & strict feasibility and finite value give attainment at that value on the other side~(\ref{pr:conestrong}) & $\ip{x}{s}=0$~(\ref{pr:conekkt})\\
Dorn & quadratic support at~$z$ & for $Q\succeq0$, either value finite gives equal, attained optima~(\ref{pr:dornstrong}) & $Qx=Qz$ and complementarity~(\ref{pr:dornrecover})\\
Submodular & base vector $y$ & normalized submodular $\Psi$ gives equal, attained optima~(\ref{pr:submoddual}) & tight $\mathcal S$ with $y_{\mathcal S}\le0$ and $y_{\mathcal S^c}\ge0$~(\ref{pr:submoddual})\\\specialrule{.4pt}{2pt}{3pt}
\multicolumn{4}{@{}l}{\emph{Other minorants}}\\
Subadditive & normalized column prices & finite $p$ on the attainable set makes $F=p$ optimal throughout~(\ref{pr:subaddstrong}) & feasible decision of cost~$F(b)$~(\ref{pr:subadd})\\
Surrogate & one weighted inequality & for a feasible primal, at least the Lagrangian bound on those rows~(\ref{pr:surrogate}) & primal feasible surrogate minimizer~(\ref{pr:relaxopt})\\
Augmented Lagrangian & linear term less a penalty & for a norm penalty, $s\in\partial v(0)$ and $\rho\ge\|s\|_*$ give $q_\rho(0)=p$~(\ref{pr:penalty}) & unchanged minimizers for $\rho>\|s\|_*$~(\ref{pr:penalty})\\\specialrule{.4pt}{2pt}{3pt}
\multicolumn{4}{@{}l}{\emph{Lifted problems}}\\
Shor & positive semidefinite matrix & strict lift feasibility and finite $p_{\mathrm S}$ give $d_{\mathrm S}=p_{\mathrm S}$~(\ref{pr:shorrec}). For $m=1$, strict primal feasibility and finite $p$ give dual attainment at $p$~(\ref{pr:squadbound}) & rank-one optimal lift, last column $(x^\top,1)^\top$~(\ref{pr:shorrec})\\
Copositive & $Q-t\,ee^\top$ copositive & equal, attained optima on the simplex~(\ref{pr:cplift}) & rank-one optimal lift $xx^\top$ with $x\ge0$~(\ref{pr:cplift})\\
Moment-SOS & sum-of-squares identity & for nonempty $\mathcal X$ with a ball generator, bounds agree at each order~(\ref{pr:sosnogap}) and converge to $p$~(\ref{pr:soslimit}) & extract atoms from a flat optimal truncation~(\ref{pr:flat})\\\specialrule{.4pt}{2pt}{3pt}
\multicolumn{4}{@{}l}{\emph{Other relations}}\\
Wolfe, Mond-Weir & stationary point and multiplier & under weak duality~(\ref{pr:wolfe}, \ref{pr:convmond}), a KKT pair attains both optima & feasible stationary point with complementarity\\
Gauge & antipolar vector & primal relative-interior condition and finite dual feasible cost give $pd=1$ and dual attainment~(\ref{pr:gauge}) & $\kappa(x)\kappa^\circ(s)=1$~(\ref{pr:gauge})\\
Fractional & parameter $\mu$ with $F(\mu)\ge0$ & under the sign and convexity assumptions, a qualified minimizer gives dual attainment at $\theta^*$~(\ref{pr:schaible}) & unique Lagrangian minimizer at a dual optimum~(\ref{pr:schaible})\\
Toland & dual argument $y$ of~$h^*$ & for proper $g$ and proper closed convex $h$, equal infima even at $-\infty$~(\ref{pr:dc}) & $g(x)+g^*(y)=\ip{x}{y}$ at a finite dual optimum $y$\\
\specialrule{.75pt}{2pt}{0pt}
\end{tabular}
\par\vspace{3pt}
\begin{minipage}{\linewidth}\footnotesize
\textit{Note.} Strong duality of a lifted pair does not by itself imply exactness of the relaxation.
\end{minipage}
\end{table}

\clearpage

\section{Primal-dual pairs and strong duality conditions}\label{s:strong}
In Table~\ref{t:strong}, $\mathcal E,\mathcal W$ are finite-dimensional real inner-product spaces, with $\ip{C}{X}=\tr(C^\top X)$ for matrices. The adjoint of $A$ is $A^*$, the conjugate of $f$ is $f^*(y)=\sup_{x\in\dom(f)}\{\ip{y}{x}-f(x)\}$ with $\dom(f)=\{x:f(x)<+\infty\}$, and $\ri$ denotes relative interior. We write $\Sym^n$ for the real symmetric matrices, $\Sym^n_+$ for the positive semidefinite cone, $e$ for the vector of ones, $e^{(j)}$ for the $j$th coordinate vector, and $J_g$ for the Jacobian of $g$. Vector inequalities are componentwise, and P and D label the primal and the dual.

\begingroup
\fontsize{9.5}{11.4}\selectfont
\setlength{\tabcolsep}{0pt}
\setlength{\LTpre}{7pt}
\setlength{\LTpost}{0pt}
\setlength{\extrarowheight}{0pt}
\newcounter{pairnumber}
\newsavebox{\primalbox}
\newsavebox{\dualbox}
\newcommand{\pairoperator}[1]{\mathop{\mbox{\normalfont #1}}\limits}
\newcommand{\sumgap}{\rule[-16.5pt]{0pt}{0pt}}
\newcommand{\pairmodel}[3]{%
  \if\relax\detokenize{#3}\relax\def\pairrows{}%
  \else\def\pairrows{\\[1.5pt]\mbox{\normalfont s.t.} & #3}\fi
  \makebox[16pt][l]{{\textsf{\textbf{#1}}}}%
  \(\begin{array}[t]{@{}>{\displaystyle}c@{\enspace}>{\displaystyle}l@{}}
  #2\pairrows\end{array}\)}
\newcommand{\pairrow}[6]{%
  \begin{minipage}{\linewidth}
  \setlength{\parindent}{0pt}\raggedright
  \renewcommand{\arraystretch}{1.09}%
  \stepcounter{pairnumber}%
  \vspace{4pt}%
  \pdfbookmark[2]{\arabic{pairnumber}. #1}{catalogue.\arabic{pairnumber}}%
  \textbf{{\arabic{pairnumber}.}\enspace #1}\par\vspace{4pt}%
  \sbox{\primalbox}{\pairmodel{P}{#2}{#3}}%
  \sbox{\dualbox}{\pairmodel{D}{#4}{#5}}%
  \ifdim\dimexpr\wd\primalbox+\wd\dualbox+20pt\relax>\linewidth
     \usebox{\primalbox}\par\vspace{3pt}\usebox{\dualbox}%
  \else
     \makebox[\linewidth][l]{\usebox{\primalbox}%
     \ifdim\wd\primalbox<.42\linewidth
       \ifdim\wd\dualbox<.53\linewidth
          \hspace{\dimexpr.47\linewidth-\wd\primalbox\relax}%
       \else\hfill\fi
     \else\hfill\fi\usebox{\dualbox}}%
  \fi
  \par\vspace{4pt}#6\par\vspace{5pt}%
  \end{minipage}\tabularnewline\noalign{\hrule height .35pt\penalty0}}
\newcommand{\pairheader}{\specialrule{.75pt}{0pt}{0pt}}
\newcommand{\pairfooter}{\specialrule{.4pt}{0pt}{0pt}}
\makeatletter
\renewcommand{\LT@makecaption}[3]{%
  \LT@mcol\LT@cols{@{}l@{}}{\tablecaptionfont #1{{\tablenumfont #2}\hskip7pt}#3}}
\makeatother
\begin{longtable}{@{}p{\linewidth}@{}}
\caption{Primal-dual pairs, assumptions, and guarantees.}\label{t:strong}\\[5pt]
\pairheader
\endfirsthead
{\textbf{Table~\thetable.}\enspace Primal-dual pairs, assumptions, and guarantees \textit{(continued)}}\\[5pt]
\pairheader
\endhead
\pairfooter
\endfoot
\pairfooter
\endlastfoot

\pairrow{Convex program with a retained set}
{\pairoperator{inf}_{x\in\mathcal X} & f(x)}
{g_i(x)\le0,\quad\forall i=1,\ldots,m\\ &
 Bx=b}
{\pairoperator{sup}_{\lambda\in\R^m_+,\,\nu\in\R^{\overline m}} &
 \inf\limits_{x\in\mathcal X}\bigl\{f(x)+\lambda^\top g(x)+\nu^\top(Bx-b)\bigr\}}
{}
{Let $\mathcal X\subseteq\R^n$ be convex, $f,g_1,\ldots,g_m$ finite convex on $\mathcal X$, $B\in\R^{\overline m\times n}$, and $b\in\R^{\overline m}$. If the primal value is finite and a feasible $\overline x\in\ri(\mathcal X)$ has $g_i(\overline x)<0$ for each $g_i$ nonaffine on $\mathcal X$, the dual attains it (Property~\ref{pr:slater}).}

\pairrow{Fenchel-Rockafellar duality}
{\pairoperator{inf}_{x\in\dom(f)} & f(x)+g(Ax)}
{Ax\in\dom(g)}
{\pairoperator{sup}_{y\in\dom(g^*)} & -f^*(-A^*y)-g^*(y)}
{-A^*y\in\dom(f^*)}
{Let $A:\mathcal E\to\mathcal W$ be linear and $f,g$ proper closed convex on $\mathcal E,\mathcal W$, respectively. The values agree, with dual attainment at finite value, if $A(\ri(\dom(f)))\cap\ri(\dom(g))\ne\varnothing$. For each polyhedral function, its domain may replace the relative interior (Property~\ref{pr:fenchel}).}

\pairrow{Fenchel duality for convex inequalities}
{\pairoperator{inf}_{x\in\dom(f)} & f(x)}
{g_i(x)\le0,\quad\forall i=1,\ldots,m}
{\pairoperator{sup}_{\lambda\in\R^m_+,\,w\in(\R^n)^{m+1}} &
 -f^*(w^0)-\sum_{i=1}^m(g_i^*)^{\mathrm{per}}(w^i,\lambda_i)\sumgap}
{\textstyle\sum_{i=0}^m w^i=0,\quad w^0\in\dom(f^*)\\ &
 (w^i,\lambda_i)\in\dom\bigl((g_i^*)^{\mathrm{per}}\bigr),\quad\forall i=1,\ldots,m}
{Let $f,g_1,\ldots,g_m$ be proper closed convex on $\R^n$ and $w=(w^0,\ldots,w^m)$. The perspective $(g_i^*)^{\mathrm{per}}(w^i,\lambda_i)$ equals $\lambda_i g_i^*(w^i/\lambda_i)$ for $\lambda_i>0$, and $\sup_{x\in\dom(g_i)}\ip{w^i}{x}$ for $\lambda_i=0$. If the primal value is finite and a feasible $x^{\mathrm{s}}\in\ri(\dom(f))\cap\bigcap_{i=1}^m\ri(\dom(g_i))$ has $g_i(x^{\mathrm{s}})<0$ for every nonaffine $g_i$, the dual attains it (Property~\ref{pr:fenineqstrong}).}

\pairrow{Lasso with unit penalty weight}
{\pairoperator{min}_{x\in\R^n} & \tfrac12\|Ax-b\|_2^2+\|x\|_1}
{}
{\pairoperator{max}_{y\in\R^m} & -\tfrac12\|y\|_2^2-b^\top y}
{\|A^\top y\|_\infty\le1}
{For $A\in\R^{m\times n}$ and $b\in\R^m$, both problems attain the same value. Every primal minimizer $x^*$ gives the unique dual maximizer $y^*=Ax^*-b$ (Properties~\ref{pr:fenchel} and~\ref{pr:fenchelopt}, Example~\ref{ex:lasso}).}

\pairrow{Norm approximation over a norm ball}
{\pairoperator{min}_{x\in\R^n} & \|Ax-b\|_{p_1}}
{\|x\|_{p_2}\le1}
{\pairoperator{max}_{y\in\R^m} & -\|A^\top y\|_{q_2}-b^\top y}
{\|y\|_{q_1}\le1}
{Let $A\in\R^{m\times n}$, $b\in\R^m$, and $1\le p_i,q_i\le\infty$ with $1/p_i+1/q_i=1$ for $i=1,2$ and $1/\infty=0$. Both problems attain the same value (Property~\ref{pr:fenchel} and Example~\ref{ex:lasso}).}

\pairrow{Geometric program in logarithmic coordinates}
{\pairoperator{inf}_{x\in\R^n} & \ell_0(x)}
{\ell_i(x)\le0,\quad\forall i=1,\ldots,m}
{\pairoperator{sup}_{\zeta\in\R^K_+,\,\lambda\in\R^m_+} &
 \textstyle\sum_{k=1}^K\zeta_k\beta_k-\sum_{k\in\mathcal J_0}\zeta_k\log\zeta_k
 -\sum_{i=1}^m\sum_{k\in\mathcal J_i}\zeta_k\log\dfrac{\zeta_k}{\lambda_i}}
{\textstyle\sum_{k\in\mathcal J_0}\zeta_k=1,\quad\sum_{k\in\mathcal J_i}\zeta_k=\lambda_i,\quad\forall i=1,\ldots,m\\ &
 \textstyle\sum_{k=1}^K\zeta_k a^k=0}
{Nonempty blocks $\mathcal J_0,\ldots,\mathcal J_m$ partition $\{1,\ldots,K\}$, with $a^k\in\R^n$, $\beta_k\in\R$, and $\ell_i(x)=\log\sum_{k\in\mathcal J_i}\exp((a^k)^\top x+\beta_k)$. A term with $\zeta_k=0$ contributes zero, including at $\lambda_i=0$. A finite primal value gives equal values, and the dual attains it if some $\bar x$ has $\ell_i(\bar x)<0$ for $i=1,\ldots,m$ (Property~\ref{pr:gpcons}).}

\pairrow{Covering linear program}
{\pairoperator{inf}_{x\in\R^n_+} & c^\top x}
{Ax\ge b}
{\pairoperator{sup}_{y\in\R^m_+} & b^\top y}
{A^\top y\le c}
{Let $A\in\R^{m\times n}$, $b\in\R^m$, and $c\in\R^n$. If either value is finite, both problems attain it (Property~\ref{pr:lpstrong}).}

\pairrow{Linear program in equality form}
{\pairoperator{inf}_{x\in\R^n_+} & c^\top x}
{Ax=b}
{\pairoperator{sup}_{y\in\R^m,\,r\in\R^n_+} & b^\top y}
{A^\top y+r=c}
{Let $A\in\R^{m\times n}$, $b\in\R^m$, and $c\in\R^n$. The gap is $x^\top r$. If either value is finite, both problems attain it (Property~\ref{pr:lpstrong}).}

\pairrow{Linear program with mixed signs}
{\pairoperator{inf}_{x\in\mathcal X} & c^\top x}
{Ax-b\in\mathcal K}
{\pairoperator{sup}_{y\in\mathcal K^*} & b^\top y}
{c-A^\top y\in\mathcal X^*}
{Let $A\in\R^{m\times n}$, $b\in\R^m$, and $c\in\R^n$. The factors of $\mathcal X\subseteq\R^n$ are $\R_+$, $\R_-$, or $\R$, and those of $\mathcal K\subseteq\R^m$ are $\R_+$, $\R_-$, or $\{0\}$. Duality preserves each half-line and interchanges $\R$ and $\{0\}$. If either value is finite, both problems attain it (Property~\ref{pr:lpstrong}).}

\pairrow{Conic programming}
{\pairoperator{inf}_{x\in\mathcal K} & \ip{c}{x}}
{Ax=b}
{\pairoperator{sup}_{y\in\mathcal W} & \ip{b}{y}}
{c-A^*y\in\mathcal K^*}
{Let $A:\mathcal E\to\mathcal W$ be linear, $b\in\mathcal W$, $c\in\mathcal E$, and $\mathcal K\subseteq\mathcal E$ a full-dimensional pointed closed convex cone with $\mathcal K^*=\{s\in\mathcal E:\ip{s}{x}\ge0,\,\forall x\in\mathcal K\}$. If one side has a finite value and a strictly feasible point, that is, $Ax=b$ with $x\in\operatorname{int}(\mathcal K)$ or $c-A^*y\in\operatorname{int}(\mathcal K^*)$, the other side attains that value (Property~\ref{pr:conestrong}).}

\pairrow{Semidefinite programming}
{\pairoperator{inf}_{X\in\Sym^n_+} & \ip{C}{X}}
{\ip{A_i}{X}=b_i,\quad\forall i=1,\ldots,m}
{\pairoperator{sup}_{y\in\R^m} & b^\top y}
{C-\textstyle\sum_{i=1}^m y_i A_i\succeq0}
{Let $C,A_1,\ldots,A_m\in\Sym^n$ and $b\in\R^m$. The dual attains a finite primal value if some feasible $X\succ0$ exists, and the primal attains a finite dual value if $C-\sum_{i=1}^m y_i A_i\succ0$ for some $y\in\R^m$ (Property~\ref{pr:conestrong}).}

\pairrow{Second-order cone programming}
{\pairoperator{inf}_{x\in\R^n} & c^\top x}
{\|A_i x+b^i\|_2\le(a^i)^\top x+\beta_i,\quad\forall i=1,\ldots,m}
{\pairoperator{sup}_{z,\,w} & -\sum_{i=1}^m\bigl((b^i)^\top z^i+\beta_iw_i\bigr)\sumgap}
{\textstyle\sum_{i=1}^m(A_i^\top z^i+w_i a^i)=c\\ &
 \|z^i\|_2\le w_i,\quad\forall i=1,\ldots,m}
{Let $A_i\in\R^{n_i\times n}$, $b^i,z^i\in\R^{n_i}$, $a^i,c\in\R^n$, $\beta_i\in\R$, $z=(z^1,\ldots,z^m)$, and $w\in\R^m$. If one problem has a finite value and a feasible point with strict norm inequalities, the other attains it (Property~\ref{pr:conestrong}).}

\pairrow{Largest eigenvalue}
{\pairoperator{min}_{t\in\R} & t}
{tI_n-C\succeq0}
{\pairoperator{max}_{X\in\Sym^n_+} & \ip{C}{X}}
{\tr(X)=1}
{For $C\in\Sym^n$, both problems attain $\lambda_{\max}(C)$. Its unit eigenvectors $v$ give maximizers $X=vv^\top$ (Property~\ref{pr:lambdamax}).}

\pairrow{Dorn duality for covering rows and nonnegative variables}
{\pairoperator{inf}_{x\in\R^n_+} & \tfrac12 x^\top Qx+c^\top x}
{Ax\ge b}
{\pairoperator{sup}_{y\in\R^m_+,\,z\in\R^n} & b^\top y-\tfrac12 z^\top Qz}
{A^\top y-Qz\le c}
{Let $Q\in\Sym^n_+$, $A\in\R^{m\times n}$, $b\in\R^m$, and $c\in\R^n$. If either value is finite, both problems attain it. A feasible pair is optimal exactly when $Qx=Qz$, $y^\top(Ax-b)=0$, and $x^\top(Qz+c-A^\top y)=0$ (Properties~\ref{pr:dornstrong} and~\ref{pr:dornrecover}).}

\pairrow{Dorn duality for covering rows and free variables}
{\pairoperator{inf}_{x\in\R^n} & \tfrac12 x^\top Qx+c^\top x}
{Ax\ge b}
{\pairoperator{sup}_{y\in\R^m_+,\,z\in\R^n} & b^\top y-\tfrac12 z^\top Qz}
{A^\top y-Qz=c}
{Let $Q\in\Sym^n_+$, $A\in\R^{m\times n}$, $b\in\R^m$, and $c\in\R^n$. If either value is finite, both problems attain it. A feasible pair is optimal exactly when $Qx=Qz$ and $y^\top(Ax-b)=0$ (Properties~\ref{pr:dornstrong} and~\ref{pr:dornrecover}).}

\pairrow{Dorn duality for equality rows and nonnegative variables}
{\pairoperator{inf}_{x\in\R^n_+} & \tfrac12 x^\top Qx+c^\top x}
{Ax=b}
{\pairoperator{sup}_{y\in\R^m,\,z\in\R^n} & b^\top y-\tfrac12 z^\top Qz}
{A^\top y-Qz\le c}
{Let $Q\in\Sym^n_+$, $A\in\R^{m\times n}$, $b\in\R^m$, and $c\in\R^n$. If either value is finite, both problems attain it. A feasible pair is optimal exactly when $Qx=Qz$ and $x^\top(Qz+c-A^\top y)=0$ (Properties~\ref{pr:dornstrong} and~\ref{pr:dornrecover}).}

\pairrow{Dorn duality for equality rows and free variables}
{\pairoperator{inf}_{x\in\R^n} & \tfrac12 x^\top Qx+c^\top x}
{Ax=b}
{\pairoperator{sup}_{y\in\R^m,\,z\in\R^n} & b^\top y-\tfrac12 z^\top Qz}
{A^\top y-Qz=c}
{Let $Q\in\Sym^n_+$, $A\in\R^{m\times n}$, $b\in\R^m$, and $c\in\R^n$. If either value is finite, both problems attain it. A feasible pair is optimal exactly when $Qx=Qz$ (Properties~\ref{pr:dornstrong} and~\ref{pr:dornrecover}).}

\pairrow{Submodular minimization}
{\pairoperator{min}_{\mathcal S\subseteq\mathcal N} & \Psi(\mathcal S)}
{}
{\pairoperator{max}_{y\in\R^n} & \sum_{j=1}^n y_j^-\sumgap}
{y(\mathcal S)\le\Psi(\mathcal S),\quad\forall\mathcal S\subseteq\mathcal N\\ &
 y(\mathcal N)=\Psi(\mathcal N)}
{For $\mathcal N=\{1,\ldots,n\}$, put $y(\mathcal S)=\sum_{j\in\mathcal S}y_j$ and $y_j^-=\min\{y_j,0\}$. If $\Psi:2^{\mathcal N}\to\R$ is submodular with $\Psi(\varnothing)=0$, both optima coincide and are attained (Property~\ref{pr:submoddual}).}

\pairrow{Lagrangian relaxation of an integer program}
{\pairoperator{inf}_{x\in\mathcal X} & c^\top x}
{Ax\ge b}
{\pairoperator{sup}_{y\in\R^m_+} & \inf\limits_{x\in\mathcal X}\bigl\{c^\top x+y^\top(b-Ax)\bigr\}}
{}
{Let $A\in\R^{m\times n}$, $b\in\R^m$, $c\in\R^n$, and $\mathcal X\subseteq\R^n$ be finite or the set of mixed-integer points of a rational polyhedron. If $\min\{c^\top x:x\in\conv(\mathcal X),\,Ax\ge b\}$ is finite, the dual attains this bound (Property~\ref{pr:hull}). If the convexified problem has a minimizer in $\mathcal X$, it also solves the original problem.}

\pairrow{Subadditive duality for mixed-integer programs}
{\pairoperator{inf}_{x\in\mathbb Z_+^n,\,t\in\R_+^k} & c^\top x+d^\top t}
{Ax+Gt=b}
{\pairoperator{sup}_{F:\mathcal D\to\R} & F(b)}
{F(0)=0\\ &
 F(u+v)\le F(u)+F(v),\quad\forall u,v\in\mathcal D\\ &
 F(a^j)\le c_j,\quad\forall j=1,\ldots,n\\ &
 F(\alpha g^j)\le\alpha d_j,\quad\forall j=1,\ldots,k,\ \forall\alpha\ge0}
{Let $a^j,g^j$ be the columns of $A\in\R^{m\times n}$ and $G\in\R^{m\times k}$, $c\in\R^n$, $d\in\R^k$, and $b\in\mathcal D=A\mathbb Z_+^n+G\R_+^k$. If the primal value $p(u)$ at right-hand side $u$ is finite for every $u\in\mathcal D$, then $F=p$ is optimal (Property~\ref{pr:subaddstrong}).}

\pairrow{Surrogate duality}
{\pairoperator{inf}_{x\in\mathcal X} & f(x)}
{g(x)\le0}
{\pairoperator{sup}_{\mu\in\R^m_+} & \inf\limits_{x\in\mathcal X,\,\mu^\top g(x)\le0}f(x)}
{}
{For any set $\mathcal X$, $f:\mathcal X\to\R$, and $g:\mathcal X\to\R^m$, primal feasibility ensures a bound at least as strong as the Lagrangian bound on the same rows (Property~\ref{pr:surrogate}).}

\pairrow{Augmented Lagrangian duality at a fixed penalty}
{\pairoperator{inf}_{x\in\R^n} & f(x)}
{r(x)=0}
{\pairoperator{sup}_{s\in\R^m} & \inf\limits_{x\in\R^n}\bigl\{f(x)+\rho\psi(r(x))-\ip{s}{r(x)}\bigr\}}
{}
{Let $f:\R^n\to\R\cup\{+\infty\}$, $r:\R^n\to\R^m$, $\rho\ge0$, $\psi:\R^m\to[0,\infty)$ with $\psi(0)=0$, and $v(u)=\inf\{f(x):r(x)=u\}$. For finite $v(0)$, the slope $s$ attains the primal value exactly when $v(u)\ge v(0)+\ip{s}{u}-\rho\psi(u)$ for every $u\in\R^m$ (Definition~\ref{def:augmented} and Property~\ref{pr:classsupport}).}

\pairrow{One quadratic inequality and the S-lemma}
{\pairoperator{inf}_{x\in\R^n} & q_0(x)}
{q_1(x)\le0}
{\pairoperator{max}_{\lambda\in\R_+,\,\gamma\in\R} & \gamma}
{M_0+\lambda M_1-\gamma E\succeq0}
{For $i=0,1$, let $M_i\in\Sym^{n+1}$ and $q_i(x)=z^\top M_i z$ with $z=(x^\top,1)^\top$, and let $E=e^{(n+1)}(e^{(n+1)})^\top$. If the primal value is finite and some $\bar x$ satisfies $q_1(\bar x)<0$, the dual attains it (Property~\ref{pr:squadbound} and Definition~\ref{def:shor}).}

\pairrow{Shor relaxation of a quadratic program}
{\pairoperator{inf}_{Y\in\Sym^{n+1}_+} & \ip{M_0}{Y}}
{\ip{M_i}{Y}\le0,\quad\forall i=1,\ldots,m\\ &
 \ip{E}{Y}=1}
{\pairoperator{sup}_{\lambda\in\R^m_+,\,\gamma\in\R} & \gamma}
{M_0+\textstyle\sum_{i=1}^m\lambda_iM_i-\gamma E\succeq0}
{For $i=0,\ldots,m$, let $M_i\in\Sym^{n+1}$ and $q_i(x)=z^\top M_iz$ with $z=(x^\top,1)^\top$, and let $E=e^{(n+1)}(e^{(n+1)})^\top$. Both values bound $\inf\{q_0(x):x\in\R^n,\ q_i(x)\le0,\,\forall i=1,\ldots,m\}$ from below. If the primal value is finite and some feasible $Y\succ0$ satisfies $\ip{M_i}{Y}<0$ for $i=1,\ldots,m$, the dual attains it. Exactness for the quadratic program is a separate property, certified by a rank-one optimal $Y$, whose last column $(x^\top,1)^\top$ gives a minimizer $x$ (Properties~\ref{pr:shor} and~\ref{pr:shorrec}).}

\pairrow{Copositive duality on the simplex}
{\pairoperator{min}_{x\in\R^n_+} & x^\top Qx}
{e^\top x=1}
{\pairoperator{max}_{t\in\R} & t}
{Q-t\,ee^\top\in\mathrm{COP}_n}
{For $Q\in\Sym^n$ and $\mathrm{COP}_n=\{M\in\Sym^n:z^\top Mz\ge0,\,\forall z\in\R^n_+\}$, both optima are attained and equal (Property~\ref{pr:cplift}).}

\pairrow{Moment and sum-of-squares relaxations of order \texorpdfstring{$r$}{r}}
{\pairoperator{inf}_{y\in\R^{\mathcal I_{2r}}} & L_y(f)}
{y_0=1\\ &
 M_r(y)\succeq0\\ &
 M_{r-d_i}(g_i y)\succeq0,\quad\forall i=1,\ldots,m}
{\pairoperator{sup}_{\gamma\in\R,\,\sigma\in\Sigma^{m+1}} & \gamma}
{f-\gamma=\sigma_0+\textstyle\sum_{i=1}^m\sigma_i g_i\\ &
 \deg(\sigma_i g_i)\le2r,\quad\forall i=0,\ldots,m}
{Let $f,g_1,\ldots,g_m\in\R[x_1,\ldots,x_n]$ with $g_i\not\equiv0$, $g_0=1$, $d_i=\lceil\deg(g_i)/2\rceil$, and let $\Sigma$ be the cone of sums of squares of real polynomials, including zero. Take $r\in\mathbb Z_+$ with $2r\ge\deg(f)$ and $r\ge d_i$ for all $i$. Set $\mathcal I_k=\{\alpha\in\mathbb Z_+^n:\sum_j\alpha_j\le k\}$ and extend $L_y(x^\alpha)=y_\alpha$ linearly. The matrices have entries $L_y(g_i x^{\alpha+\beta})$ for $\alpha,\beta\in\mathcal I_{r-d_i}$, with $M_r(y)$ at $i=0$. For $\mathcal X=\{x\in\R^n:g_i(x)\ge0,\,\forall i=1,\ldots,m\}\ne\varnothing$, both values bound $\inf_{x\in\mathcal X}f(x)$ from below (Property~\ref{pr:sosfixed}). If $\mathcal X$ has nonempty interior, a finite moment value gives equal bounds and SOS attainment. A generator $g_i=R^2-\|x\|_2^2$ with $R\ge0$ gives finite equal bounds and moment attainment (Property~\ref{pr:sosnogap}).}

\pairrow{Wolfe duality}
{\pairoperator{inf}_{x\in\R^n} & f(x)}
{g(x)\le0}
{\pairoperator{sup}_{z\in\R^n,\,\lambda\in\R^m_+} & f(z)+\lambda^\top g(z)}
{\nabla f(z)+J_g(z)^\top\lambda=0}
{Let $f,g_1,\ldots,g_m:\R^n\to\R$ be differentiable and convex. A dual feasible pair $(z,\lambda)$ with $g(z)\le0$ and $\lambda^\top g(z)=0$ certifies both optima at value $f(z)$ (Property~\ref{pr:wolfe}).}

\pairrow{Mond-Weir duality}
{\pairoperator{inf}_{x\in\R^n} & f(x)}
{g(x)\le0}
{\pairoperator{sup}_{z\in\R^n,\,\lambda\in\R^m_+} & f(z)}
{\nabla f(z)+J_g(z)^\top\lambda=0\\ &
 \lambda^\top g(z)\ge0}
{Let $f,g_1,\ldots,g_m:\R^n\to\R$ be differentiable, $f$ pseudoconvex, and $\lambda^\top g$ quasiconvex for every dual feasible $(z,\lambda)$. Any such pair with $g(z)\le0$ certifies both optima at value $f(z)$ (Property~\ref{pr:convmond}).}

\pairrow{Gauge duality}
{\pairoperator{inf}_{x\in\dom(\kappa)} & \kappa(x)}
{x\in\mathcal C}
{\pairoperator{inf}_{s\in\dom(\kappa^\circ)} & \kappa^\circ(s)}
{\ip{s}{x}\ge1,\quad\forall x\in\mathcal C}
{Let $\kappa:\R^n\to[0,+\infty]$ be convex and positively homogeneous with $\kappa(0)=0$. Set $\kappa^\circ(s)=\sup_{\kappa(x)\le1}\ip{s}{x}$. Let $\mathcal C\subseteq\R^n$ be nonempty, closed, and convex with $0\notin\mathcal C$. If the dual is feasible and $\ri(\mathcal C)\cap\ri(\dom(\kappa))\ne\varnothing$, the values are reciprocal and the dual attains its infimum (Property~\ref{pr:gauge}).}

\pairrow{Fractional programming with a convex numerator and a concave denominator}
{\pairoperator{inf}_{x\in\mathcal C_0} & \frac{f(x)}{g(x)}}
{h(x)\le0}
{\pairoperator{sup}_{x\in\mathcal C_0,\,u\in\R^m_+,\,\mu\in\R_+} & \mu}
{\nabla f(x)+J_h(x)^\top u-\mu\nabla g(x)=0\\ &
 f(x)+h(x)^\top u-\mu g(x)\ge0}
{Let $\mathcal C_0\subseteq\R^n$ be open and convex, $f,h_1,\ldots,h_m:\mathcal C_0\to\R$ differentiable and convex, and $g:\mathcal C_0\to\R$ differentiable and concave. Assume $f\ge0$ and $g>0$ on $\{x\in\mathcal C_0:h(x)\le0\}\ne\varnothing$. Every dual feasible $\mu$ bounds the ratio from below. If a primal minimizer satisfies the Mangasarian-Fromovitz qualification, the dual attains the primal value. For affine $g$, the same conclusions hold with $\mu\in\R$ and without the sign condition on $f$ (Property~\ref{pr:schaible}).}

\pairrow{Linear fractional programming}
{\pairoperator{min}_{x\in\R^n} & \frac{c^\top x+\alpha}{d^\top x+\beta}}
{Ax\le b}
{\pairoperator{max}_{\mu\in\R,\,w\in\R^m_+} & \mu}
{\mu d-A^\top w=c\\ &
 \mu\beta+b^\top w\le\alpha}
{Let $A\in\R^{m\times n}$, $b\in\R^m$, $c,d\in\R^n$, and $\alpha,\beta\in\R$. If $\mathcal C=\{x\in\R^n:Ax\le b\}$ is nonempty and bounded and $d^\top x+\beta>0$ throughout $\mathcal C$, both problems attain the same value (Property~\ref{pr:lfpdual}).}

\pairrow{Toland duality}
{\pairoperator{inf}_{x\in\dom(g)} & g(x)-h(x)}
{}
{\pairoperator{inf}_{y\in\dom(h^*)} & h^*(y)-g^*(y)}
{}
{For proper $g$ and proper closed convex $h$ on $\R^n$, the two infima agree, including at $-\infty$ (Property~\ref{pr:dc}).}

\pairrow{Regularized empirical risk minimization}
{\pairoperator{min}_{x\in\R^n} & \frac{\mu}{2}\|x\|_2^2+\frac1N\sum_{i=1}^N l_i((a^i)^\top x)}
{}
{\pairoperator{max}_{y\in\R^N} & -\frac{1}{2\mu}\|A^\top y\|_2^2-\frac1N\sum_{i=1}^N l_i^*(Ny_i)\sumgap}
{Ny_i\in\dom(l_i^*),\quad\forall i=1,\ldots,N}
{Let $A\in\R^{N\times n}$ have rows $(a^i)^\top$, $N\ge1$, $\mu>0$, and let $l_i:\R\to\R$ be convex. Both problems attain the same value, and every dual maximizer $y^*$ gives the unique minimizer $x^*=-A^\top y^*/\mu$ (Property~\ref{pr:erm}).}

\pairrow{Maximum entropy with prescribed moments}
{\pairoperator{inf}_{q\in\R^\Omega_+} & \sum_{\omega\in\Omega}q_\omega\log q_\omega\sumgap}
{\textstyle\sum_{\omega\in\Omega}q_\omega=1\\ &
 \textstyle\sum_{\omega\in\Omega}q_\omega\phi(\omega)=\hat m}
{\pairoperator{sup}_{\theta\in\R^k} & \theta^\top\hat m-\log\sum_{\omega\in\Omega}e^{\theta^\top\phi(\omega)}}
{}
{Let $\Omega$ be finite and nonempty, $\phi:\Omega\to\R^k$, and $\hat m\in\mathcal M=\conv(\phi(\Omega))$. Take $0\log0=0$. The values agree, the primal minimizer is unique, and the dual attains its value exactly when $\hat m\in\ri(\mathcal M)$ (Property~\ref{pr:maxent}).}

\pairrow{Total-variation denoising}
{\pairoperator{min}_{x\in\R^n} & \frac12\|x-b\|_2^2+\alpha\sum_{j=1}^n\|(\Gamma x)_j\|_2}
{}
{\pairoperator{max}_{w\in\R^{2n}} & \frac12\|b\|_2^2-\frac12\|b-\Gamma^*w\|_2^2}
{\|w_j\|_2\le\alpha,\quad\forall j=1,\ldots,n}
{Let $b\in\R^n$ and $\alpha>0$, and let $\Gamma:\R^n\to\R^{2n}$ be a linear discrete gradient with blocks $(\Gamma x)_j,w_j\in\R^2$. Both problems attain the same value, and every dual maximizer $w^*$ gives the unique minimizer $x^*=b-\Gamma^*w^*$ (Property~\ref{pr:rof}).}

\pairrow{Nuclear-norm minimization}
{\pairoperator{inf}_{X\in\R^{m\times n}} & \|X\|_{\mathrm{nuc}}}
{\mathcal A(X)=\hat b}
{\pairoperator{sup}_{y\in\R^N} & \hat b^\top y}
{\|\mathcal A^*(y)\|_{\mathrm{op}}\le1}
{Let $\mathcal A:\R^{m\times n}\to\R^N$ be linear, and let the nuclear and spectral norms be the sum and the maximum of the singular values. If $\hat b\in\operatorname{range}(\mathcal A)$, both problems attain the same value (Property~\ref{pr:nuclear}).}

\pairrow{Discrete optimal transport}
{\pairoperator{min}_{P\in\R^{m\times n}_+} & \ip{C}{P}}
{Pe=a\\ &
 P^\top e=b}
{\pairoperator{max}_{\varphi\in\R^m,\,\psi\in\R^n} & a^\top\varphi+b^\top\psi}
{\varphi_i+\psi_j\le C_{ij},\quad\forall i=1,\ldots,m,\ \forall j=1,\ldots,n}
{Let $a\in\R^m_+$ and $b\in\R^n_+$ be probability vectors and $C\in\R^{m\times n}$. Both problems attain the same value, and at optimality $P_{ij}>0$ implies $\varphi_i+\psi_j=C_{ij}$ (Property~\ref{pr:transport}).}

\end{longtable}
\endgroup

\bibliographystyle{tfs}
\bibliography{references}
\end{document}